\documentclass[11pt,reqno]{amsart}
\usepackage[T1]{fontenc}
\usepackage[utf8]{inputenc}
\usepackage{lmodern}
\usepackage{amsmath,amssymb,amsthm,mathtools}
\usepackage[margin=1.15in]{geometry}
\usepackage{enumitem}
\usepackage{booktabs}
\usepackage{array}
\usepackage[colorlinks=true,linkcolor=blue,citecolor=blue,
  urlcolor=blue]{hyperref}
\usepackage{tikz}

\newtheorem{theorem}{Theorem}[section]
\newtheorem{proposition}[theorem]{Proposition}
\newtheorem{lemma}[theorem]{Lemma}
\newtheorem{corollary}[theorem]{Corollary}
\theoremstyle{definition}
\newtheorem{definition}[theorem]{Definition}
\newtheorem{remark}[theorem]{Remark}
\numberwithin{equation}{section}

\setlist[enumerate]{itemsep=2pt plus 1pt minus .5pt,
  topsep=4pt plus 2pt minus 1pt}
\setlist[itemize]{itemsep=2pt plus 1pt minus .5pt,
  topsep=4pt plus 2pt minus 1pt}
\newcommand{\C}{\mathbb C}
\newcommand{\D}{\mathbb D}
\newcommand{\N}{\mathbb N}
\newcommand{\Q}{\mathbb Q}
\newcommand{\Qi}{(\Q+i\Q)}
\newcommand{\Eavg}{\mathbb E}
\newcommand{\Cavg}{\mathcal C}
\newcommand{\cC}{\mathcal C}
\newcommand{\cG}{\mathcal G}
\newcommand{\cL}{\mathcal L}
\newcommand{\cS}{\mathcal S}
\newcommand{\cT}{\mathcal T}
\newcommand{\cW}{\mathcal W}
\newcommand{\OO}{\mathcal O}
\newcommand{\eps}{\varepsilon}
\newcommand{\bd}{\Sigma_\partial}
\newcommand{\wT}{\widetilde T}
\newcommand{\norm}[1]{\lVert#1\rVert}
\newcommand{\abs}[1]{\lvert#1\rvert}
\newcommand{\one}[1]{\abs{#1}_1}
\newcommand{\ip}[2]{\langle#1,#2\rangle}
\DeclareMathOperator{\cond}{cond}
\DeclareMathOperator{\ran}{ran}
\DeclareMathOperator{\re}{Re}
\DeclareMathOperator{\spn}{span}
\DeclareMathOperator{\supp}{supp}

\title[A Hilbert space counterexample which is not weakly mixing]%
{An invertible Hilbert space counterexample to the\\ invariant subset
problem which is not weakly mixing}

\author{David Walmsley}
\address{Department of Mathematics, Statistics, and Computer Science,
St.~Olaf College, 1520 St.~Olaf Avenue, Northfield, MN 55057, USA}
\email{walmsl1@stolaf.edu}


\begin{document}

\begin{abstract}
We construct a bounded operator on the Hilbert space $\ell^2$ for which
every nonzero vector is hypercyclic, so that it has no nontrivial closed
invariant subset, and which is not weakly mixing. This answers a question
of Grivaux. More precisely, for every $\alpha\in(0,\frac12)$ we construct a
bounded operator $T$ on $\ell^2$ such that the operator
$R=(1-\alpha)I+\alpha T$ is invertible, every nonzero vector is hypercyclic
for $R$ and for $R^*$, and $R$ admits a nonzero bounded bilinear form
$\beta$ with $\beta(Rx,y)=\beta(x,Ry)$. Consequently $R\oplus R$ has no
cyclic vector, and neither $R$ nor $R^{-1}$ is weakly mixing or satisfies
the Hypercyclicity Criterion. Such operators $R$ exist in every norm
neighborhood of the identity. That $R$ is invertible answers three further
questions from the literature: its inverse is strongly hypercyclic, so
that invertible strongly hypercyclic operators exist; a strongly
hypercyclic operator need not be weakly mixing; and the inverse of an
invertible operator for which every nonzero vector is hypercyclic need not
have this property.
Our starting point is the recent construction of Badea, Calderaro, Noor, and
Reis of an operator on $\ell^2$ for which every nonzero vector is
hypercyclic. Their operators are not invertible, and we show that they are
weakly mixing. We change each of the two steps of their construction to
overcome these two obstacles.
\end{abstract}

\maketitle

\section{Introduction}\label{sec:intro}

The invariant subspace problem asks whether every bounded linear operator
$T$ on a separable infinite-dimensional Banach space $X$ has a nontrivial
closed invariant subspace: a closed linear subspace $M$ of $X$ with
$T(M)\subseteq M$ which is neither $\{0\}$ nor $X$. The \emph{invariant
subset problem} asks for less, namely for a nontrivial closed invariant
subset: a closed set $F\subseteq X$ with $T(F)\subseteq F$ which is neither
empty nor $\{0\}$ nor $X$. Both are problems about orbits. For a vector
$x\in X$, the closed linear span of the orbit
$\OO_T(x)=\{T^nx:n\ge0\}$ is the smallest closed invariant subspace which
contains $x$, and the closure of the orbit is the smallest closed invariant
subset which contains $x$. The vector $x$ is called \emph{cyclic} for $T$ if
the linear span of its orbit is dense in $X$, and \emph{hypercyclic} for
$T$ if the orbit itself is dense in $X$. Hence $T$ has no nontrivial
closed invariant subspace if and only if every nonzero vector of $X$ is
cyclic for $T$, and $T$ has no nontrivial closed invariant subset if and
only if every nonzero vector of $X$ is hypercyclic for $T$. Operators with
the second property are called \emph{hypertransitive}
in~\cite{JungKoPearcy2005,AnsariKhaniRobatiHedayatian2018,
AnsariHedayatianKhaniRobati2021} and \emph{universally hypercyclic}
in~\cite{BCNR}; we shall simply say that every nonzero vector is
hypercyclic for $T$. An operator is called \emph{hypercyclic} if it has at
least one hypercyclic vector; the operators just described have as many as
an operator can have.

On Banach spaces the invariant subspace problem was solved in the
negative by Enflo~\cite{Enflo1987} and Read~\cite{Read1984}. On
Hilbert space it remained open, while many classes of operators were shown
to have nontrivial closed invariant subspaces; see the monograph of
Chalendar and Partington~\cite{ChalendarPartington2011} for an overview.
Recently, a counterexample on Hilbert space was obtained by the
coupled-block construction~\cite{ClaudeISP} (see
also~\cite{BadeaHexagon,BadeaQuasinilpotent}).

This paper is about counterexamples to the invariant subset problem,
that is, about operators for which every nonzero vector is hypercyclic.
The first one was constructed by Read~\cite{Read1988}, on $\ell^1$, and
Grivaux and Roginskaya~\cite{GrivauxRoginskaya2014} showed how to
construct such operators on many other nonreflexive Banach spaces. On
Hilbert space the invariant subset problem remained open as well. Partial
results include classes of operators that always have a
nontrivial closed invariant subset~\cite{JungKoPearcy2005}; an operator
whose orbit closures are all closed subspaces~\cite{GrivauxRoginskaya2008};
an operator $T$ and a unitary operator $V$ such that, for every $x\ne0$,
$x$ or $Vx$ is hypercyclic for $T$~\cite{GrivauxRoginskaya2013}; and, for
a given unit vector $x_0$ and $\eps\in(0,1)$, an operator for which
$x_0$ is hypercyclic and the orbit of every vector outside one line comes
within $\eps$ of $x_0$~\cite[Theorem~1.7]{GrivauxRoginskaya2014}.
After the counterexample of~\cite{ClaudeISP}, counterexamples to the
invariant subset problem on Hilbert space were found independently by
Reis, whose construction has a Lean formalization~\cite{ReisLean}, and by
Badea. In~\cite{BCNR}, Badea, Calderaro, Noor, and Reis give a
self-contained
proof for a modified construction, which yields an operator $T$ on $\ell^2$
such that every nonzero vector is hypercyclic for $T$ and for $T^*$; that
an operator and its adjoint can both be hypercyclic on Hilbert space was
first shown by Salas~\cite{Salas1991}, answering a question of
Herrero~\cite{Herrero1991}. The Lean formalization~\cite{ReisLean} has since
been revised and now follows the construction of~\cite{BCNR}.

To explain our main result, we recall a few definitions. An operator $T$ on $X$
is called \emph{topologically
transitive} if for all nonempty open sets $U,V\subseteq X$ there is
$n\ge0$ such that $T^n(U)\cap V\ne\emptyset$, and \emph{weakly mixing} if
the operator $T\oplus T\colon(x,y)\mapsto(Tx,Ty)$ on $X\oplus X$ is
topologically transitive. By Birkhoff's transitivity theorem
(\cite[Theorem~1.2]{BayartMatheronBook},
\cite[Theorems~1.16 and~2.19]{GrosseErdmannPeris}) an operator on a
separable Banach space is topologically transitive if and only if it is
hypercyclic. So $T$ is weakly mixing if and only if $T\oplus T$ is
hypercyclic, and a weakly mixing operator is hypercyclic. For an
introduction to linear dynamics, the study of the orbits of linear
operators, we refer to the
monographs~\cite{BayartMatheronBook,GrosseErdmannPeris}.

Herrero~\cite{Herrero1992} asked whether $T\oplus T$ is hypercyclic
for every hypercyclic operator $T$ on a Hilbert space; in other words,
whether every hypercyclic operator on a Hilbert space is weakly mixing.
His question is closely related to the Hypercyclicity Criterion,
the standard sufficient condition for an operator to be
hypercyclic~\cite[Theorem~3.12]{GrosseErdmannPeris}.
We shall not need its statement,
because B\`es and Peris~\cite[Theorem~2.3]{BesPeris1999} proved that an
operator satisfies the Hypercyclicity Criterion if and only if it is
weakly mixing. No hypercyclic operator was known to fail the Criterion,
and whether every hypercyclic operator satisfies it was asked
in~\cite[p.~544]{LeonMontes1997} and in~\cite{BesPeris1999}; by the
theorem of B\`es and Peris this is the same question as Herrero's,
without the restriction to Hilbert space. De la Rosa and
Read~\cite{deLaRosaRead2009} answered it negatively: they constructed
a Banach space and a hypercyclic operator on it which is not weakly mixing.
Bayart and Matheron~\cite{BayartMatheron2007} then constructed such
operators on every Banach space with a normalized unconditional basis
whose forward shift is bounded, in particular on $\ell^2$, which answers
Herrero's question as he posed it; see also~\cite{BayartMatheron2009}
and~\cite[Section~4.2]{BayartMatheronBook}.

Thus there are operators for which every nonzero vector is
hypercyclic, and there are hypercyclic operators which are not weakly
mixing. Grivaux~\cite[Question~11.1]{Grivaux2019} asked whether an
operator can be both: is there a bounded operator $T$ on a Banach space
$X$ such that every nonzero vector of $X$ is hypercyclic for $T$ and
$T\oplus T$ is not hypercyclic on $X\oplus X$? She remarks that
either answer is plausible. The theorems by which hypercyclic operators
are shown to be weakly mixing typically assume some regularity of the
operator, for instance a dense set of vectors with bounded
orbits~\cite[Theorem~4.4]{Grivaux2005}, and an operator of the kind in
question has no nonzero vector with a bounded orbit; on the other hand,
it has so many hypercyclic vectors that one may expect some pair $(x,y)$
of them to be hypercyclic for $T\oplus T$. Grivaux showed that the operators of
Read's type do not
provide an example: every operator of Read's type for which every nonzero
vector is hypercyclic satisfies the Hypercyclicity
Criterion~\cite[Theorem~11.2]{Grivaux2019}, and her class contains the
operators of Read~\cite{Read1988} and of Grivaux and
Roginskaya~\cite{GrivauxRoginskaya2008,GrivauxRoginskaya2014}. The operators
of~\cite{BCNR} do not provide one either: as we show in
Appendix~\ref{app:bcnr}, by means of the criterion by which Grivaux
treated the operators of Read's type~\cite[Proposition~11.4]{Grivaux2019},
they satisfy the Hypercyclicity Criterion, whatever the parameters of the
construction (Corollary~\ref{cor:bw-HC}).

In this paper we show that the answer to Grivaux's question is yes: on
the complex Hilbert space $\ell^2$ there is an operator for which every
nonzero vector is hypercyclic and which is not weakly mixing. The operator
can be chosen invertible, and as close to the identity in norm as we wish.
That it can be invertible answers three further questions from the
literature. Two of them are about strongly hypercyclic operators, whose
definition we recall after the statement of the theorem.

\begin{theorem}\label{thm:main}
Let $0<\alpha<\frac12$. There is a bounded operator $T$ on $\ell^2$ with
$\norm T\le3$ such that the operator $R=(1-\alpha)I+\alpha T$ has the
following properties.
\begin{enumerate}[label=\textup{(\roman*)}]
\item $R$ is invertible.
\item Every nonzero vector of $\ell^2$ is hypercyclic for $R$ and for $R^*$.
\item There is a bounded bilinear form $\beta\ne0$ on $\ell^2$ such that
 $\beta(Rx,y)=\beta(x,Ry)$ for all $x,y\in\ell^2$.
\end{enumerate}
Consequently $R\oplus R$ has no cyclic vector, neither $R$ nor $R^{-1}$ is
weakly mixing or satisfies the Hypercyclicity Criterion, and $R^{-1}$ is
strongly hypercyclic.
\end{theorem}

By (ii), neither $R$ nor $R^*$ has a nontrivial closed invariant subset.
The form $\beta$ of (iii) is what excludes weak mixing: that $R\oplus R$
has no cyclic vector, and that neither $R$ nor $R^{-1}$ is weakly mixing or
satisfies the Hypercyclicity Criterion, both follow from~(iii)
(Lemma~\ref{lem:balanced}). In the presence of (ii), the three properties of
$R$ just mentioned (that $R\oplus R$ has no cyclic vector, that $R$ is not
weakly mixing, and that $R$ does not satisfy the Hypercyclicity Criterion)
are equivalent to one another, because for a hypercyclic operator $A$ the
operator $A\oplus A$ is hypercyclic as soon as it is
cyclic~\cite[Proposition~4.1]{Grivaux2005}. So $R$ is an operator as
in the question of Grivaux, with $X$ a Hilbert space.
By~\cite[Theorem~11.2]{Grivaux2019}, it is not of Read's type in the
sense of~\cite{Grivaux2019}; it comes from the coupled-block
construction of~\cite{ClaudeISP,BCNR}. The bound $\norm T\le3$ does not
depend on $\alpha$. Since $R-I=\alpha(T-I)$, it gives
$\norm{R-I}\le4\alpha$; so operators as in Theorem~\ref{thm:main} exist in
every norm neighborhood of the identity.

The invertible case is of particular interest, because of its relation to
strongly hypercyclic operators. By definition, every nonzero vector of $X$
is hypercyclic for an operator $A$ on $X$ if and only if
\[
 X\setminus\{0\}\subseteq\bigcup_{n\ge0}A^{-n}(U)\qquad
 \text{for every nonempty open set }U\subseteq X .
\]
The operator $A$ is called
\emph{strongly hypercyclic} if this holds with the images $A^n(U)$ in place
of the preimages $A^{-n}(U)$, that is, if
$X\setminus\{0\}\subseteq\bigcup_{n\ge0}A^n(U)$ for every nonempty open set
$U\subseteq X$. A strongly hypercyclic operator is topologically
transitive, and therefore hypercyclic. Indeed, if
$U$ and $V$ are nonempty open sets, then a nonzero vector of $V$ lies in
$A^n(U)$ for some $n$, so that $A^n(U)\cap V\ne\emptyset$. Strong
hypercyclicity was introduced, under the name of strong topological
transitivity, in~\cite{AnsariKhaniRobatiHedayatian2018}, and studied
in~\cite{AnsariHedayatianKhaniRobati2021}. For an invertible operator the
two properties are exchanged by passing to the inverse: an invertible
operator $A$ is strongly hypercyclic if and only if every nonzero vector
is hypercyclic for
$A^{-1}$~\cite[Proposition~6]{AnsariKhaniRobatiHedayatian2018}. Ansari,
Hedayatian, and Khani-Robati observed that the existence of invertible
strongly hypercyclic operators on Banach spaces is
open~\cite[Section~1]{AnsariHedayatianKhaniRobati2021}; by the equivalence
just stated, this is the question whether there is an invertible operator
for which every nonzero vector is hypercyclic. The operators
of~\cite{BCNR} are not invertible: their spectrum is the closed unit
disc~\cite[Proposition~5.7]{BCNR}. Ansari, Hedayatian, and Khani-Robati also
proved that a strongly hypercyclic operator on a Banach space which is not
invertible satisfies the Hypercyclicity
Criterion~\cite[Proposition~1.6]{AnsariHedayatianKhaniRobati2021}, and is
therefore weakly mixing. Liu, Xue, and the author~\cite[Question~1.3]{LWX}
asked whether every strongly hypercyclic operator is weakly mixing; by the
result just quoted, a counterexample on a Banach space must be invertible.
Theorem~\ref{thm:main} answers both questions. By (i), (ii), and the
equivalence above, the operator $R^{-1}$ is strongly hypercyclic. So there
are invertible strongly hypercyclic operators on Hilbert space or,
equivalently, invertible operators on Hilbert space for which every
nonzero vector is hypercyclic; this answers in the affirmative the
existence question recorded
in~\cite[Section~1]{AnsariHedayatianKhaniRobati2021}. And since $R^{-1}$ is
not weakly mixing, a strongly hypercyclic operator on Hilbert space need
not be weakly mixing, which answers~\cite[Question~1.3]{LWX} in the
negative.

The operator $R$ itself is not strongly hypercyclic: its inverse $R^{-1}$
has a nontrivial closed invariant subset (Remark~\ref{rem:inverse}). Thus
the inverse of an invertible operator all of whose nonzero vectors are
hypercyclic need not have this property, which answers a question of Jung,
Ko, and Pearcy~\cite[Problem~4.7]{JungKoPearcy2005} in the negative. They
also asked whether the spectrum of an operator all of whose nonzero vectors
are hypercyclic must be contained in the unit
circle~\cite[Problem~4.9]{JungKoPearcy2005}. It need not be: the spectrum
of the operators of~\cite{BCNR} is the closed unit disc, as recalled above,
and $1-\alpha$ belongs to the spectrum of $R$.

\subsection{Outline of the proof}\label{subsec:outline}
Let $A$ be an operator on a Banach space $X$. We call a bounded bilinear
form $\beta$ on $X$ \emph{balanced for $A$} if $\beta(Ax,y)=\beta(x,Ay)$ for
all $x,y\in X$; in the terminology of Shkarin~\cite{Shkarin2008}, $A$ is
then $\beta$-symmetric. A nonzero balanced form is an obstruction to weak
mixing: if $A$ has one, then $A\oplus A$ has no cyclic
vector~\cite[Proposition~13.14]{Shkarin2008}, and $A$ is not weakly mixing
(Lemma~\ref{lem:balanced}). As Shkarin observed~\cite[p.~29]{Shkarin2008},
such forms are what prevents $A\oplus A$ from being hypercyclic in the
examples of De la Rosa and Read~\cite{deLaRosaRead2009} and of Bayart and
Matheron~\cite{BayartMatheron2007} (for the latter see~\cite[Theorem~BM,
p.~30]{Shkarin2008}). So we look for an invertible operator all of whose
nonzero vectors are hypercyclic and which carries a nonzero balanced
form.

Our starting point is the operator of~\cite{BCNR}. It is the limit of a
\emph{tower}: a sequence of nilpotent operators $T_n$ on finite-dimensional
Hilbert spaces $K_n$, where each $K_{n+1}$ contains a copy of $K_n$ on which
$T_{n+1}$ acts almost as $T_n$ acts on $K_n$. The tower is built from two
kinds of steps. The \emph{separation steps} make every nonzero vector
cyclic for the limit operator $T$. The \emph{conversion steps} make certain
powers of $T$ converge strongly to $q(T)$, for every polynomial $q$ in a
dense set; then the closure of every orbit is invariant under all
polynomials in $T$, and a nonzero vector, being cyclic, is hypercyclic.
For our purpose this operator has two defects, and each of them leads us to
change one of the two steps.

The first defect is that the operators of~\cite{BCNR} are weakly mixing
(Appendix~\ref{app:bcnr}), so that they carry no nonzero balanced form.
The difficulty is visible in a single separation step. Such a step places
two copies of $K_n$ in $K_{n+1}$, and it embeds $K_n$ in $K_{n+1}$
diagonally with respect to them. In~\cite{BCNR}, every bilinear form on
$K_{n+1}$ which is balanced for $T_{n+1}$ vanishes on the second copy, so
that a balanced form on $K_n$ cannot be reproduced on each of the two
copies. We add to the separation step a third copy of $K_n$, a very small
one. With it, a balanced form on $K_n$ extends to a form on $K_{n+1}$ which
is balanced for $T_{n+1}$, agrees with the given form on the embedded copy
of $K_n$, and has almost the same norm (Sections~\ref{sec:gadget}
and~\ref{sec:BM}).

The second defect is that these operators are not invertible. Instead of
the limit operator $T$ of a tower we therefore consider
\[
 R=f(T),\qquad\text{where }f(z)=(1-\alpha)+\alpha z ,
\]
which is invertible as soon as $\norm T<(1-\alpha)/\alpha$. This can be
arranged: $(1-\alpha)/\alpha>1$, and the limit operator of our tower
satisfies $\norm T\le1+2\tau_0$, where $\tau_0\in(0,1]$ is a parameter of
the construction which we are free to choose (Section~\ref{sec:proof}). The
operators $T$ and $R$ are polynomials in each other, so they have the same
cyclic vectors and the same balanced forms. But their orbits are
different. For every nonzero vector to be hypercyclic for $R$, the
conversion steps have to convert powers of $f(T_{n+1})$ instead of powers of
$T_{n+1}$, and the conversion step of~\cite{BCNR}, which converts a power of
the new operator itself, does not serve this purpose. We construct
conversion steps in a different way, together with balanced forms which
pass through them up to an error as small as we wish
(Section~\ref{sec:conversion}).

The towers which we obtain are not those of~\cite{BCNR}. In
Section~\ref{sec:towers} we list the properties of a tower on which the
arguments of~\cite[Section~5]{BCNR} rest (Definition~\ref{def:tower}), and
we derive from them that every nonzero vector is hypercyclic for $f(T)$ and
for $f(T)^*$ (Theorem~\ref{thm:towers}). In Section~\ref{sec:proof} the two
new steps are assembled into a tower with a balanced form on each of its
blocks, and Theorem~\ref{thm:main} follows. The next subsection describes
the construction in more detail, but still informally; a reader who wishes
to go on to the proofs can skip it and return to it as needed.

\subsection{An informal description of the construction}
\label{subsec:informal}
We now describe the objects of the proof and say what each of them is for.
Nothing in this subsection is used in the proofs: every statement made here
is proved, with its precise hypotheses, in the section to which we refer.

\emph{Blocks and towers.} A \emph{block} $(K,t,e)$ consists of a
finite-dimensional Hilbert space $K$, a nilpotent operator $t$ on $K$, and a
unit vector $e$ which is cyclic for $t$. Let $d=\dim K$. Everything below is
said in terms of Jordan chains, so we recall the notion. Let $A$ be an
operator, $\lambda$ a complex number, and $v$ a vector such that
$(A-\lambda)^kv=0$ and $(A-\lambda)^{k-1}v\ne0$ for some integer $k\ge1$.
The \emph{Jordan chain} generated by $v$ consists of the $k$ vectors
\[
 v,\quad(A-\lambda)v,\quad(A-\lambda)^2v,\quad\dots,\quad(A-\lambda)^{k-1}v .
\]
The operator $A-\lambda$ maps each of them to the next one, and the last
one to $0$. So the last vector of the chain is an eigenvector of $A$, the
chain spans a subspace which is invariant under $A$, and its vectors are
linearly independent. For a block we take $A=t$ and $\lambda=0$, the only
eigenvalue of a nilpotent operator. Since $t^d=0$ and $e$ is cyclic for
$t$, the $d$ vectors $e,te,\dots,t^{d-1}e$ span $K$. Hence they are a basis
of $K$, and they are the Jordan chain generated by $e$:
\[
 e\ \xmapsto{\ t\ }\ te\ \xmapsto{\ t\ }\ t^2e\ \xmapsto{\ t\ }\ \cdots\
 \xmapsto{\ t\ }\ t^{d-1}e\ \xmapsto{\ t\ }\ 0 .
\]
We call it the \emph{Jordan chain of the block}, or its \emph{chain} for
short. It begins with the cyclic vector $e$ and ends with the vector
$t^{d-1}e$, which spans the kernel of $t$. In the basis formed by the
chain, the matrix of $t$ has the entries $1$ immediately below the diagonal
and $0$ elsewhere; it is a single nilpotent Jordan block. So any two blocks
of the same dimension are similar, and what distinguishes one block from
another is the geometry of its chain: the norms of the chain vectors and
the angles between them. In general the chain is very far from orthonormal.

A \emph{tower} consists of blocks
$(K_n,T_n,e_n)$, $n\ge0$, the first of which is $(\C,0,1)$, and of
isometries $V_n\colon K_n\to K_{n+1}$ such that polynomials of low degree in
$T_{n+1}$ and in $T_{n+1}^*$ act on the copy $V_nK_n$ of $K_n$ as the same
polynomials in $T_n$ and in $T_n^*$ act on $K_n$, up to errors which are
summable over $n$; the precise requirements are listed in
Definition~\ref{def:tower}. Through the isometries $V_n$ the spaces $K_n$
become an increasing sequence of subspaces of $\ell^2$ with dense union, and
the operators $T_n$, extended by $0$ to the orthogonal complement of $K_n$,
converge strongly to an operator $T$ on $\ell^2$, the \emph{limit operator}
of the tower (Theorem~\ref{thm:towers}(a)). The passage from $K_n$ to
$K_{n+1}$ is either a \emph{separation step} or a \emph{conversion step};
two separation steps are followed by one conversion step, and so on
periodically.

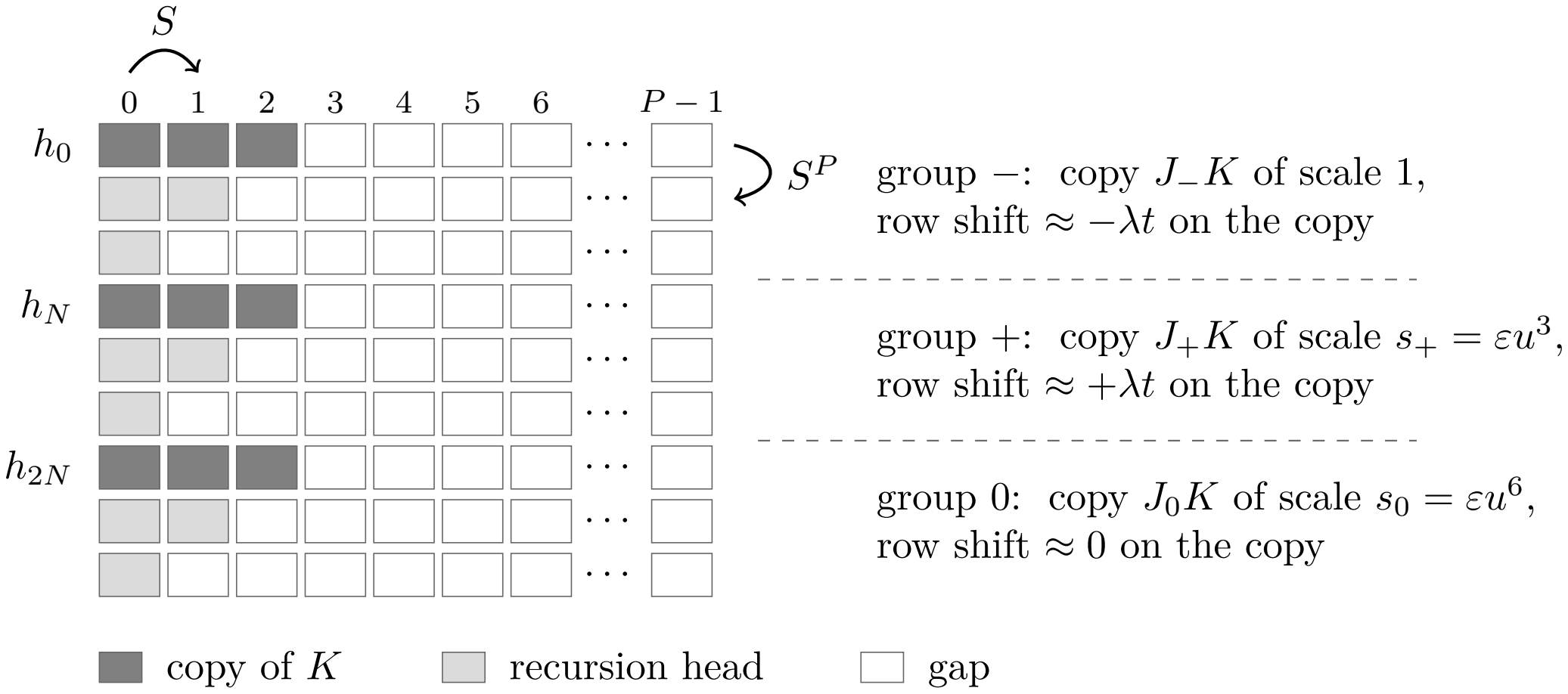
\begin{figure}[t]
\centering
\begin{tikzpicture}[x=0.6cm,y=0.47cm,font=\small,
  box/.style={draw=black!60,line width=0.3pt},
  cp/.style={box,fill=black!50},
  rc/.style={box,fill=black!14},
  gp/.style={box,fill=white}]
 \foreach \g in {0,1,2}{
  \foreach \j in {0,1,2}{
   \pgfmathtruncatemacro{\r}{3*\g+\j}
   \pgfmathtruncatemacro{\hd}{3-\j}
   \foreach \i in {0,...,6}{
    \ifnum\i<\hd
     \ifnum\j=0 \draw[cp] (\i,-\r) rectangle ++(0.88,0.8);
     \else \draw[rc] (\i,-\r) rectangle ++(0.88,0.8);\fi
    \else \draw[gp] (\i,-\r) rectangle ++(0.88,0.8);\fi}
   \node at (7.45,-\r+0.4) {$\cdots$};
   \draw[gp] (8.05,-\r) rectangle ++(0.88,0.8);}}
 \draw[dashed,black!60] (9.6,-2.1) -- (19.2,-2.1);
 \draw[dashed,black!60] (9.6,-5.1) -- (19.2,-5.1);
 \foreach \i in {0,...,6}{\node[font=\scriptsize] at (\i+0.44,1.2) {$\i$};}
 \node[font=\scriptsize] at (8.49,1.2) {$P-1$};
 \node[anchor=east] at (-0.15,0.4) {$h_0$};
 \node[anchor=east] at (-0.15,-2.6) {$h_N$};
 \node[anchor=east] at (-0.15,-5.6) {$h_{2N}$};
 \draw[->,thick] (0.44,1.75) .. controls (0.75,2.3) and (1.13,2.3) ..
   (1.44,1.75) node[midway,above] {$S$};
 \draw[->,thick] (9.25,0.4) .. controls (9.95,0.2) and (9.95,-0.4) ..
   (9.25,-0.6) node[midway,right] {$S^P$};
 \node[anchor=west,align=left] at (11.1,-0.6)
   {group $-$:\ \ copy $J_-K$ of scale $1$,\\
    row shift $\approx-\lambda t$ on the copy};
 \node[anchor=west,align=left] at (11.1,-3.6)
   {group $+$:\ \ copy $J_+K$ of scale $s_+=\eps u^3$,\\
    row shift $\approx+\lambda t$ on the copy};
 \node[anchor=west,align=left] at (11.1,-6.6)
   {group $0$:\ \ copy $J_0K$ of scale $s_0=\eps u^6$,\\
    row shift $\approx0$ on the copy};
 \draw[cp] (0,-9.6) rectangle ++(0.62,0.56);
 \node[anchor=west,text height=1.5ex,text depth=.25ex] at (0.75,-9.32)
  {copy of $K$};
 \draw[rc] (5.0,-9.6) rectangle ++(0.62,0.56);
 \node[anchor=west,text height=1.5ex,text depth=.25ex] at (5.75,-9.32)
  {recursion head};
 \draw[gp] (11.1,-9.6) rectangle ++(0.62,0.56);
 \node[anchor=west,text height=1.5ex,text depth=.25ex] at (11.85,-9.32)
  {gap};
\end{tikzpicture}
\caption{The grid $\cG_\eps$ of the separation step
(Definition~\ref{def:gadget}), for a block $(K,t,e)$ of dimension $d=3$.
Each box stands for one vector of an orthonormal basis of the new space
$E$; there are $3d$ rows of length $P$. The chain $h_0,h_1,\dots,h_{3N-1}$
of $E$, where $N=dP$, runs along the rows, from left to right and from the
top row to the bottom row: the operator $S$ moves a chain vector one box to
the right, and the row shift $S^P$ moves it one row down. The first row of
each group begins with a copy of $K$: for $i<d$ we have $h_i=J_-t^ie$,
$h_{N+i}=s_+J_+t^ie$, and $h_{2N+i}=s_0J_0t^ie$. The recursion heads make the
row shift act on the three copies as $-\lambda t$, as $+\lambda t$, and as
$0$, up to small errors; in the gaps, $S$ is a weighted shift. The first two
groups, with $\eps=1$, form the grid of~\cite[Proposition~3.1]{BCNR}
(compare~\cite[Figure~1]{BCNR}).}
\label{fig:grid}
\end{figure}

\emph{Separation steps and cyclic vectors.} Every nonzero vector is
cyclic for $T$ if and only if for all unit vectors $x,y\in\ell^2$ there is a
polynomial $p$ with $\ip{p(T)x}{y}\ne0$. Within one block $(E,S,h_0)$,
with chain $h_k=S^kh_0$, this is a matter of positions along the chain: if
$h_k$ is the first chain vector which occurs in the expansion of a vector
$v$, then the vectors $g(S)v$, where $g$ runs through the polynomials, fill
the span of $h_k,h_{k+1},\dots$\,. So some polynomial in $S$ carries $v$ to
a vector which is not orthogonal to $w$, as soon as $v$ has a component
early in the chain and $w$ has one late in the chain. A separation step
arranges this for all pairs of vectors at once. The new space $K_{n+1}$
contains two orthogonal copies $J_-K_n$ and $J_+K_n$ of $K_n$, the first at
the beginning of its chain and the second further on, and $K_n$ is embedded
diagonally: $V_n=(J_-+J_+)/\sqrt2$. Thus a vector of $K_{n+1}$ which is
close to $V_nK_n$ has components of nearly the same size in the two copies,
one early in the chain and one late. This leads to a lower bound
$\re\ip{g(T_{n+1})v}{w}\ge\mu$, with a suitable polynomial $g$, for all
vectors $v$ and $w$ of bounded norm such that the component of $v$ in the
first copy and that of $w$ in the second copy are not small
(Proposition~\ref{prop:gadget}(e)). The number $\mu>0$ comes from a
compactness argument, and it depends on the level.

This lower bound has to survive the passage to the higher levels, and for
this a separation step has a second property. A power of $T_{n+1}$ acts on
the two copies approximately as $-\lambda T_n$ and as $+\lambda T_n$, where
$\lambda\ge2$ is a parameter. Because the two signs are opposite, there are
polynomials in $T_{n+1}$ which act approximately as $T_n^2$ on one of the
copies and as $0$ on the other. Hence, for any two polynomials $p_-$ and
$p_+$ which are divisible by $z^2$, a single polynomial in $T_{n+1}$ acts
approximately as $p_-(T_n)$ on the first copy and as $p_+(T_n)$ on the
second (Proposition~\ref{prop:gadget}(d)). With this property a lower bound
obtained at one level is carried to every higher level $N$, by an average
over all the ways of descending from $K_N$ through first or second copies,
and the total error is small compared with $\mu$ (Lemma~\ref{lem:paths} and
(H4) of Definition~\ref{def:tower}). In
the limit, $\re\ip{p(T)x}{y}>0$ for some polynomial $p$
(Proposition~\ref{prop:cyclic}). This is the mechanism of the coupled-block
construction~\cite{ClaudeISP}, in the form which it has in~\cite{BCNR}; a
motivated account of it, in the setting of~\cite{ClaudeISP}, is given
in~\cite{TaoISP}. We do not change the mechanism, but whatever we do to the
separation step has to respect it.

\emph{Conversion steps and hypercyclic vectors.} A conversion step has a
\emph{target}, a polynomial $q$. In the new block, a power of the new
operator acts on the copy $V_nK_n$ approximately as $q(T_n)$ acts on $K_n$,
and its norm is under control. If one target $q$ is used at infinitely many
levels, the corresponding powers of the limit operator converge strongly to
$q(T)$; so the closure of every orbit is invariant under $q(T)$. Since the
targets run through a dense set of polynomials and every nonzero vector is
cyclic, every nonzero vector is hypercyclic. In~\cite{BCNR} the powers in
question are powers of $T_{n+1}$, and the orbits are those of $T$. Here
they will be powers of $f(T_{n+1})$, and the orbits will be those of
$R=f(T)$ (Definition~\ref{def:convstep}, Theorem~\ref{thm:towers}(c)
and~(d)).

\emph{Forms on a tower.} Let $(K,t,e)$ be a block of dimension $d$. A
bilinear form $\beta$ on $K$ is balanced for $t$ if and only if
$\beta(t^ie,t^je)$ depends on $i+j$ only $(i,j\ge0)$, that is, if and
only if
\begin{equation}\label{eq:intro-hankel}
 \beta(t^ie,t^je)=\psi_{i+j}\qquad(0\le i,j<d)
\end{equation}
for some numbers $\psi_0,\psi_1,\dots$ with $\psi_m=0$ for $m\ge d$
(Lemma~\ref{lem:hankel}). Such a form is a \emph{Hankel form}, and the
sequence $\psi$ is its \emph{symbol}; the numbers $\psi_0,\dots,\psi_{d-1}$
are arbitrary. So every block carries many balanced forms, and the task is
to choose one on each block of a tower in such a way that they fit
together. Lemma~\ref{lem:limitform} says what is needed. Suppose that
$\beta_n$ is a bilinear form on $K_n$ which is balanced for $T_n$, that the
norms $\norm{\beta_n}$ are bounded, and that $\beta_{n+1}(V_nx,V_ny)$
differs from $\beta_n(x,y)$, for unit vectors $x,y\in K_n$, by an error
whose sum over all $n$ is less than $\abs{\beta_0(e_0,e_0)}$. Then the forms
$\beta_n$ converge to a bounded bilinear form on $\ell^2$ which is balanced
for $T$, hence for $R=f(T)$, and which is not zero. So statement~(iii) of
Theorem~\ref{thm:main} comes down to a problem about a single step of the
tower:
\begin{equation*}\tag{P}\label{eq:intro-P}
\parbox{0.86\textwidth}{\itshape Given a block $(K,t,e)$ and a bilinear form
$\beta_K$ on $K$ which is balanced for $t$, construct the new block
$(E,S,\cdot\,)$ and the isometry $V\colon K\to E$ of a separation step, or of
a conversion step, together with a bilinear form $\beta$ on $E$ which is
balanced for $S$, in such a way that $\beta(Vx,Vy)$ is equal to
$\beta_K(x,y)$, or very close to it, and that $\norm\beta$ exceeds
$\norm{\beta_K}$ by as little as we wish.}
\end{equation*}
Of the two requirements on $\beta$, the one on the norm is the more
demanding. The new space is much larger than $K$, and its chain is very far
from orthonormal; and a Hankel form $\beta$ with symbol $\chi$, on a block
with chain $(h_k)$, satisfies
$\abs{\chi_{k+l}}=\abs{\beta(h_k,h_l)}\le\norm\beta\,\norm{h_k}\norm{h_l}$.
So the symbol of a form of moderate norm has to be small wherever the chain
vectors are small.

\emph{The separation step: an obstruction, and a third copy.}
In~\cite{BCNR} the new block $(E,S,h_0)$ of a separation step is given by a
\emph{grid}; Figure~\ref{fig:grid} shows the grid that we shall use. An
orthonormal basis of $E$ is arranged in rows of equal length $P$. The chain
$h_0,h_1,h_2,\dots$ of $E$ runs through the rows one after the other, so
that $S$ moves a chain vector one place to the right and the power $S^P$,
the \emph{row shift}, moves it one row down. The rows form \emph{groups} of
$d=\dim K$ consecutive rows, two of them in~\cite{BCNR}, and the first row
of each group begins with a copy of $K$. Let $N=dP$ be the number of chain
vectors of a group. Then
\begin{equation}\label{eq:intro-copies}
 J_-t^ie=h_i,\qquad J_+t^ie=s_+^{-1}h_{N+i}\qquad(0\le i<d),
\end{equation}
where $s_+>0$ is a small number, the \emph{scale} of the second group. The
rest of a group serves two purposes. The other rows of the group begin with
a short part which is defined by a recursion; it makes the row shift act on
the copy as $-\lambda t$ in the first group and as $+\lambda t$ in the
second, up to small errors. The long remainder of each row is a
\emph{gap}. There $S$ is a weighted shift
with a weight slightly larger than $1$, and the norms of the chain vectors
grow by a very large factor along the row. The gaps serve to pass from one
row to the next at the cost of a small perturbation; they may be compared
with the lay-off intervals of the operators of Read's
type~\cite[Section~2.1]{GrivauxRoginskaya2014}.

Now let $\beta$ be a bilinear form on $E$ which is balanced for $S$, and
let $\chi$ be its symbol, so that $\beta(h_k,h_l)=\chi_{k+l}$. By
\eqref{eq:intro-copies}, for $0\le i,j<d$,
\begin{equation}\label{eq:intro-three}
\begin{aligned}
 \beta(J_-t^ie,J_-t^je)&=\chi_{i+j},\\
 \beta(J_-t^ie,J_+t^je)&=s_+^{-1}\,\chi_{N+i+j},\\
 \beta(J_+t^ie,J_+t^je)&=s_+^{-2}\,\chi_{2N+i+j}.
\end{aligned}
\end{equation}
We want $\beta$ to agree with $\beta_K$ on the diagonal copy $VK$ of $K$,
where $V=(J_-+J_+)/\sqrt2$. This is the case if $\beta$ restricts to
$\beta_K$ on each of the two copies and vanishes on pairs of vectors from
different copies, that is, if
\begin{equation}\label{eq:intro-want}
 \chi_m=\psi_m,\qquad\chi_{N+m}=0,\qquad\chi_{2N+m}=s_+^2\,\psi_m
 \qquad(0\le m\le2d-2),
\end{equation}
where $\psi$ is the symbol of $\beta_K$. But in~\cite{BCNR} the chain of
$E$ has $2N$ vectors, so that $\chi_m=0$ for $m\ge2N$. The third condition
in \eqref{eq:intro-want} cannot be met: every form which is balanced for
$S$ vanishes on the second copy. Loosely speaking, a balanced form sees
the second copy only through the part of the chain which lies as far
beyond the second copy as the second copy lies beyond the first, and
in~\cite{BCNR} the chain has no such part.

We therefore make the chain longer. We append a third group of $d$ rows.
It begins with a third copy $J_0K$ of $K$, of scale $s_0$; that is,
$J_0t^ie=s_0^{-1}h_{2N+i}$ for $i<d$. Now the chain has $3N$ vectors, and
\eqref{eq:intro-want} can be imposed. There is a price, which is read off
in the same way as \eqref{eq:intro-three}: since
$\beta(J_-t^ie,J_0t^je)=s_0^{-1}\chi_{2N+i+j}=(s_+^2/s_0)\,\psi_{i+j}$,
\begin{equation}\label{eq:intro-coupling}
 \beta(J_-x,J_0y)=\frac{s_+^2}{s_0}\,\beta_K(x,y)\qquad(x,y\in K).
\end{equation}
So the form couples the first copy with the third, and this coupling adds
to its norm. It cannot be avoided, but it can be made small. In the
estimates of~\cite{BCNR} for the separation step, as we use them
(Lemma~\ref{lem:multigroup}), the scales decrease from each group to the
next by a factor $u^3$ at least, where $u$ is a small parameter of the
grid. So $s_0\le u^3s_+$, and the number $s_+^2/s_0$ in
\eqref{eq:intro-coupling} is at least $s_+/u^3$. With the scale $s_+=u^3$
of~\cite{BCNR} it would be at least $1$, and the norm of the form would
grow by a fixed factor at every separation step
(Remark~\ref{rem:price}). We therefore take the second group smaller than
it is in~\cite{BCNR}: with a new parameter $\eps\in(0,1]$,
\[
 s_+=\eps u^3,\qquad s_0=\eps u^6,\qquad\text{so that}\qquad
 \frac{s_+^2}{s_0}=\eps .
\]
This is the grid $\cG_\eps$ of Definition~\ref{def:gadget}. The third
group plays no role in the mechanism described above; its recursion has the
coefficient $0$ in place of $\mp\lambda$. And the estimates
of~\cite{BCNR} for the separation step hold for $\cG_\eps$ with bounds
which do not depend on $\eps$, apart from the number $\mu$, because a
smaller scale only helps them (Proposition~\ref{prop:gadget}).

It remains to choose the symbol $\chi$ on the rest of the chain. We choose
it so that, on the first group and on the second, the form treats a step
down by one row in the way in which the row shift acts on the copy, as a
multiplication by $-\lambda t$ and by $+\lambda t$. We call the form
obtained in this way the \emph{row form} of $\cG_\eps$
(Section~\ref{sec:BM}). In the orthonormal basis of the grid, its matrix is
the matrix of $\beta_K$ on each of the copies $J_-K$ and $J_+K$, plus a
remainder, which contains the coupling \eqref{eq:intro-coupling}. The norm
of the remainder is at most the sum of a term which decreases exponentially
with the row length $P$ and of a term proportional to $\eps$, with a factor
which depends on $P$ (Proposition~\ref{prop:gadgetform}). So the row form
solves problem~\eqref{eq:intro-P} for the separation step. The
compatibility is exact, $\beta(Vx,Vy)=\beta_K(x,y)$
(Lemma~\ref{lem:gadgetcompat}), and the norm of the form increases by as
little as we wish, if first $P$ is chosen large and then $\eps$ small.

\emph{Invertibility, and a conversion step for $f(T)$.} As we said in
Section~\ref{subsec:outline}, the passage from $T$ to $R=f(T)$ costs nothing
for cyclic vectors and for balanced forms, but it requires conversion steps
for powers of $f(T_{n+1})$. In the new block $(E,S,\cdot\,)$ of such a step,
with the isometry $J\colon K\to E$, a power $f(S)^c$ has to act on the copy
$JK$ approximately as $q(t)$ acts on $K$, and its norm has to be controlled
(Definition~\ref{def:convstep}). The conversion step of~\cite{BCNR} is
realized by a grid in which $S^c$ is the row shift. The row shift is of no
direct use here, since
\[
 f(S)^c=\sum_{k=0}^c\binom ck(1-\alpha)^{c-k}\alpha^k\,S^k
\]
is a convex combination of all the powers $S^0,\dots,S^c$. We start instead
from
an elementary remark: if $S_0$ is a diagonalizable operator, and all its
eigenvalues $\zeta$ satisfy the equation $f(\zeta)^c=q(\zeta)$, then
$f(S_0)^c=q(S_0)$ holds exactly. The construction has three parts
(Section~\ref{sec:conversion}).

First we need such an operator $S_0$, the \emph{model}, which in addition
contains a copy of $K$ on which polynomials of low degree in $S_0$ act
almost as the same polynomials in $t$ act on $K$. Consider the operator on
$K\oplus\ell^2$ which acts as $t$ on $K$ and as a weighted shift of weight
$\rho$ on $\ell^2$, where $\rho$ is slightly larger than $1$, the two
summands being coupled with a small weight; it resembles a row of a grid
with a gap of infinite length. Its adjoint has an eigenvector with
eigenvalue $\bar\zeta$ for every $\zeta$ with $0<\abs\zeta<\rho$. The model
is the compression of this operator to the span of finitely many of these
eigenvectors. It is diagonalizable, and its eigenvalues, the \emph{nodes},
are at our disposal; when the nodes are many, $K$ is almost contained in
that span (Proposition~\ref{prop:cv-model}). The nodes have to be solutions
of the equation $f(\zeta)^c=q(\zeta)$ of modulus less than $\rho$. If $c$
is large, a solution $\zeta$ at which $q$ is not small satisfies
$\abs{f(\zeta)}=\abs{q(\zeta)}^{1/c}\approx1$, and the circle
$\{\zeta:\abs{f(\zeta)}=1\}$ encloses the unit disc and touches the unit
circle at the point $1$ only. So we take the nodes close to $1$; the
equation has many solutions there as soon as $q(1)\ne0$
(Lemma~\ref{lem:cv-roots}). This is the reason why the targets of our
conversion steps are the polynomials $q$ with $q(1)\ne0$; they still form a
dense set.

Next, a block requires a nilpotent operator, and the model is
diagonalizable. But on a space of large dimension a nilpotent operator can
have approximate eigenvalues far from $0$: for the truncated shift on
$\C^N$, every point of the unit circle is an eigenvalue up to an error
$N^{-1/2}$. We replace each eigenvalue $\zeta$ of the model by a nilpotent
operator $N_\zeta$ on $\C^N$, a function of the truncated shift, which has
$\zeta$ as an approximate eigenvalue and satisfies
$\norm{f(N_\zeta)}\le\abs{f(\zeta)}$ (Lemma~\ref{lem:cv-Nzeta}). A
similarity then turns the orthogonal sum of the operators $N_\zeta$ into a
nilpotent operator $Q$ which is close to an extension of $S_0$
(Proposition~\ref{prop:cv-nilpotent}). Finally, the new block is the cyclic
subspace of $Q$ which is generated by the image of $e$.

Balanced forms pass through all three parts. On the model there is a form,
given by a formula, which is balanced for $S_0$ and which extends $\beta_K$
up to an error that tends to $0$ as the number of nodes grows
(Theorem~\ref{thm:cv-modelform}). A form which is balanced for a
diagonalizable operator with distinct eigenvalues is diagonal with respect
to its eigenvectors, and each $N_\zeta$ is a polynomial in the truncated
shift, for which the form $(x,x')\mapsto\sum_{j<N}x_jx'_{N-1-j}$ is
balanced; so the form of the model extends to a form which is balanced for
$Q$ and has the same norm. And a balanced form restricts to a balanced form
on an invariant subspace. In this way problem~\eqref{eq:intro-P} is solved
for the conversion step, up to an error as small as we wish
(Theorem~\ref{thm:conversion-form}). In contrast with the separation step,
the compatibility is not exact, the new operator is not given in an
orthonormal basis, and the new block is very large
(Remark~\ref{rem:cv-order}).

\emph{The order of the choices.} At every level finitely many parameters
are chosen, one after the other. Each of them is subject to a lower bound
or to an upper bound in terms of the data of that level and of the
parameters chosen before it, and no later choice restricts an earlier one
(Table~\ref{tab:order}, Lemma~\ref{lem:construction}). This is what allows
us to work with constants for which no estimate is available, such as the
numbers $\mu$ above, and with constants which become very large from one
level to the next, such as those which measure how far the chain of
$K_{n+1}$ is from an orthonormal basis: at the next level they are data.
Compared with~\cite{BCNR}, the forms add two things at a separation level:
a further lower bound for the row length $P$, and then the choice of
$\eps$, which has to be small. The bounds of the separation step do not
depend on $P$ and $\eps$, apart from the number $\mu$, which is fixed after
them. At a conversion level, the
exponent $c$ and the dimension of the new block have to be large.

\subsection{What is taken from \texorpdfstring{\cite{BCNR}}{[BCNR]}}
\label{subsec:bcnr}
The framework of this paper is that
of the preprint~\cite{BCNR}, in the version arXiv:2612.17942v1: blocks,
grids, comparison operators, and tests; the separation
step~\cite[Proposition~3.1]{BCNR}, whose proof we extend to grids with more
groups; and the arguments of~\cite[Section~5]{BCNR}, by which all nonzero
vectors are cyclic, and then hypercyclic, for the limit operator of a
tower. Our towers are not those of~\cite{BCNR}, so the results
of~\cite{BCNR} do not apply to them as stated. We therefore adapt the
arguments that we need and give them in full, naming the source of each.
This keeps the paper self-contained: the proof of Theorem~\ref{thm:main}
does not depend on any result of~\cite{BCNR}. The only part of the paper
that uses results of~\cite{BCNR} is
Appendix~\ref{app:bcnr}: it is about the operators of~\cite{BCNR}
themselves, it is not used in the proof of Theorem~\ref{thm:main}, and
what it takes from~\cite{BCNR} is listed in the proof of
Corollary~\ref{cor:bw-HC}. The conversion step (Section~\ref{sec:conversion}),
which does not use~\cite{BCNR}, and the forms (Sections~\ref{sec:forms},
\ref{sec:BM}, and~\ref{sec:conversion}) are new.

The notation follows~\cite{BCNR} as well: an object of this paper which
also occurs there has the letter of~\cite[Table~1]{BCNR}, except that the
boundary sum, denoted by $\beta$ in~\cite{BCNR}, is $\bd$ here.
Section~\ref{sec:conversion} has its own notation, and some of its letters
have another meaning in the conversion step of~\cite{BCNR}.

\subsection{Organization}\label{subsec:organisation}
Section~\ref{sec:forms} contains the facts on balanced forms.
Section~\ref{sec:towers} defines conversion steps and towers, and proves
that every nonzero vector is hypercyclic for $f(T)$ and for $f(T)^*$ when
$T$ is the limit operator of a tower. Section~\ref{sec:gadget} treats the
separation step and Section~\ref{sec:BM} its forms.
Section~\ref{sec:conversion} constructs the conversion step with its form.
Section~\ref{sec:proof} assembles the tower and proves
Theorem~\ref{thm:main}. Appendix~\ref{app:bcnr} shows that the operators
of~\cite{BCNR} satisfy the Hypercyclicity Criterion.
Sections~\ref{sec:towers}, \ref{sec:gadget}--\ref{sec:BM},
and~\ref{sec:conversion} can be read independently of one another:
Sections~\ref{sec:gadget} and~\ref{sec:BM} do not use
Section~\ref{sec:towers}, and Section~\ref{sec:conversion} uses from it
only Definition~\ref{def:convstep} and the notation fixed at its beginning.

\section{Balanced bilinear forms}\label{sec:forms}

This section contains what we need about balanced forms in general. Its
last result, Lemma~\ref{lem:limitform}, reduces statement~(iii) of
Theorem~\ref{thm:main} to problem~\eqref{eq:intro-P} of
Section~\ref{subsec:informal}, which is solved in Section~\ref{sec:BM} for
the separation steps and in Section~\ref{sec:conversion} for the conversion
steps.

Definition~\ref{def:balanced} and Lemma~\ref{lem:balanced} are stated for a
topological vector space $X$, as in~\cite{Shkarin2008}; we shall apply them
to Hilbert spaces only. An \emph{operator} on $X$ is a continuous linear
map, and a bilinear form $\beta\colon X\times X\to\C$ is \emph{continuous}
if it is jointly continuous. On a normed space this means that
\[
 \norm\beta=\sup\{\abs{\beta(x,y)}:\norm x\le1,\ \norm y\le1\}<\infty ,
\]
and we then also say that $\beta$ is \emph{bounded}.

\begin{definition}\label{def:balanced}
Let $T$ be an operator on $X$. A continuous bilinear form $\beta$ on $X$ is
\emph{balanced for $T$} if $\beta(Tx,y)=\beta(x,Ty)$ for all $x,y\in X$.
Then $\beta(p(T)x,y)=\beta(x,p(T)y)$ for every polynomial $p$.
\end{definition}

In the terminology of Shkarin~\cite{Shkarin2008}, $T$ is then
\emph{$\beta$-symmetric}. The classical example is the forward shift $S$ on
the Hardy space $H^2$: for every $\lambda$ in the open unit disc the form
$\beta(F,G)=(FG)(\lambda)$ is balanced, since $\beta(SF,G)$ and
$\beta(F,SG)$ both equal $\lambda F(\lambda)G(\lambda)$.

The next lemma says in two ways that an operator with a nonzero balanced
form is not weakly mixing. Part~(a) says that $T\oplus T$ is not
hypercyclic, and not even cyclic. It
is~\cite[Proposition~13.14]{Shkarin2008}, which is stated for topological
vector spaces and assumes only separate continuity of the form. Part~(b)
says that $T$ is not weakly mixing. Here the definition of the Introduction
is used on a topological vector space $X$: $T$ is weakly mixing if
$T\oplus T$ is topologically transitive on $X\oplus X$, that is, if for all
nonempty open
sets $U_1,U_2,V_1,V_2\subseteq X$ there is $n\ge0$ such that $T^n(U_1)$
meets $V_1$ and $T^n(U_2)$ meets $V_2$. On a separable Fr\'echet space,
$T\oplus T$ is topologically transitive if and only if it is hypercyclic,
by Birkhoff's transitivity theorem (see the beginning
of~\cite[Chapter~4]{BayartMatheronBook}), and there (b) follows from (a); but
the proof of (b) uses neither completeness nor separability. We include
both short proofs.

\begin{lemma}\label{lem:balanced}
Let $X$ be a Hausdorff topological vector space, let $T$ be an operator on
$X$, and let $\beta\ne0$ be a continuous bilinear form on $X$ which is
balanced for $T$.
\begin{enumerate}[label=\textup{(\alph*)}]
\item $T\oplus T$ has no cyclic vector; in particular it is not
 hypercyclic.
\item $T\oplus T$ is not topologically transitive, that is, $T$ is not
 weakly mixing.
\item If $T$ is invertible, then $\beta$ is also balanced for $T^{-1}$.
\end{enumerate}
\end{lemma}

\begin{proof}
(a) Suppose that $(x,y)\in X\oplus X$ is cyclic for $T\oplus T$. Then the
vectors $(p(T)x,p(T)y)$, where $p$ runs through the polynomials, are dense in
$X\oplus X$, so a continuous linear functional on $X\oplus X$ which vanishes
at all of them is zero. The functional
$(a,b)\mapsto\beta(a,y)-\beta(x,b)$ vanishes at them, since
$\beta(p(T)x,y)=\beta(x,p(T)y)$; with $a=0$ this gives $\beta(x,b)=0$ for
every $b\in X$. Now fix $b\in X$. The functional $(a,a')\mapsto\beta(a,b)$
vanishes at them as well, since $\beta(p(T)x,b)=\beta(x,p(T)b)=0$. So
$\beta(a,b)=0$ for all $a,b\in X$, that is, $\beta=0$, a contradiction.

(b) Since $\beta\ne0$ and $\beta$ is bilinear, there are $a,b\in X$ with
$\beta(a,b)=1$. By joint continuity of $\beta$ at $(0,0)$ and at $(a,b)$
there is an open neighborhood $W$ of $0$ such that
$\abs{\beta(w,w')}<\frac12$ and $\abs{\beta(a+w,b+w')-1}<\frac12$ for all
$w,w'\in W$. Put $U_1=a+W$, $V_1=W$, $U_2=W$, and $V_2=b+W$. Suppose that
for some $n\ge0$ the set $T^n(U_1)$ meets $V_1$ and $T^n(U_2)$ meets $V_2$,
and choose $x\in U_1$ with $T^nx\in V_1$ and $y\in U_2$ with
$T^ny\in V_2$. Then $\beta(T^nx,y)=\beta(x,T^ny)$, where the left-hand side
has modulus less than $\frac12$ (both $T^nx$ and $y$ lie in $W$) and the
right-hand side has modulus greater than $\frac12$ ($x\in a+W$,
$T^ny\in b+W$). This is impossible. So there is no such $n$, and
$T\oplus T$ is not topologically transitive.

(c) We have
$\beta(T^{-1}x,y)=\beta(T^{-1}x,TT^{-1}y)=\beta(TT^{-1}x,T^{-1}y)
=\beta(x,T^{-1}y)$.
\end{proof}

\subsection{Hankel forms on blocks}

A \emph{block} is a triple $(K,t,e)$, where $K$ is a complex Hilbert space
of finite dimension $d\ge1$, $t$ is a nilpotent operator on $K$, and $e$ is a
cyclic vector for $t$ with $\norm e=1$; thus $e,te,\dots,t^{d-1}e$ is a basis
of $K$ and $t^d=0$. (This is the notion of~\cite[Section~2.a]{BCNR}, where
$e$ is not normalized.) The operator $t$ maps each vector of this basis to
the next one, and the last one to $0$: the basis is the Jordan chain
generated by $e$. We call it the \emph{Jordan chain} of the block, or its
\emph{chain}. Let $\xi_0,\dots,\xi_{d-1}$ be the
coordinate functionals of this basis, so that $v=\sum_{i<d}\xi_i(v)\,t^ie$,
and put
\[
 \kappa=\sum_{i<d}\norm{\xi_i},\qquad\kappa'=\sum_{i<d}\norm{t^ie}.
\]
If a linear map $A$ from $K$ into a normed space satisfies
$\norm{At^ie}\le C$ for all $i<d$, then $\norm A\le\kappa C$. For a
polynomial $p(z)=\sum_jp_jz^j$ we write $\one p=\sum_j\abs{p_j}$; thus
$\one{pp'}\le\one p\,\one{p'}$ for polynomials $p,p'$.

\begin{lemma}\label{lem:hankel}
Let $(K,t,e)$ be a block of dimension $d$.
\begin{enumerate}[label=\textup{(\alph*)}]
\item If $\beta$ is a bilinear form on $K$ balanced for $t$, then
 $\beta(t^ie,t^je)=\psi_{i+j}$ for $0\le i,j<d$, where
 $\psi_m=\beta(e,t^me)$; in particular $\psi_m=0$ for $m\ge d$, and $\beta$
 is symmetric.
\item Conversely, for every $(\psi_0,\dots,\psi_{d-1})\in\C^d$, extended by
 $\psi_m=0$ for $m\ge d$, the formula $\beta(t^ie,t^je)=\psi_{i+j}$
 $(0\le i,j<d)$ defines a bilinear form on $K$ which is balanced for $t$.
\item In the situation of \textup{(b)}, put $\psi(p)=\sum_mp_m\psi_m$ for
 $p=\sum_mp_mz^m\in\C[z]$. Then $\beta(p(t)e,p'(t)e)=\psi(pp')$ for all
 polynomials $p,p'$.
\end{enumerate}
\end{lemma}

We call $\psi$ the \emph{symbol} of $\beta$, and $\beta$ the \emph{Hankel
form} with symbol $\psi$.

\begin{proof}
(a) Moving $t$ from the first variable of $\beta$ to the second, $i$ times,
gives
$\beta(t^ie,t^je)=\beta(e,t^{i+j}e)$, and $t^me=0$ for $m\ge d$. The right-hand
side is symmetric in $i,j$. (b) Define $\beta$ on the basis and extend
bilinearly. For $0\le i,j<d$, $\beta(t\cdot t^ie,t^je)=\psi_{i+j+1}=
\beta(t^ie,t\cdot t^je)$; if $i=d-1$ (or $j=d-1$) one of the two sides is
$\beta(0,\cdot)=0$ (or $\beta(\cdot,0)=0$) by $t^de=0$, and the other is
$\psi_{d+j}=0$ (or $\psi_{d+i}=0$). (c) follows by bilinearity, since both
sides vanish on monomials $z^m$ with $m\ge d$.
\end{proof}

Balanced forms go back to the first hypercyclic operators $T$ with
$T\oplus T$ not hypercyclic. De la Rosa and Read~\cite{deLaRosaRead2009}
build a norm on
$\spn\{T^ne_0:n\ge0\}$, where $e_0$ is a cyclic vector, together with a
linear functional $\varphi$, $\varphi(e_0)=1$, that is continuous for an
auxiliary ``square norm''; this continuity makes
$(p(T)e_0,p'(T)e_0)\mapsto\varphi((pp')(T)e_0)$ a continuous bilinear form,
which is balanced and is a Hankel form in the basis $(T^ne_0)$, as in
Lemma~\ref{lem:hankel}.

\begin{lemma}\label{lem:matrix}
Let $E$ be a Hilbert space with a finite orthonormal basis
$(\phi_k)_{k\in I}$, and let $\beta$ be a bilinear form on $E$ with matrix
$B=(\beta(\phi_k,\phi_l))_{k,l\in I}$.
\begin{enumerate}[label=\textup{(\alph*)}]
\item $\norm\beta=\norm B$, the operator norm of $B$ on $\ell^2(I)$.
\item If $\abs{B_{kl}}\le M$ for all $k,l$, and every row and every column of
 $B$ has at most $N$ nonzero entries, then $\norm B\le NM$.
\item Let $(h_a)_{a\in I'}$ be a basis of $E$ with
 $\abs{\beta(h_a,h_b)}\le\bar\chi$ for all $a,b$, and expand
 $\phi_k=\sum_aw_{ka}h_a$. Then $\abs{B_{kl}}\le\norm{w_k}_1\norm{w_l}_1
 \bar\chi$, where $\norm{w_k}_1=\sum_a\abs{w_{ka}}$.
\end{enumerate}
\end{lemma}

\begin{proof}
(a) For $x=\sum_kx_k\phi_k$ and $y=\sum_ly_l\phi_l$ we have
$\beta(x,y)=\sum_{k,l}B_{kl}x_ky_l=\ip{B^\top x}{\bar y}$, where $B^\top$
acts on coordinate vectors, $\bar y=(\bar y_l)_l$, and the inner product is
linear in the first variable; the supremum over unit
vectors $y$ is $\norm{B^\top x}$, and $\norm{B^\top}=\norm B$. (b) is the
Schur test: $\norm B^2\le\max_k\sum_l\abs{B_{kl}}\cdot
\max_l\sum_k\abs{B_{kl}}\le(NM)^2$. (c)~Expanding $\phi_k$ and $\phi_l$ in
the basis $(h_a)$ and using that $\beta$ is bilinear, we get
$B_{kl}=\beta(\phi_k,\phi_l)=\sum_{a,b}w_{ka}w_{lb}\,\beta(h_a,h_b)$, and
hence $\abs{B_{kl}}\le\sum_{a,b}\abs{w_{ka}}\abs{w_{lb}}\,\bar\chi
=\norm{w_k}_1\norm{w_l}_1\bar\chi$.
\end{proof}

\subsection{From block forms to a form on the limit}

The next lemma passes from balanced forms on finite-dimensional spaces to a
balanced form on the limit space. The forms need to be compatible only up
to summable errors. Here a sequence of operators $A_n$ on a Hilbert space
$H$ is said to converge \emph{strongly} to an operator $A$ if $A_nx\to Ax$
in norm for every $x\in H$.

\begin{lemma}\label{lem:limitform}
Let $H$ be a Hilbert space and $T$ an operator on $H$. For $n\ge0$ let
$K_n$ be a finite-dimensional Hilbert space with an operator $T_n$, and let
$V_n\colon K_n\to K_{n+1}$ and $\iota_n\colon K_n\to H$ be isometries with
$\iota_{n+1}V_n=\iota_n$, such that $\bigcup_n\iota_nK_n$ is dense in $H$ and
$\iota_nT_n\iota_n^*\to T$ strongly. Let $\beta_n$ be a bilinear form on $K_n$
balanced for $T_n$, with $M:=\sup_n\norm{\beta_n}<\infty$ and
\begin{equation}\label{eq:almostcompat}
 \abs{\beta_{n+1}(V_nx,V_ny)-\beta_n(x,y)}\le\eps_n\norm x\norm y
 \quad(x,y\in K_n,\ n\ge0),\qquad\sum_{n\ge0}\eps_n<\infty .
\end{equation}
Then there is a unique bounded bilinear form $\beta$ on $H$ with
\begin{equation}\label{eq:limitform}
 \abs{\beta(\iota_nx,\iota_ny)-\beta_n(x,y)}\le\Bigl(\sum_{j\ge n}\eps_j
 \Bigr)\norm x\norm y\qquad\text{for all $n\ge0$ and $x,y\in K_n$.}
\end{equation}
Moreover $\norm\beta\le M$, and $\beta$ is balanced for $T$.
\end{lemma}

In particular, $\beta\ne0$ as soon as
$\abs{\beta_n(x,y)}>\bigl(\sum_{j\ge n}\eps_j\bigr)\norm x\norm y$ for some
$n$ and some $x,y\in K_n$.

\begin{proof}
Put $\widetilde\beta_n(x,y)=\beta_n(\iota_n^*x,\iota_n^*y)$ for $x,y\in H$.
This is a bilinear form on $H$ with $\norm{\widetilde\beta_n}\le M$, and
$\widetilde\beta_n(\iota_nx,\iota_ny)=\beta_n(x,y)$ for $x,y\in K_n$, because
$\iota_n^*\iota_n=I$. The subspaces $\iota_nK_n=\iota_{n+1}V_nK_n$ increase
with $n$, and their union $\mathcal D$ is a dense subspace of $H$.

\emph{Existence.} Let $x,y\in\iota_mK_m$ and $n\ge m$. Then $x=\iota_nx'$ and
$y=\iota_ny'$ with $x',y'\in K_n$, and also $x=\iota_{n+1}V_nx'$,
$y=\iota_{n+1}V_ny'$. So \eqref{eq:almostcompat} gives
\begin{equation}\label{eq:limit-b}
 \abs{\widetilde\beta_{n+1}(x,y)-\widetilde\beta_n(x,y)}
 \le\eps_n\norm x\norm y\qquad(x,y\in\iota_mK_m,\ n\ge m).
\end{equation}
Hence $(\widetilde\beta_n(x,y))_n$ converges for all $x,y\in\mathcal D$. Since
$\norm{\widetilde\beta_n}\le M$ for all $n$ and $\mathcal D$ is dense, it
converges for all $x,y\in H$. The limit
$\beta(x,y)=\lim_n\widetilde\beta_n(x,y)$ is a bilinear form on $H$ with
$\norm\beta\le M$, and summing \eqref{eq:limit-b} over $n\ge m$ gives
\eqref{eq:limitform} at level $m$.

\emph{Uniqueness.} Let $\beta'$ be a bounded bilinear form on $H$ which
satisfies \eqref{eq:limitform}. If $x,y\in\iota_mK_m$ and $n\ge m$, then
$x,y\in\iota_nK_n$, and \eqref{eq:limitform} at level $n$ says that
$\abs{\beta'(x,y)-\widetilde\beta_n(x,y)}\le\bigl(\sum_{j\ge n}\eps_j\bigr)
\norm x\norm y$. Let $n\to\infty$: $\beta'=\beta$ on
$\mathcal D\times\mathcal D$, and therefore on $H\times H$, because both forms
are continuous.

\emph{Balance.} Put $\wT_n=\iota_nT_n\iota_n^*$ and let $x,y\in H$. Since
$\iota_n^*\wT_n=T_n\iota_n^*$ and $\beta_n$ is balanced for $T_n$,
\[
 \widetilde\beta_n(\wT_nx,y)=\beta_n(T_n\iota_n^*x,\iota_n^*y)
 =\beta_n(\iota_n^*x,T_n\iota_n^*y)=\widetilde\beta_n(x,\wT_ny).
\]
Moreover $\abs{\widetilde\beta_n(\wT_nx,y)-\widetilde\beta_n(Tx,y)}\le
M\norm{\wT_nx-Tx}\norm y\to0$, so the left-hand side of the displayed
identity tends to $\beta(Tx,y)$.
In the same way its right-hand side tends to $\beta(x,Ty)$. Hence
$\beta(Tx,y)=\beta(x,Ty)$.
\end{proof}

\section{Towers}\label{sec:towers}

The operator $T$ of Theorem~\ref{thm:main} will be the limit of nilpotent
operators $T_n$ on finite-dimensional spaces $K_n$, each of which contains a
copy of the previous one. This section says what is required of such a
sequence (Definition~\ref{def:tower}) and derives from these requirements
the dynamical part of Theorem~\ref{thm:main}, its statement~(ii)
(Theorem~\ref{thm:towers}). The steps from $K_n$ to $K_{n+1}$ are constructed
in Section~\ref{sec:gadget} (separation steps) and in
Section~\ref{sec:conversion} (conversion steps), and they are assembled in
Section~\ref{sec:proof}; here only the listed properties are used. What
each kind of step is for, and why the proofs of this section work, are
described informally in Section~\ref{subsec:informal}.
The framework is that of~\cite[Section~5]{BCNR}; for the reason given in
Section~\ref{subsec:bcnr} we give the arguments in full and name the source
of each.

Throughout the paper, $0<\alpha<\frac12$ is fixed, and
\[
 f(z)=(1-\alpha)+\alpha z ,
\]
so that $R=f(T)$ in Theorem~\ref{thm:main}. As in Section~\ref{sec:forms},
$\one p=\sum_j\abs{p_j}$ is the coefficient norm of a polynomial
$p(z)=\sum_jp_jz^j$; thus $\norm{p(A)}\le\one p\max\{1,\norm A\}^i$ for every
operator $A$ if $\deg p\le i$. The coefficients of $f^c$ are positive and
their sum is $f(1)^c=1$, so
\[
 \one{f^c}=1\qquad(c\ge0).
\]
The zero polynomial has degree $-\infty$.

A sequence of operators $A_j$ on a Hilbert space converges to $A$ in the
\emph{strong-$*$ topology} if $A_j\to A$ and $A_j^*\to A^*$ strongly
(Section~\ref{sec:forms}). Finally, an index $\pm$ stands for
the two signs, as in~\cite{BCNR}: $W^\pm$ denotes the two operators $W^+$
and $W^-$, a relation which contains $\pm$ is asserted for both signs, and
$\sum_\pm$ is the sum over the two signs, so that
$\sum_\pm a_\pm=a_++a_-$.

\subsection{Tests and conversion steps}\label{subsec:tests}

Let $(K,t,e)$ be a block of dimension $d$ (Section~\ref{sec:forms}) and let
$\theta\in(0,1]$. As in~\cite[Section~5.a]{BCNR} we put
\begin{equation}\label{eq:tests}
 \cT_\theta(K,t)=\bigl\{p\in z^2\C[z]:\deg p<d,\ \one p\le\theta,\
 \norm{p(t)}\le1\bigr\},
\end{equation}
and call the polynomials in this set \emph{tests}. The set
$\cT_\theta(K,t)$ is convex and contains the zero polynomial.

\begin{definition}\label{def:convstep}
Let $(K,t,e)$ be a block of dimension $d$, let $q$ be a polynomial, and let
$\rho>1$ and $\eta>0$. A \emph{conversion step for $(K,t,e)$ with target $q$
and parameters $(\rho,\eta)$} consists of a block $(E,S,v)$, an isometry
$J\colon K\to E$, and an integer $c\ge1$, such that the following hold,
(L1) and (L2) for every polynomial $p$ of degree at most
$d$.
\begin{enumerate}[label=(L\arabic*),leftmargin=3.2em]
\item $\max\bigl\{\norm{p(S)J-Jp(t)},\norm{p(S)^*J-Jp(t)^*}\bigr\}
 \le\eta\one p$.
\item $\norm{p(S)}\le\max\{\norm{p(t)},\rho^d\one p\}+\eta\one p$ and
 $\norm{p(S)-Jp(t)J^*}\le(\rho^d+\eta)\one p$.
\item $\max\bigl\{\norm{f(S)^cJ-Jq(t)},\norm{(f(S)^c)^*J-Jq(t)^*}\bigr\}
 \le\eta$.
\item $\norm{f(S)^c}\le\max\{\norm{q(t)},\rho^{\deg q}\one q\}+\eta$.
\end{enumerate}
\end{definition}

In (L4) the term $\rho^{\deg q}\one q$ is $0$ if $q=0$. Since $J$ is an
isometry, $\dim E\ge d$. In words: $E$ contains the copy $JK$ of $K$. By
(L1) and (L2), polynomials of degree at most $d$ in $S$ and in $S^*$ act on
$JK$, up to an error proportional to $\eta$, as the same polynomials in $t$
and in $t^*$ act on $K$, and their norms are controlled. These are the
estimates~\cite[(2.10)--(2.12)]{BCNR}, which are
\eqref{eq:lownorm}--\eqref{eq:lowcomp} of Lemma~\ref{lem:lowpowers} below,
for a grid with the single copy head $JK$, with $\rho^d$ in place of
$1+\tau$. By (L3) and (L4), the power
$f(S)^c$ of the operator $f(S)=(1-\alpha)I+\alpha S$ acts on $JK$ as $q(t)$
acts on $K$, its adjoint acts there as $q(t)^*$, and its norm is controlled.
In the conversion step of~\cite[Propositions~4.1 and~4.2]{BCNR} it is a power
$S^c$ of $S$ itself that has these properties. We need them for a power of
$f(S)$, because the operator of Theorem~\ref{thm:main} is $R=f(T)$ and not
$T$. In~\cite{BCNR} the cyclic vector of the new block is $Je$; here it is
some unit vector $v$, and the proof of Theorem~\ref{thm:main} does not depend
on its relation to $Je$ (only Appendix~\ref{app:bcnr}, on the towers
of~\cite{BCNR}, assumes $e_{n+1}=V_ne_n$ at the conversion levels, in
(B2)). Conversion steps exist for every block, every target $q$ with $q(1)\ne0$,
and all parameters $\rho>1$ and $\eta\in(0,1]$
(Theorem~\ref{thm:conversion-form}).

The next lemma shows what a conversion step does to tests.

\begin{lemma}[tests across a conversion step]\label{lem:testsconv}
Let $(K,t,e)$ be a block of dimension $d$, let $(E,S,v)$, $J$, and $c$ be a
conversion step for $(K,t,e)$ with parameters $(\rho,\eta)$ and any target,
and let $\theta\in(0,1]$. For all $p_+,p_-\in\cT_\theta(K,t)$ there is
$g\in\cT_\theta(E,S)$ with
\[
 \bigl\lVert g(S)-\tfrac12J\bigl(p_+(t)+p_-(t)\bigr)J^*\bigr\rVert
 \le2(\rho^d+\eta)\theta .
\]
\end{lemma}

\begin{proof}
The proof follows~\cite[Lemma~5.1]{BCNR}. Of the properties of a conversion
step it uses only the second estimate in (L2). Let $p=(p_++p_-)/2$. Then
$p\in\cT_\theta(K,t)$, because this set is convex, and (L2) gives
$\norm{p(S)-Jp(t)J^*}\le(\rho^d+\eta)\one p\le(\rho^d+\eta)\theta$. Put
\[
 g=\frac p{\max\{1,\norm{p(S)}\}} .
\]
Then $z^2$ divides $g$, $\deg g<d\le\dim E$, $\one g\le\one p\le\theta$, and
$\norm{g(S)}\le1$; that is, $g\in\cT_\theta(E,S)$. Since $\norm{p(t)}\le1$,
the operator $Jp(t)J^*$ is a contraction, and so
\[
 \norm{g(S)-p(S)}=\max\{\norm{p(S)}-1,0\}
 \le\norm{p(S)-Jp(t)J^*}\le(\rho^d+\eta)\theta .
\]
The triangle inequality gives the assertion.
\end{proof}

The bound in Lemma~\ref{lem:testsconv} does not become small with $\eta$:
on the orthogonal complement of $JK$ the operator $Jp(t)J^*$ vanishes,
whereas $p(S)$ may be of size $\rho^d\one p$ there. The bound is small only
if $\theta$ is small. For this reason, in the towers constructed in this
paper, as in those of~\cite{BCNR}, every conversion step is preceded by a
separation step which makes the coefficient bound of the tests
small~\cite[Section~5.a]{BCNR}.

\subsection{Towers}\label{subsec:tower}

\begin{definition}\label{def:tower}
A \emph{tower} consists of blocks $(K_n,T_n,e_n)$ of dimensions $d_n$
($n\ge0$) with $(K_0,T_0,e_0)=(\C,0,1)$; isometries
$V_n\colon K_n\to K_{n+1}$; operators $W_n^\pm\colon K_{n+1}\to K_n$; a
nonincreasing sequence $(\tau_n)_{n\ge0}$ in $(0,1]$; numbers
$\eta_{n+1}\in(0,2^{-n-1}]$, $\theta_n\in(0,1]$, and $\nu_{n+1}>0$; numbers
$\mu_{n+1}>0$ for $n\equiv0\pmod3$; and, for $n\equiv2\pmod3$, polynomials
$q_n$ with $\deg q_n<d_n$ and integers $c_n\ge1$; such that, with
$\cT_n=\cT_{\theta_n}(K_n,T_n)$, the following hold for every $n\ge0$.
\begin{enumerate}[label=(H\arabic*),leftmargin=3.2em]
\item For every polynomial $p$ of degree at most $d_n$,
 \begin{gather*}
  \max\bigl\{\norm{p(T_{n+1})V_n-V_np(T_n)},
   \norm{p(T_{n+1})^*V_n-V_np(T_n)^*}\bigr\}\le\eta_{n+1}\one p,\\
  \norm{p(T_{n+1})}\le\max\{\norm{p(T_n)},(1+\tau_n)\one p\}
   +\eta_{n+1}\one p .
 \end{gather*}
\item $d_{n+1}\ge d_n$, and $d_n\to\infty$ as $n\to\infty$.
\item $W_n^\pm V_n=I$, and
 $\frac12\bigl(\norm{W_n^+v}^2+\norm{W_n^-v}^2\bigr)\le\norm v^2$ for
 $v\in K_{n+1}$.
\item For all $p_+,p_-\in\cT_n$ there is $g\in\cT_{n+1}$ with
 \[
  \Bigl\lVert g(T_{n+1})-\tfrac12\sum_\pm(W_n^\pm)^*p_\pm(T_n)W_n^\pm
  \Bigr\rVert\le\nu_{n+1} .
 \]
 Moreover $\sum_{j\ge n_0+2}\nu_j\le\mu_{n_0+1}/4$ for every
 $n_0\equiv0\pmod3$.
\item If $n\equiv0\pmod3$ and $v,w\in K_{n+1}$ satisfy
 $\norm v,\norm w\le2$ and $\norm{W_n^-v},\norm{W_n^+w}\ge\frac12$, then
 there is $g\in\cT_{n+1}$ with $\re\ip{g(T_{n+1})v}{w}\ge\mu_{n+1}$.
\item If $n\equiv2\pmod3$, then $c_n\le d_{n+1}$,
 \begin{gather*}
  \max\bigl\{\norm{f(T_{n+1})^{c_n}V_n-V_nq_n(T_n)},
   \norm{(f(T_{n+1})^{c_n})^*V_n-V_nq_n(T_n)^*}\bigr\}\le\eta_{n+1},\\
  \norm{f(T_{n+1})^{c_n}}\le\max\{\norm{q_n(T_n)},(1+\tau_n)\one{q_n}\}
   +\eta_{n+1} .
 \end{gather*}
\end{enumerate}
\end{definition}

The index $n$ is the \emph{level}. The numbers $\eta_j$, the
\emph{tolerances}, are indexed by $j\ge1$, and $\eta_j\le2^{-j}$. The levels
$n\equiv0$ and $n\equiv1\pmod3$ are called \emph{separation levels} and the
levels $n\equiv2\pmod3$ \emph{conversion levels}, after the steps that will
produce them (Section~\ref{subsec:construction}).

Hypotheses (H1)--(H4) concern every level. By (H1), polynomials of degree at
most $d_n$ in $T_{n+1}$ and in $T_{n+1}^*$ act on the copy $V_nK_n$ of $K_n$,
up to the tolerance $\eta_{n+1}$, as the same polynomials in $T_n$ and in
$T_n^*$ act on $K_n$, and their norms are controlled. The operators
$W_n^\pm$ of (H3) are two left inverses of $V_n$. In (H4), two tests of the
level $n$ are transported to $K_{n+1}$ by $W_n^+$ and by $W_n^-$, and the
average of the two resulting operators is imitated by a single test of the
level $n+1$, with error $\nu_{n+1}$. Hypothesis (H5) is the one that
separates vectors: at a level $n\equiv0\pmod3$ a test pairs $v$ with $w$
with real part at least $\mu_{n+1}$, as soon as $W_n^-v$ and $W_n^+w$ are not
small. The second sentence of (H4) says that the errors made in (H4) at all
later levels are small compared with this number. Finally, (H6) says that at
a conversion level a power of $f(T_{n+1})$ acts on $V_nK_n$ as $q_n(T_n)$
acts on $K_n$.

Hypotheses (H1)--(H5) are the properties of the towers of~\cite{BCNR} on
which the proofs of~\cite[Sections~5.c and~5.d]{BCNR} rest: (H1) consists
of~\cite[(5.2) and~(5.3)]{BCNR}, and (H3), (H4), and (H5) are (T3), (T4), and
(T5) of~\cite[Lemma~5.2]{BCNR}. Three things are different. No comparison
operators occur, so that (T1) and (T2) of~\cite[Lemma~5.2]{BCNR} have no
counterpart here beyond (H1). The inequality $d_{n+1}\ge2d_n$ of that lemma
is weakened to (H2). And in (H6) the power $f(T_{n+1})^{c_n}$ takes the place
of the power $T_{n+1}^{c_n}$ in (T6) of~\cite[Lemma~5.2]{BCNR}; there $c_n$
is the row length of a grid, here it is only an exponent; moreover (H6) has
$c_n\le d_{n+1}$ where (T6) has $c_n<d_{n+1}$, and its bound for the norm of
the power is not the bound of (T6).

The next lemma shows that a conversion step with suitable parameters gives
what (H1), (H3), (H4), and (H6) ask of a conversion level, except for the
second sentence of (H4), which is a condition on the whole sequence
$(\nu_j)$.

\begin{lemma}\label{lem:convlevel}
Let $(K,t,e)$ be a block of dimension $d$, let $q$ be a polynomial with
$\deg q<d$, and let $\tau,\eta,\theta\in(0,1]$. Let $(E,S,v)$, $J$, and $c$
be a conversion step for $(K,t,e)$ with target $q$ and parameters
$\bigl((1+\tau)^{1/d},\eta\bigr)$, and suppose that $c\le\dim E$. Put
\begin{gather*}
 (K_n,T_n,e_n)=(K,t,e),\qquad(K_{n+1},T_{n+1},e_{n+1})=(E,S,v),\\
 V_n=J,\qquad W_n^+=W_n^-=J^*,\qquad\tau_n=\tau,\qquad\eta_{n+1}=\eta,\\
 \theta_n=\theta_{n+1}=\theta,\qquad\nu_{n+1}=6\theta,\qquad q_n=q,
 \qquad c_n=c .
\end{gather*}
Then $d_{n+1}\ge\max\{d_n,c_n\}$, and the assertions of \textup{(H1)}, of
\textup{(H3)}, of the first sentence of \textup{(H4)}, and of \textup{(H6)}
hold for these data.
\end{lemma}

\begin{proof}
Let $\rho=(1+\tau)^{1/d}$, so that $\rho^d=1+\tau$. We have
$d_{n+1}=\dim E\ge d$ because $J$ is an isometry, and $\dim E\ge c$ by
hypothesis. (H1) consists of (L1) and of the first estimate in (L2).
(H3): $J^*J=I$, and $\norm{J^*w}\le\norm w$ for $w\in E$. (H4): for
$p_+,p_-\in\cT_\theta(K,t)$ the operator in (H4) is
$\frac12J(p_+(t)+p_-(t))J^*$, and Lemma~\ref{lem:testsconv} gives
$g\in\cT_\theta(E,S)$ with error at most
$2(1+\tau+\eta)\theta\le6\theta$. (H6): the first inequality is the
hypothesis $c\le\dim E$, the second is (L3), and the third is (L4), because
$\rho^{\deg q}\le\rho^d=1+\tau$.
\end{proof}

\subsection{The limit operator}\label{subsec:limit}

Fix a tower. For levels $n\le m$ let
\[
 V_{m,n}=V_{m-1}\cdots V_n\colon K_n\to K_m,\qquad V_{n,n}=I ;
\]
these are isometries. We embed the spaces $K_n$ in $\ell^2$ as
in~\cite[Section~5.c]{BCNR}. Let $(b_j)_{j\ge1}$ be the standard orthonormal
basis of $\ell^2$, and let $\iota_0$ be a unitary from $K_0$ onto
$\spn\{b_1\}$. Given an isometry $\iota_n\colon K_n\to\ell^2$ with range
$\spn\{b_1,\dots,b_{d_n}\}$, define $\iota_{n+1}$ on $V_nK_n$ by
$\iota_{n+1}V_nv=\iota_nv$, and on $K_{n+1}\ominus V_nK_n$, a space of
dimension $d_{n+1}-d_n$, as any unitary onto
$\spn\{b_{d_n+1},\dots,b_{d_{n+1}}\}$. The two parts of $\iota_{n+1}$ are
isometric and have orthogonal ranges, so $\iota_{n+1}$ is an isometry. This
gives isometries $\iota_n\colon K_n\to\ell^2$ with
\begin{equation}\label{eq:tw-iota}
 \iota_{n+1}V_n=\iota_n,\qquad\iota_mV_{m,n}=\iota_n\quad(n\le m),\qquad
 \iota_nK_n=\spn\{b_1,\dots,b_{d_n}\} .
\end{equation}
Since $\iota_m^*\iota_m=I$, it follows that $\iota_m^*\iota_n=V_{m,n}$ for
$n\le m$. Let $P_n=\iota_n\iota_n^*$ be the orthogonal projection of
$\ell^2$ onto $\iota_nK_n$. The subspaces $\iota_nK_n$ increase with $n$ and,
by (H2), their union is the space of finitely supported sequences. Hence
$\bigcup_n\iota_nK_n$ is dense in $\ell^2$, and $P_n\to I$ strongly. We
write
\[
 \tilde\eta_n=\sum_{j>n}\eta_j\le2^{-n}
\]
for the tails of the series of the tolerances.

\begin{theorem}\label{thm:towers}
For every tower the following hold.
\begin{enumerate}[label=\textup{(\alph*)}]
\item The operators $\iota_nT_n\iota_n^*$ converge in the strong-$*$ topology
 to an operator $T$ on $\ell^2$, the \emph{limit operator} of the tower, and
 $\norm T\le\sup_n\norm{T_n}\le1+\tau_0+\tilde\eta_0$. For every $n$ and
 every polynomial $p$ of degree at most $d_n$,
 \begin{gather}
  \max\bigl\{\norm{p(T)\iota_n-\iota_np(T_n)},
   \norm{p(T)^*\iota_n-\iota_np(T_n)^*}\bigr\}
   \le\tilde\eta_n\one p,\label{eq:tw-transfer}\\
  \norm{p(T)}\le\max\{\norm{p(T_n)},(1+\tau_n)\one p\}+\tilde\eta_n\one p .
   \label{eq:tw-norm}
 \end{gather}
\item Every nonzero vector of $\ell^2$ is cyclic for $T$.
\item If $n\equiv2\pmod3$ and $E_n=f(T)^{c_n}-q_n(T)$, then
 \begin{gather}
  \max\bigl\{\norm{E_n\iota_n},\norm{E_n^*\iota_n}\bigr\}
   \le(1+\one{q_n})\tilde\eta_n,\label{eq:tw-conv}\\
  \norm{f(T)^{c_n}}\le\max\{\norm{q_n(T)},2\one{q_n},2\}+\one{q_n}+2 .
   \label{eq:tw-convnorm}
 \end{gather}
\item Suppose that every $q\in\Qi[z]$ with $q(1)\ne0$ equals $q_n$ for
 infinitely many $n$. Then every nonzero vector of $\ell^2$ is hypercyclic
 for $f(T)$ and for $f(T)^*$.
\end{enumerate}
\end{theorem}

Parts (a) and (b) are~\cite[Proposition~5.3]{BCNR}
and~\cite[Proposition~5.5]{BCNR} for towers in the sense of
Definition~\ref{def:tower}. Part~(c) corresponds
to~\cite[Proposition~5.6]{BCNR}, and part~(d) to the end of the proof
of~\cite[Theorem~A]{BCNR}; in both, powers of $f(T)$ take the place of powers
of $T$. Parts (a) and (b) use only (H1)--(H5). The proofs occupy the rest of
this section.

\begin{proof}[Proof of Theorem~\textup{\ref{thm:towers}(a)}]
The proof follows~\cite[Proposition~5.3]{BCNR}. It uses (H1) and (H2).

\emph{The norms of the $T_n$.} Since $d_n\ge1$, (H1) applies to $p(z)=z$ and
gives $\norm{T_{n+1}}\le\max\{\norm{T_n},1+\tau_n\}+\eta_{n+1}$. As $T_0=0$
and $\tau_n\le\tau_0$, induction on $n$ gives
\begin{equation}\label{eq:tw-levelnorm}
 \norm{T_n}\le1+\tau_0+\sum_{j=1}^n\eta_j\le1+\tau_0+\tilde\eta_0
 \qquad(n\ge0).
\end{equation}

\emph{Convergence.} Put $\wT_m=\iota_mT_m\iota_m^*$. Let $v\in K_n$ and
$m\ge n$. By \eqref{eq:tw-iota},
$\iota_nv=\iota_mV_{m,n}v=\iota_{m+1}V_mV_{m,n}v$. Since
$\iota_m^*\iota_m=I$ and $\iota_{m+1}^*\iota_{m+1}=I$, this gives
\[
 \wT_{m+1}\iota_nv=\iota_{m+1}T_{m+1}V_mV_{m,n}v,\qquad
 \wT_m\iota_nv=\iota_mT_mV_{m,n}v=\iota_{m+1}V_mT_mV_{m,n}v,
\]
so that
\[
 (\wT_{m+1}-\wT_m)\iota_nv=\iota_{m+1}\bigl(T_{m+1}V_m-V_mT_m\bigr)V_{m,n}v .
\]
In the same way,
$(\wT_{m+1}^*-\wT_m^*)\iota_nv=\iota_{m+1}(T_{m+1}^*V_m-V_mT_m^*)V_{m,n}v$.
By (H1) with $p(z)=z$, both vectors have norm at most $\eta_{m+1}\norm v$.
Since $\sum_m\eta_{m+1}<\infty$, the sequences $(\wT_mx)_m$ and
$(\wT_m^*x)_m$ are Cauchy sequences for every $x$ in the dense subspace
$\bigcup_n\iota_nK_n$. The norms $\norm{\wT_m}=\norm{T_m}$ are bounded, by
\eqref{eq:tw-levelnorm}. Hence both sequences of operators converge strongly
on $\ell^2$, to operators $T$ and $T'$ with norms at most
$\sup_m\norm{T_m}$. Letting $m\to\infty$ in
$\ip{\wT_mx}{y}=\ip{x}{\wT_m^*y}$ shows that $T'=T^*$. This proves the first
sentence of (a).

\emph{Polynomials.} For $k\ge1$ we have $\iota_mT_m^k\iota_m^*=\wT_m^k$ and
$\iota_m(T_m^*)^k\iota_m^*=(\wT_m^*)^k$, because $\iota_m^*\iota_m=I$.
Products of uniformly bounded, strongly convergent sequences of operators
converge strongly to the product of the limits, and
$\iota_m\iota_m^*=P_m\to I$ strongly. Consequently, for every polynomial
$p$,
\begin{equation}\label{eq:tw-polylimit}
 \iota_mp(T_m)\iota_m^*\to p(T)\quad\text{and}\quad
 \iota_mp(T_m)^*\iota_m^*\to p(T)^*\quad\text{strongly as }m\to\infty .
\end{equation}

\emph{Transfer.} Let $p$ be a polynomial of degree at most $d_n$, and let
$m\ge n$. By (H2), $d_j\ge d_n$ for $j\ge n$, so (H1) applies to $p$ at
every level $j\ge n$. We have
\[
 p(T_m)V_{m,n}-V_{m,n}p(T_n)
 =\sum_{j=n}^{m-1}V_{m,j+1}\bigl(p(T_{j+1})V_j-V_jp(T_j)\bigr)V_{j,n},
\]
since the term with index $j$ equals
$V_{m,j+1}p(T_{j+1})V_{j+1,n}-V_{m,j}p(T_j)V_{j,n}$. The same identity holds
with $p(T_j)^*$ in place of $p(T_j)$ throughout. The first estimate in (H1),
at the levels $n,\dots,m-1$, therefore gives
\begin{equation}\label{eq:tw-finite}
 \max\bigl\{\norm{p(T_m)V_{m,n}-V_{m,n}p(T_n)},
  \norm{p(T_m)^*V_{m,n}-V_{m,n}p(T_n)^*}\bigr\}
 \le(\tilde\eta_n-\tilde\eta_m)\one p .
\end{equation}
Next we show that
\begin{equation}\label{eq:tw-finitenorm}
 \norm{p(T_m)}\le\max\{\norm{p(T_n)},(1+\tau_n)\one p\}
 +(\tilde\eta_n-\tilde\eta_m)\one p\qquad(m\ge n).
\end{equation}
This is clear for $m=n$. If it holds for some $m\ge n$, then both
$\norm{p(T_m)}$ and $(1+\tau_m)\one p\le(1+\tau_n)\one p$ are at most the
right-hand side of \eqref{eq:tw-finitenorm}, and the second estimate in
(H1), at the level $m$, adds $\eta_{m+1}\one p$ to it; this is
\eqref{eq:tw-finitenorm} for $m+1$.

Now let $v\in K_n$. Since $\iota_m^*\iota_n=V_{m,n}$ and
$\iota_n=\iota_mV_{m,n}$,
\[
 \iota_mp(T_m)\iota_m^*\iota_nv-\iota_np(T_n)v
 =\iota_m\bigl(p(T_m)V_{m,n}-V_{m,n}p(T_n)\bigr)v .
\]
By \eqref{eq:tw-polylimit} the left-hand side tends to
$p(T)\iota_nv-\iota_np(T_n)v$ as $m\to\infty$, and by \eqref{eq:tw-finite}
the norm of the right-hand side is at most $\tilde\eta_n\one p\norm v$. The
adjoints are treated in the same way. This proves \eqref{eq:tw-transfer}.
Finally, for $x\in\ell^2$, \eqref{eq:tw-polylimit} and
\eqref{eq:tw-finitenorm} give
\[
 \norm{p(T)x}=\lim_{m\to\infty}\norm{\iota_mp(T_m)\iota_m^*x}
 \le\bigl(\max\{\norm{p(T_n)},(1+\tau_n)\one p\}+\tilde\eta_n\one p\bigr)
 \norm x,
\]
which is \eqref{eq:tw-norm}.
\end{proof}

\subsection{Cyclic vectors}\label{subsec:cyclic}

The proof of Theorem~\ref{thm:towers}(b) pulls vectors of a fine level $K_N$
back to a coarse level along all sequences of signs, and averages over these
sequences. For operators $A_+,A_-$ on $K_n$ put
\[
 \Cavg_n(A_+,A_-)=\frac12\sum_\pm(W_n^\pm)^*A_\pm W_n^\pm ,
\]
an operator on $K_{n+1}$; it is the operator that occurs in (H4). The map
$\Cavg_n$ is linear, and
\begin{equation}\label{eq:tw-contraction}
 \norm{\Cavg_n(A_+,A_-)}\le\max\{\norm{A_+},\norm{A_-}\} .
\end{equation}
Indeed, for $v,w\in K_{n+1}$ the Cauchy--Schwarz inequality and (H3) give
\[
 \abs{\ip{\Cavg_n(A_+,A_-)v}{w}}
 \le\frac12\sum_\pm\norm{A_\pm}\norm{W_n^\pm v}\norm{W_n^\pm w}
 \le\max\{\norm{A_+},\norm{A_-}\}\norm v\norm w .
\]

\begin{lemma}[averaging over sequences of signs]\label{lem:paths}
Let $n_1\le N$ be levels of a tower. For a sequence of signs
$\omega=(\omega_{n_1},\dots,\omega_{N-1})\in\{+,-\}^{N-n_1}$ put
\[
 W_\omega=W_{n_1}^{\omega_{n_1}}\cdots W_{N-1}^{\omega_{N-1}}
 \colon K_N\to K_{n_1}
\]
\textup{(}the identity if $N=n_1$\textup{)}, and write $\Eavg$ for the average
over the $2^{N-n_1}$ sequences $\omega$.
\begin{enumerate}[label=\textup{(\alph*)}]
\item $W_\omega V_{N,n_1}=I$ for every $\omega$, and
 $\Eavg\norm{W_\omega z}^2\le\norm z^2$ for every $z\in K_N$.
\item For every family $(p_\omega)_\omega$ of tests in $\cT_{n_1}$ there is a
 test $p\in\cT_N$ with
 \[
  \Bigl\lVert p(T_N)-\Eavg\bigl[W_\omega^*\,p_\omega(T_{n_1})\,W_\omega\bigr]
  \Bigr\rVert\le\sum_{j=n_1+1}^N\nu_j .
 \]
\end{enumerate}
\end{lemma}

\begin{proof}
The proof follows~\cite[Lemma~5.4]{BCNR}. It uses (H3) and the first
sentence of (H4). We argue by induction on $N\ge n_1$. For $N=n_1$ there is only
the empty sequence, $W_\omega=I$, and $p=p_\omega$ satisfies (b) with
error $0$.

Suppose that the lemma holds for $N$. A sequence of signs of length
$N+1-n_1$ is a pair $(\omega,\sigma)$, where $\omega$ is as above and the sign
$\sigma=\omega_N$ is its last entry, and $W_{(\omega,\sigma)}=W_\omega
W_N^\sigma$. We write $\Eavg_\omega$ for the average over the sequences
$\omega$ of length $N-n_1$.

(a) By (H3) and the induction hypothesis,
$W_{(\omega,\sigma)}V_{N+1,n_1}=W_\omega W_N^\sigma V_NV_{N,n_1}=W_\omega
V_{N,n_1}=I$. For $z\in K_{N+1}$, the induction hypothesis, applied to the
two vectors $W_N^\pm z\in K_N$, and then (H3) give
\[
 \Eavg\norm{W_{(\omega,\sigma)}z}^2
 =\frac12\sum_{\sigma=\pm}\Eavg_\omega\norm{W_\omega W_N^\sigma z}^2
 \le\frac12\sum_{\sigma=\pm}\norm{W_N^\sigma z}^2\le\norm z^2 .
\]

(b) Let $(p_{(\omega,\sigma)})$ be a family of tests in $\cT_{n_1}$. For each of
the two signs $\sigma$ put
$C^\sigma=\Eavg_\omega\bigl[W_\omega^*
\,p_{(\omega,\sigma)}(T_{n_1})\,W_\omega\bigr]$,
an operator on $K_N$. By the induction hypothesis there are $p^+,p^-\in\cT_N$
with $\norm{p^\sigma(T_N)-C^\sigma}\le\sum_{j=n_1+1}^N\nu_j$. Since
$W_{(\omega,\sigma)}^*=(W_N^\sigma)^*W_\omega^*$,
\[
 \Eavg\bigl[W_{(\omega,\sigma)}^*
 \,p_{(\omega,\sigma)}(T_{n_1})\,W_{(\omega,\sigma)}\bigr]
 =\frac12\sum_{\sigma=\pm}(W_N^\sigma)^*C^\sigma W_N^\sigma=\Cavg_N(C^+,C^-) .
\]
By (H4) at the level $N$ there is $p\in\cT_{N+1}$ with
$\norm{p(T_{N+1})-\Cavg_N(p^+(T_N),p^-(T_N))}\le\nu_{N+1}$, and by
\eqref{eq:tw-contraction} and the linearity of $\Cavg_N$,
\[
 \norm{\Cavg_N(p^+(T_N),p^-(T_N))-\Cavg_N(C^+,C^-)}
 \le\max_{\sigma=\pm}\norm{p^\sigma(T_N)-C^\sigma}\le\sum_{j=n_1+1}^N\nu_j .
\]
The triangle inequality gives (b) for $N+1$.
\end{proof}

\begin{proposition}\label{prop:cyclic}
Let $T$ be the limit operator of a tower. For all unit vectors
$x,y\in\ell^2$ there is a polynomial $p$ with $\re\ip{p(T)x}{y}>0$.
Consequently every nonzero vector of $\ell^2$ is cyclic for $T$ and for
$T^*$.
\end{proposition}

In particular, Theorem~\ref{thm:towers}(b) holds.

\begin{proof}
The proof follows~\cite[Proposition~5.5]{BCNR}. It uses (H3), (H4), (H5),
Lemma~\ref{lem:paths}, and Theorem~\ref{thm:towers}(a).

\emph{A coarse level.} Choose $n_0\equiv0\pmod3$ so large that
$\norm{(I-P_{n_0})x}\le\frac18$ and $\norm{(I-P_{n_0})y}\le\frac18$, and
put $\mu=\mu_{n_0+1}$. This number is fixed from now on. Let
$a=\iota_{n_0}^*x$ and $a'=\iota_{n_0}^*y$; then
$\frac78\le\norm{a},\norm{a'}\le1$. For $N\ge n_0+1$ let $v=\iota_N^*x$
and $w=\iota_N^*y$. These vectors depend on $N$, and $\norm v,\norm w\le1$.
Since $\iota_N^*P_{n_0}x=\iota_N^*\iota_{n_0}a=V_{N,n_0}a$,
\[
 \norm{v-V_{N,n_0}a}=\norm{\iota_N^*(I-P_{n_0})x}\le\tfrac18,\qquad
 \norm{w-V_{N,n_0}a'}\le\tfrac18 .
\]

\emph{Sequences of signs.} Let $W_\omega\colon K_N\to K_{n_0+1}$ and $\Eavg$ be
as in Lemma~\ref{lem:paths} with $n_1=n_0+1$. By Lemma~\ref{lem:paths}(a),
$W_\omega V_{N,n_0}=W_\omega V_{N,n_0+1}V_{n_0}=V_{n_0}$ and
$\Eavg\norm{W_\omega z}^2\le\norm z^2$ for $z\in K_N$. Hence
\[
 \Eavg\norm{W_\omega v-V_{n_0}a}^2=\Eavg\norm{W_\omega(v-V_{N,n_0}a)}^2
 \le\norm{v-V_{N,n_0}a}^2\le\tfrac1{64},
\]
so that $\norm{W_\omega v-V_{n_0}a}\ge\frac14$ for at most a quarter of
the sequences $\omega$. The same holds for $w$ and $a'$. Call $\omega$
\emph{good} if $\norm{W_\omega v-V_{n_0}a}<\frac14$ and
$\norm{W_\omega w-V_{n_0}a'}<\frac14$. At least half of the sequences are
good.

Let $\omega$ be good. Then $\norm{W_\omega v}\le\frac54$ and
$\norm{W_\omega w}\le\frac54$. By (H3), $\norm{W_{n_0}^\pm}\le\sqrt2$ and
$W_{n_0}^\pm V_{n_0}=I$. Hence
$W_{n_0}^-W_\omega v=a+W_{n_0}^-(W_\omega v-V_{n_0}a)$, and
\[
 \norm{W_{n_0}^-W_\omega v}\ge\norm{a}-\tfrac{\sqrt2}4
 \ge\tfrac78-\tfrac{\sqrt2}4>\tfrac12 .
\]
In the same way $\norm{W_{n_0}^+W_\omega w}>\frac12$. By (H5) at the level
$n_0$, applied to the vectors $W_\omega v$ and $W_\omega w$ of $K_{n_0+1}$,
there is $p_\omega\in\cT_{n_0+1}$ with
\[
 \re\ip{p_\omega(T_{n_0+1})W_\omega v}{W_\omega w}\ge\mu .
\]
For the sequences $\omega$ which are not good let $p_\omega=0$. The
operator $C=\Eavg\bigl[W_\omega^*\,p_\omega(T_{n_0+1})\,W_\omega\bigr]$ on
$K_N$ satisfies
\[
 \re\ip{Cv}{w}=\Eavg\,\re\ip{p_\omega(T_{n_0+1})W_\omega v}{W_\omega w}
 \ge\frac\mu2,
\]
because at least half of the sequences are good, each good sequence
contributes at least $\mu$, and the other sequences contribute $0$.

\emph{One test for all sequences.} By Lemma~\ref{lem:paths}(b) with
$n_1=n_0+1$, applied to the family $(p_\omega)$, and by the second sentence
of (H4), there is $p_N\in\cT_N$ with
\[
 \norm{p_N(T_N)-C}\le\sum_{j=n_0+2}^N\nu_j\le\frac\mu4 .
\]
Since $\norm v,\norm w\le1$, it follows that
$\re\ip{p_N(T_N)v}{w}\ge\mu/4$.

\emph{Passage to $T$.} We have $\deg p_N<d_N$,
$\one{p_N}\le\theta_N\le1$, and $\norm{p_N(T_N)}\le1$. Hence
\eqref{eq:tw-transfer} and \eqref{eq:tw-norm} give
\[
 \norm{p_N(T)\iota_N-\iota_Np_N(T_N)}\le\tilde\eta_N,\qquad
 \norm{p_N(T)}\le\max\{1,1+\tau_N\}+\tilde\eta_N\le3 .
\]
Now $P_Nx=\iota_Nv$ and $P_Ny=\iota_Nw$, and
$\ip{p_N(T_N)v}{w}=\ip{\iota_Np_N(T_N)v}{P_Ny}$ because $\iota_N$ is an
isometry. Therefore
\begin{align*}
 \ip{p_N(T)x}{y}-\ip{p_N(T_N)v}{w}
 &=\ip{p_N(T)x}{y-P_Ny}+\ip{p_N(T)(x-P_Nx)}{P_Ny}\\
 &\quad+\ip{\bigl(p_N(T)\iota_N-\iota_Np_N(T_N)\bigr)v}{P_Ny},
\end{align*}
and so
\[
 \re\ip{p_N(T)x}{y}\ge\frac\mu4
 -3\bigl(\norm{(I-P_N)x}+\norm{(I-P_N)y}\bigr)-\tilde\eta_N .
\]
The number $\mu$ was fixed before $N$, while $P_N\to I$ strongly and
$\tilde\eta_N\to0$. So the right-hand side is positive for large $N$, and
then $p=p_N$ is as required.

\emph{Cyclic vectors.} Let $x\ne0$, and let $M$ be the closure of
$\{p(T)x:p\in\C[z]\}$, a closed subspace of $\ell^2$. If $M\ne\ell^2$, there
is a unit vector $y$ orthogonal to $M$, and $\ip{p(T)x}{y}=0$ for every
polynomial $p$. This contradicts the first assertion, applied to
$x/\norm x$ and $y$. Hence $x$ is cyclic for $T$. For $T^*$, note that
$\ip{p(T)^*x}{y}$ is the complex conjugate of $\ip{p(T)y}{x}$. So the first
assertion, applied to the pair $(y,x)$, gives for all unit vectors $x,y$ a
polynomial $p$ with $\re\ip{p(T)^*x}{y}>0$. The operators $p(T)^*$,
$p\in\C[z]$, are the polynomials in $T^*$, and the argument just given
shows that every nonzero vector is cyclic for $T^*$.
\end{proof}

\subsection{The conversion levels}\label{subsec:convlevels}

\begin{proof}[Proof of Theorem~\textup{\ref{thm:towers}(c)}]
The proof follows~\cite[Proposition~5.6]{BCNR}, with $f^{c_n}$ in place
of a power of $z$. It uses part~(a) and (H6). Let $n\equiv2\pmod3$. By (H6)
the polynomial $f^{c_n}$ has degree $c_n\le d_{n+1}$, and
$\one{f^{c_n}}=1$; so \eqref{eq:tw-transfer} and \eqref{eq:tw-norm} apply to
it at the level $n+1$. Since $\deg q_n<d_n$, they apply to $q_n$ at the
level $n$. Using $\iota_n=\iota_{n+1}V_n$ we write
\begin{align*}
 E_n\iota_n
 &=\bigl(f(T)^{c_n}\iota_{n+1}-\iota_{n+1}f(T_{n+1})^{c_n}\bigr)V_n
  +\iota_{n+1}\bigl(f(T_{n+1})^{c_n}V_n-V_nq_n(T_n)\bigr)\\
 &\quad+\bigl(\iota_nq_n(T_n)-q_n(T)\iota_n\bigr).
\end{align*}
By \eqref{eq:tw-transfer} at the level $n+1$, by (H6), and by
\eqref{eq:tw-transfer} at the level $n$, the three terms have norms at most
$\tilde\eta_{n+1}$, $\eta_{n+1}$, and $\tilde\eta_n\one{q_n}$. Since
$\tilde\eta_{n+1}+\eta_{n+1}=\tilde\eta_n$, this gives
$\norm{E_n\iota_n}\le(1+\one{q_n})\tilde\eta_n$. For the adjoint
$E_n^*=(f(T)^{c_n})^*-q_n(T)^*$ we write in the same way
\begin{align*}
 E_n^*\iota_n
 &=\bigl((f(T)^{c_n})^*\iota_{n+1}-\iota_{n+1}(f(T_{n+1})^{c_n})^*\bigr)V_n
  +\iota_{n+1}\bigl((f(T_{n+1})^{c_n})^*V_n-V_nq_n(T_n)^*\bigr)\\
 &\quad+\bigl(\iota_nq_n(T_n)^*-q_n(T)^*\iota_n\bigr).
\end{align*}
The adjoint halves of \eqref{eq:tw-transfer} and of (H6) bound the three
terms by the same numbers. This proves \eqref{eq:tw-conv}.

By \eqref{eq:tw-norm} for $f^{c_n}$ at the level $n+1$,
\[
 \norm{f(T)^{c_n}}\le\max\{\norm{f(T_{n+1})^{c_n}},1+\tau_{n+1}\}
 +\tilde\eta_{n+1} .
\]
By (H6),
$\norm{f(T_{n+1})^{c_n}}\le\max\{\norm{q_n(T_n)},(1+\tau_n)\one{q_n}\}
+\eta_{n+1}$. Since $\iota_n$ is an isometry, \eqref{eq:tw-transfer} at the
level $n$ gives
$\norm{q_n(T_n)}=\norm{\iota_nq_n(T_n)}\le\norm{q_n(T)}
+\tilde\eta_n\one{q_n}$. As $\tau_n$, $\tau_{n+1}$, and $\tilde\eta_n$ are at
most $1$, these three bounds give
\[
 \norm{f(T)^{c_n}}\le\max\{\norm{q_n(T)},2\one{q_n},2\}+\one{q_n}
 +\eta_{n+1}+\tilde\eta_{n+1},
\]
and $\eta_{n+1}+\tilde\eta_{n+1}=\tilde\eta_n\le1$. In particular
\eqref{eq:tw-convnorm} holds.
\end{proof}

\begin{proof}[Proof of Theorem~\textup{\ref{thm:towers}(d)}]
The argument is that of the end of the proof of~\cite[Theorem~A]{BCNR}. It
uses part~(c) and Proposition~\ref{prop:cyclic}.

Fix $q\in\Qi[z]$ with $q(1)\ne0$, and let $n_1<n_2<\cdots$ be the levels
$n$ with $q_n=q$; by hypothesis there are infinitely many. Let
$x\in\bigcup_n\iota_nK_n$. Then
$x\in\iota_{n_j}K_{n_j}$ for all large $j$, and for these $j$,
\eqref{eq:tw-conv} gives
\[
 \max\bigl\{\norm{E_{n_j}x},\norm{E_{n_j}^*x}\bigr\}
 \le(1+\one q)\tilde\eta_{n_j}\norm x\le(1+\one q)2^{-n_j}\norm x ,
 \qquad E_{n_j}=f(T)^{c_{n_j}}-q(T),
\]
and the right-hand side tends to $0$ as $j\to\infty$.
By \eqref{eq:tw-convnorm},
\[
 \norm{(f(T)^{c_{n_j}})^*}=\norm{f(T)^{c_{n_j}}}
 \le\max\{\norm{q(T)},2\one q,2\}+\one q+2
\]
for every $j$; the bound does not depend on $j$. Since
$\bigcup_n\iota_nK_n$ is dense in $\ell^2$, it follows that
\begin{equation}\label{eq:tw-strong}
 f(T)^{c_{n_j}}\to q(T)\quad\text{in the strong-$*$ topology as }
 j\to\infty .
\end{equation}

Now let $x\in\ell^2$ be nonzero, and let $O$ and $O_*$ be the closures of
the orbits $\OO_{f(T)}(x)$ and $\OO_{f(T)^*}(x)$. By
\eqref{eq:tw-strong}, $q(T)x\in O$ and $q(T)^*x\in O_*$ for every
$q\in\Qi[z]$ with $q(1)\ne0$. Every polynomial $p$ of degree at most
$k$ is a limit, in the norm $\one\cdot$, of polynomials $q\in\Qi[z]$ of
degree at most $k$ with $q(1)\ne0$: approximate the coefficients of $p$ by
numbers in $\Q+i\Q$, and then, if the value at $1$ vanishes, change the
constant coefficient by a small rational number. For such $q$,
\[
 \norm{q(T)^*-p(T)^*}=\norm{q(T)-p(T)}\le\one{q-p}\max\{1,\norm T\}^k .
\]
As $O$ and $O_*$ are closed, it follows that $p(T)x\in O$ and
$p(T)^*x\in O_*$ for every polynomial $p$. By Proposition~\ref{prop:cyclic},
$x$ is cyclic for $T$ and for $T^*$; and the operators $p(T)^*$, $p\in\C[z]$,
are the polynomials in $T^*$. Hence $O=O_*=\ell^2$. That is, $x$ is
hypercyclic for $f(T)$ and for $f(T)^*$.
\end{proof}

\section{The separation step}\label{sec:gadget}

In this section we construct the separation steps. For a block $(K,t,e)$,
Proposition~\ref{prop:gadget} provides a new block $(E,S,J_-e)$ which
contains three orthogonal copies $J_-K$, $J_+K$, and $J_0K$ of $K$. Its
parts (a), (b), (d), and (e) give (H1), the first sentence of (H4), and
(H5) at a separation level, with $V=(J_-+J_+)/\sqrt2$; this is
checked in Lemma~\ref{lem:tower}. Part~(f) says how the three copies are
linked along the chain of $E$, and it is the reason why a balanced form can
pass through the step (Section~\ref{sec:BM}).

The separation step of~\cite[Proposition~3.1]{BCNR} uses a grid with two
groups of $d$ rows each, carrying copies $J_-K$ and $J_+K$ of the old block
on which $S^P$ acts approximately as $-\lambda t$ and as $+\lambda t$. Our
grid $\cG_\eps$ (Figure~\ref{fig:grid}) has three groups: the second group
is shrunk by a factor $\eps$, and a third group, with coefficient $0$, is
appended. The reason for these two changes is explained in
Section~\ref{subsec:informal}; it has to do with the forms and not with the
dynamics. The proofs follow~\cite{BCNR}. In Section~\ref{subsec:grids} we
recall the grids of~\cite[Section~2]{BCNR}, and we include the proofs of the
two lemmas of~\cite{BCNR} on which all estimates rest. In
Section~\ref{subsec:multigroup} we show that the estimates of Steps~2 and~3
of the proof of~\cite[Proposition~3.1]{BCNR} hold, by the same argument, for
grids with any number of groups, as long as the local ratios of scales are
those of~\cite{BCNR}. In Section~\ref{subsec:gadget} we apply this to
$\cG_\eps$, and we write out Steps~4 and~5 of that proof for it. What
matters for the sequel is that neither the conditions on the parameters nor
the bounds depend on the row length $P$ or on $\eps$, with the single
exception of the number $\mu$ of Proposition~\ref{prop:gadget}(e), the
\emph{reach constant}; so $P$ and $\eps$ remain free for the forms.

\subsection{Grids}\label{subsec:grids}
We recall the \emph{grids} of~\cite[Section~2.b]{BCNR}. Fix a block $(K,t,e)$ of
dimension $d$, integers $r_*\ge1$ (the number of rows), $\ell\ge1$, and
$c\ge d+\ell+1$ (the row length), and a number $\rho>1$. Let $E$ be a
Hilbert space with orthonormal basis $\phi_{r,i}$ ($0\le r<r_*$,
$0\le i<c$), the \emph{coordinates}. Row $r$ consists of a \emph{head}, its
first $n_r$ coordinates ($1\le n_r\le d$), and a \emph{gap}, the others.
Each row has a \emph{gap scale} $\gamma_r>0$, and we put
$g_{r,i}=\gamma_r\rho^i\phi_{r,i}$. The \emph{chain vectors} $h_{r,i}$ are
defined row by row: in the gaps, $h_{r,i}=g_{r,i}$ ($n_r\le i<c$); and each
head is of one of two kinds.
\begin{itemize}
\item A \emph{copy head} has length $n_r=d$, an isometry $J_r$ of $K$ onto
 the span of the head coordinates, and a \emph{copy scale} $s_r>0$, and
 $h_{r,i}=s_rJ_rt^ie$ ($0\le i<d$). Row $0$ has a copy head, with copy
 scale $1$.
\item A \emph{recursion head} belongs to a row $r\ge1$, and has a polynomial
 $a_r(z)=\sum_{j=0}^\ell a_{r,j}z^j$ of degree at most $\ell$ (the zero
 polynomial is allowed) and a \emph{head scale} $\Gamma_r>0$, and
 \begin{equation}\label{eq:rec}
  h_{r,i}=\sum_{j=0}^{\ell}a_{r,j}h_{r-1,i+j}+\Gamma_r\phi_{r,i}
  \qquad(0\le i<n_r).
 \end{equation}
\end{itemize}
In \eqref{eq:rec} we have $i+j\le d-1+\ell<c$, so the right-hand side
involves only chain vectors of row $r-1$. The chain vectors form a basis of
$E$, the \emph{chain basis}. Indeed, let $E_r$ be the span of the
coordinates of the rows $0,\dots,r$, with $E_{-1}=\{0\}$. In a gap,
$h_{r,i}$ is a nonzero multiple of $\phi_{r,i}$; on a recursion head,
$h_{r,i}-\Gamma_r\phi_{r,i}\in E_{r-1}$ and $\Gamma_r\ne0$; and on a copy
head the vectors $h_{r,0},\dots,h_{r,d-1}$ are $s_r$ times the images under
the isometry $J_r$ of the basis $e,te,\dots,t^{d-1}e$ of $K$, hence a basis
of the span of the head coordinates. So, modulo $E_{r-1}$, the chain
vectors of row $r$ form a basis of the span of the coordinates of row $r$,
and the claim follows by induction on $r$. We put $h_{r_*,i}=0$, and we
also write $h_k=h_{r,i}$ for $k=rc+i$. The operator
$S$ on $E$ is defined by $Sh_k=h_{k+1}$, that is, $Sh_{r,i}=h_{r,i+1}$ for
$i<c-1$ and $Sh_{r,c-1}=h_{r+1,0}$. Thus $(E,S,h_{0,0})$ is a block of
dimension $r_*c$ (the vector $h_{0,0}$ is the image of $e$ under the
isometry of the copy head of row $0$, whose copy scale is $1$; so it has
norm $1$), its chain is the chain basis, and
$S^ch_{r,i}=h_{r+1,i}$~\cite[(2.2)]{BCNR}. We call $S^c$ the \emph{row
shift}.

\begin{lemma}[{\cite[Lemma~2.1]{BCNR}}]\label{lem:coordinates}
\textup{(a) One step.} In the gap of row $r$,
\begin{equation}\label{eq:step-gap}
 S\phi_{r,i}=\rho\,\phi_{r,i+1}\quad(n_r\le i<c-1),\qquad
 S\phi_{r,c-1}=\frac{h_{r+1,0}}{\gamma_r\rho^{c-1}} .
\end{equation}
On a copy head,
\begin{equation}\label{eq:step-copy}
 SJ_rv=J_rtv+\frac{\xi_{d-1}(v)}{s_r}\,g_{r,d}
 \qquad(v\in K).
\end{equation}
On a recursion head, $S\phi_{r,i}=\phi_{r,i+1}$ for $0\le i<n_r-1$, and
\begin{equation}\label{eq:step-rec}
 S\phi_{r,n_r-1}=\frac1{\Gamma_r}\Bigl(g_{r,n_r}
 -\sum_{j=0}^{\ell}a_{r,j}h_{r-1,n_r+j}\Bigr).
\end{equation}

\textup{(b) One row.} The row shift acts on the coordinates as follows:
\begin{equation}\label{eq:onerow}
\begin{gathered}
 S^c\phi_{r,i}=\frac{h_{r+1,i}}{\gamma_r\rho^i}\ \ \textup{(gaps)},\qquad
 S^cJ_rt^ie=\frac{h_{r+1,i}}{s_r}\ \ \textup{(copy heads, $i<d$)},\\
 S^c\phi_{r,i}=\frac1{\Gamma_r}\Bigl(h_{r+1,i}-\sum_{j=0}^{\ell}
 a_{r,j}h_{r,i+j}\Bigr)\ \ \textup{(recursion heads, $i<n_r$)}.
\end{gathered}
\end{equation}
\end{lemma}

\begin{proof}
The proof is that of~\cite[Lemma~2.1]{BCNR}. (a) In a gap,
$h_{r,i}=g_{r,i}$, so the formulas \eqref{eq:step-gap}
express $Sh_{r,i}=h_{r,i+1}$ for $n_r\le i<c-1$ and $Sh_{r,c-1}=h_{r+1,0}$.
On a copy head, $S$ maps $h_{r,i}=s_rJ_rt^ie$ to $h_{r,i+1}=s_rJ_rt^{i+1}e$
for $i<d-1$, and to $h_{r,d}=g_{r,d}$ for $i=d-1$, while
$t^de=0$; expanding $v=\sum_{i<d}\xi_i(v)\,t^ie$ gives \eqref{eq:step-copy}.
On a recursion head, apply $S$ to \eqref{eq:rec}. Since
$i+j\le d-1+\ell\le c-2$ (this is where the assumption $c\ge d+\ell+1$ is
used), each $h_{r-1,i+j}$ is mapped to $h_{r-1,i+j+1}$, and so
\[
 \Gamma_rS\phi_{r,i}=h_{r,i+1}-\sum_{j=0}^{\ell}a_{r,j}h_{r-1,i+1+j}.
\]
If $i+1<n_r$, the right-hand side is $\Gamma_r\phi_{r,i+1}$ by
\eqref{eq:rec}. If $i+1=n_r$, then
$h_{r,n_r}=g_{r,n_r}$, which gives \eqref{eq:step-rec}.

(b) Apply $S^ch_{r,i}=h_{r+1,i}$ to $h_{r,i}=g_{r,i}$ in a
gap, to $h_{r,i}=s_rJ_rt^ie$ on a copy head, and to the two sides of
\eqref{eq:rec} on a recursion head, where $S^ch_{r-1,i+j}=h_{r,i+j}$.
\end{proof}

The \emph{comparison operator} $D$ leaves invariant the span of each head
and of each gap; it acts as $J_rtJ_r^*$ on a copy head, as the truncated
shift of weight $1$ on a recursion head, and as the truncated shift of weight
$\rho$ on a gap~\cite[Section~2.c]{BCNR}. (The truncated shift of weight $w$
on a space with orthonormal basis $x_0,\dots,x_{k-1}$ maps $x_i$ to
$wx_{i+1}$ for $i<k-1$ and $x_{k-1}$ to $0$; its $j$th power has norm $w^j$
for $j<k$ and vanishes for $j\ge k$.) Recall that a closed subspace $M$
\emph{reduces} an operator $T$ if both $M$ and $M^\perp$ are invariant under
$T$; equivalently, if $M$ is invariant under both $T$ and $T^*$. The spans of
the heads and of the gaps are mutually orthogonal, their sum is $E$, and each
of them is invariant under $D$; hence each of them reduces $D$.
By Lemma~\ref{lem:coordinates}(a), the operators $S$ and $D$ agree on
every coordinate outside the copy heads, except on the last coordinate of
each recursion head and on the last coordinate of each row but the last,
where $D$ vanishes. (On the last coordinate of the last row both operators
vanish, since $h_{r_*,0}=0$.) On a copy head, $S-D$ is the map
$J_rv\mapsto\xi_{d-1}(v)s_r^{-1}g_{r,d}$, by
\eqref{eq:step-copy}. The exceptional coordinates and the copy heads span
mutually orthogonal subspaces, and $S-D$ vanishes on the orthogonal
complement of their sum. Hence $\norm{S-D}$ is at most the sum of the norms
of the restrictions of $S-D$ to these subspaces, that is,
\begin{equation}\label{eq:SD}
 \norm{S-D}\le\bd
\end{equation}
\cite[(2.7)]{BCNR}, where the \emph{boundary sum} is~\cite[(2.8)]{BCNR}
\begin{equation}\label{eq:boundary}
 \bd=\sum_{\text{copy heads}}\frac{\norm{\xi_{d-1}}\gamma_r\rho^d}{s_r}
 +\sum_{\text{recursion heads}}\frac1{\Gamma_r}\Bigl\lVert
 g_{r,n_r}-\sum_{j=0}^{\ell}a_{r,j}h_{r-1,n_r+j}\Bigr\rVert
 +\sum_{r<r_*-1}\frac{\norm{h_{r+1,0}}}{\gamma_r\rho^{c-1}} .
\end{equation}
(In~\cite{BCNR} the boundary sum is denoted by $\beta$; we reserve $\beta$ for
bilinear forms.)

\begin{lemma}[{\cite[Lemma~2.2]{BCNR}}]\label{lem:lowpowers}
Let $0<\tau\le1$ and suppose that $\rho^d\le1+\tau$. Put
$B=\max\{1+\tau,\max_{0\le k<d}\norm{t^k}\}$, and suppose that
$\bd\le\delta$, where $2(d+1)B^2\delta\le\eta\le1$. Then $\norm{S-D}\le\eta$,
and for every polynomial $p$ of degree at most $d$ and every copy head
$J_rK$:
\begin{align}
 \norm{p(S)-p(D)}&\le\eta\one p,\label{eq:lowdiff}\\
 \norm{p(S)}&\le\max\{\norm{p(t)},(1+\tau)\one p\}+\eta\one p,
 \label{eq:lownorm}\\
 \max\bigl\{\norm{p(S)J_r-J_rp(t)},\norm{p(S)^*J_r-J_rp(t)^*}\bigr\}
 &\le\eta\one p,\label{eq:lowinter}\\
 \Bigl\lVert p(S)-\sum_{\text{copy heads}}J_rp(t)J_r^*\Bigr\rVert
 &\le(1+\tau+\eta)\one p,\label{eq:lowcomp}
\end{align}
where the sum is over the rows $r$ with a copy head.
\end{lemma}

\begin{proof}
The proof is that of~\cite[Lemma~2.2]{BCNR}. On a recursion head or a gap,
the $k$th power of $D$ has norm at most $\rho^k\le1+\tau$ for $0\le k\le d$.
On a copy head $J_rK$ it is $J_rt^kJ_r^*$, and $t^d=0$. Since $D$ is
the orthogonal sum of its restrictions to the heads and to the gaps,
$\norm{D^k}\le B$ for $0\le k\le d$. We claim that $\norm{S^k}\le2B$ for
$0\le k\le d$. This holds for $k=0$. If $1\le k\le d$ and it holds for all
$j<k$, then the identity
\[
 S^k-D^k=\sum_{j=0}^{k-1}D^{k-1-j}(S-D)S^j
\]
and $\norm{S-D}\le\bd\le\delta$ (see \eqref{eq:SD}) give
$\norm{S^k-D^k}\le k\cdot B\cdot\delta\cdot2B=2kB^2\delta\le\eta$, and hence
$\norm{S^k}\le B+\eta\le2B$, since $\eta\le1<1+\tau\le B$. This proves the
claim, and it shows that $\norm{S^k-D^k}\le\eta$ for $0\le k\le d$; for
$k=1$ this is $\norm{S-D}\le\eta$. Summing these bounds with the weights
$\abs{p_k}$, where $p(z)=\sum_{k\le d}p_kz^k$, proves \eqref{eq:lowdiff}.

The other three estimates follow from \eqref{eq:lowdiff} and the action of
$p(D)$ on its reducing subspaces. On a copy head $J_rK$ we have
$p(D)J_r=J_rp(t)$ and $p(D)^*J_r=J_rp(t)^*$; together with \eqref{eq:lowdiff},
applied to $p(S)-p(D)$ and to its adjoint, this gives \eqref{eq:lowinter}.
The restriction of $p(D)$ to a copy head has norm $\norm{p(t)}$, and its
restrictions to the recursion heads and to the gaps have norm at most
$\sum_k\abs{p_k}\rho^k\le(1+\tau)\one p$. Since $p(D)$ is the orthogonal sum
of its restrictions, $\norm{p(D)}\le\max\{\norm{p(t)},(1+\tau)\one p\}$ and
$\norm{p(D)-\sum J_rp(t)J_r^*}\le(1+\tau)\one p$, with the sum over all copy
heads; by \eqref{eq:lowdiff} this gives \eqref{eq:lownorm} and
\eqref{eq:lowcomp}.
\end{proof}

\subsection{A separation lemma for several groups}\label{subsec:multigroup}

\begin{definition}\label{def:multigroup}
Let $(K,t,e)$ be a block of dimension $d\ge1$, let $G\ge1$ be an integer,
$\lambda\ge2$, $u\in(0,1)$, $\rho>1$, and let $P\ge d+2$ be an integer. A
\emph{$G$-group grid with parameters $(\lambda,u)$} is a grid of
Section~\ref{subsec:grids} with $r_*=Gd$ rows of length $c=P$ and $\ell=1$,
arranged in groups $\sigma=1,\dots,G$ of $d$ consecutive rows with first rows
$r_\sigma=(\sigma-1)d$, such that for each $\sigma$ and $0\le j<d$ the row
$r_\sigma+j$ has gap scale $\gamma_\sigma$; for $j=0$ a copy head with
isometry $J_\sigma$ and copy scale $s_\sigma$; and for $j\ge1$ a recursion
head of length $d-j$ with polynomial $c_\sigma z$ and head scale
$\Gamma_\sigma$; where
\begin{equation}\label{eq:mg-scales}
 \Gamma_\sigma=us_\sigma,\quad\gamma_\sigma=u^2s_\sigma,
 \quad\abs{c_\sigma}\le\lambda\
 (c_\sigma=0\text{ allowed}),\quad s_1=1,\quad
 s_{\sigma+1}\le u\gamma_\sigma\ (\sigma<G).
\end{equation}
Thus, for $0\le j<d$ and $0\le i<P$,
\begin{equation}\label{eq:gadget}
\begin{aligned}
 h_{r_\sigma,i}&=s_\sigma J_\sigma t^ie&&(i<d),\\
 h_{r_\sigma+j,i}&=c_\sigma h_{r_\sigma+j-1,i+1}
 +\Gamma_\sigma\phi_{r_\sigma+j,i}
 &&(j\ge1,\ i+j<d),\\
 h_{r_\sigma+j,i}&=\gamma_\sigma\rho^i\phi_{r_\sigma+j,i}&&(i+j\ge d).
\end{aligned}
\end{equation}
We write $(E,S,J_1e)$ for its block ($J_1e=h_{0,0}$, $\dim E=GdP$), $D$ for
its comparison operator, and $Z_c=\sum_{\sigma=1}^Gc_\sigma J_\sigma
tJ_\sigma^*$.
\end{definition}

The ranges $J_\sigma K$ are spanned by disjoint sets of coordinates, so they are
mutually orthogonal. For $G=2$, $c_1=-\lambda$, $c_2=\lambda$, and
$s_2=u^3$ this is the grid of~\cite[Proposition~3.1, Step~1]{BCNR}.

\begin{lemma}\label{lem:multigroup}
Let $0<\tau,\eta\le1$, $\rho=(1+\tau)^{1/d}$,
$B=\max\{1+\tau,\max_{0\le k<d}\norm{t^k}\}$, and
\begin{gather*}
 C_1=\max\{(1+\tau)\kappa,(1+\tau)(1+\lambda)\},\qquad
 M_0=(1+\lambda)^d(\kappa'+1),\\
 C_2=2\kappa(3+\kappa')+2d^2\bigl[(1+\tau)(1+\lambda)+\kappa'\bigr].
\end{gather*}
Consider a $G$-group grid with parameters $(\lambda,u)$, and suppose that
\begin{equation}\label{eq:mg-u}
 (2Gd-1)C_1u\le\frac{\eta}{2(d+1)B^2},\qquad\tfrac G2C_2u\le1,\qquad
 M_0\le u^6\rho^{P-1}.
\end{equation}
Then:
\begin{enumerate}[label=\textup{(\alph*)}]
\item $J_1K,\dots,J_GK$ reduce $D$, and $DJ_\sigma=J_\sigma t$ for each
 $\sigma$.
\item $\bd\le(2Gd-1)C_1u$. Hence $\norm{S-D}\le\eta$, and the estimates
 \eqref{eq:lowdiff}--\eqref{eq:lowinter} hold for every polynomial of degree
 at most $d$ and each copy head $J_\sigma K$.
\item There is an operator $Y$ with $\norm Y\le1$ and
 $\norm{S^P-Z_c-Y}\le\frac G2C_2u\le1$; hence $\norm{S^P-Z_c}\le2$.
\item The chain vectors of each group lie in the span of the coordinates of
 that group, and $S^{dP}J_\sigma=(s_{\sigma+1}/s_\sigma)J_{\sigma+1}$ for
 $\sigma<G$.
\end{enumerate}
\end{lemma}

\begin{proof}
\emph{Step 1: three facts.}
\begin{enumerate}[label=(F\arabic*)]
\item By induction along the rows of a group, \eqref{eq:gadget} shows that
 the chain vectors of group $\sigma$ lie in the span of its coordinates;
 conversely the coordinates of group $\sigma$ are combinations of chain vectors
 of group $\sigma$.
\item By \eqref{eq:mg-scales}, $s_{\sigma+1}/\gamma_\sigma\le u$,
 $s_{\sigma+1}/\Gamma_\sigma\le u^2$, and $s_{\sigma+1}/s_\sigma\le u^3$.
\item Iterating \eqref{eq:gadget}, for $0\le j<d$,
 $h_{r_\sigma+j,0}=c_\sigma^jh_{r_\sigma,j}
 +\Gamma_\sigma\sum_{k<j}c_\sigma^k\phi_{r_\sigma+j-k,k}$
 (with $0^0=1$; the coordinates $\phi_{r_\sigma+j-k,k}$ lie in recursion
 heads since $k+(j-k)<d$). Hence $\norm{h_{r_\sigma+j,0}}\le
 s_\sigma(\lambda^j\kappa'+u\sum_{k<j} \lambda^k)\le s_\sigma M_0$.
\end{enumerate}
(a) holds by the definition of $D$, and (d) follows from (F1) and
$S^{dP}h_{r_\sigma,i}=S^{dP}h_{r_\sigma P+i}=h_{r_{\sigma+1},i}$.

\emph{Step 2: the boundary sum.} We bound the three sums of
\eqref{eq:boundary}, using $\rho^{P-1}\ge M_0u^{-6}$ and $\norm e\le\kappa'
\le M_0$.
\begin{itemize}
\item $G$ copy heads:
 $\norm{\xi_{d-1}}\gamma_\sigma\rho^d/s_\sigma\le(1+\tau)\kappa u^2\le C_1u$.
\item $G(d-1)$ recursion heads: for the row $r=r_\sigma+j$, $j\ge1$, the vector
 is $g_{r,d-j}-c_\sigma h_{r-1,d-j+1}$, where
 $h_{r-1,d-j+1}=g_{r-1,d-j+1}$ is the first gap vector of row $r-1$ (whose
 head has length $d-j+1$, and $d-j+1\le d<P$). Both terms are multiples of
 coordinates in columns at most $d$, so the contribution is at most
 $(1+\tau)(1+\abs{c_\sigma})\gamma_\sigma/\Gamma_\sigma
 \le(1+\tau)(1+\lambda)u\le
 C_1u$.
\item $Gd-1$ row ends, $\norm{h_{r+1,0}}/(\gamma_r\rho^{P-1})$: if $r,r+1$
 lie in the same group $\sigma$, this is at most $s_\sigma M_0/(s_\sigma
 u^2\rho^{P-1})\le u^4$ by (F3); if $r$ is the last row of group $\sigma$ and
 $r+1=r_{\sigma+1}$, it is
 $\norm{s_{\sigma+1}J_{\sigma+1}e}/(\gamma_\sigma\rho^{P-1})\le
 u\kappa'\rho^{-(P-1)}\le u^7$ by (F2). Both are at most $u\le C_1u$.
\end{itemize}
So $\bd\le(2Gd-1)C_1u\le\eta/(2(d+1)B^2)$, and Lemma~\ref{lem:lowpowers}
with $\delta=\eta/(2(d+1)B^2)$ gives (b).

\emph{Step 3: one whole row.} We compute $S^P$ on the coordinates by
\eqref{eq:onerow}; Table~\ref{tab:onerow} lists all cases, and every
coordinate occurs in exactly one of its rows. The entries are obtained as
follows.

(1) $S^PJ_\sigma t^ie=s_\sigma^{-1}h_{r_\sigma+1,i}$. If $d\ge2$ and $i<d-1$,
this is $c_\sigma J_\sigma t^{i+1}e+u\phi_{r_\sigma+1,i}$ by
\eqref{eq:gadget}. If $d\ge2$ and $i=d-1$, then
$h_{r_\sigma+1,d-1}=\gamma_\sigma\rho^{d-1}\phi_{r_\sigma+1,d-1}$ is a gap
vector (the head of row $r_\sigma+1$ has length $d-1$), and $c_\sigma
J_\sigma t^de=0$. If $d=1$, then $S^PJ_\sigma
e=s_\sigma^{-1}h_{r_{\sigma+1},0}=(s_{\sigma+1}/s_\sigma)J_{\sigma+1}e$ for
$\sigma<G$ and $S^PJ_Ge=0$, while $t=0$. In all cases, by (F2),
$\norm{(S^PJ_\sigma-c_\sigma J_\sigma t)t^ie}\le(3+\kappa')u$, and therefore
$\norm{(S^P-Z_c)J_\sigma}\le\kappa(3+\kappa')u$, since $Z_cJ_\sigma=c_\sigma
J_\sigma t$.

(2) If $r,r+1$ lie in the same group and $i$ is a gap column of row $r$, it
is a gap column of row $r+1$ (the heads become shorter), and
$S^P\phi_{r,i}=\phi_{r+1,i}$.

(3), (4) For $j\ge1$ and $i+j<d$, $S^P\phi_{r,i}=\Gamma_\sigma^{-1}
(h_{r+1,i}-c_\sigma h_{r,i+1})$. If $i+j+1<d$, this is $\phi_{r+1,i}$. If
$i+j+1=d$ and $j<d-1$, both vectors are first gap vectors, of norm at most
$(1+\tau)\gamma_\sigma$.

(5) If $j=d-1\ge1$ and $i=0$, then $h_{r,1}$ is the first gap vector of row
$r$, and $h_{r+1,0}=s_{\sigma+1}J_{\sigma+1}e$ ($\sigma<G$) or $0$
($\sigma=G$); by (F2) the norm is at most $u^2\kappa'+\lambda(1+\tau)u$.

(6), (7) For the last row $r=r_\sigma+d-1$ of a group the gap columns are
$i\ge1$, and $S^P\phi_{r,i}=(\gamma_\sigma\rho^i)^{-1}h_{r+1,i}$. For
$\sigma<G$, $h_{r_{\sigma+1},i}=\gamma_{\sigma+1}\rho^i\phi_{r_{\sigma+1},i}$
for $i\ge d$, with $\gamma_{\sigma+1}/\gamma_\sigma=s_{\sigma+1}/s_\sigma\le
u^3$, and $h_{r_{\sigma+1},i}= s_{\sigma+1}J_{\sigma+1}t^ie$ for $i<d$, with
$s_{\sigma+1}/\gamma_\sigma\le u$. For $\sigma=G$, $h_{Gd,i}=0$.

\begin{table}[htbp]\centering\small
\caption{Step~3 of the proof of Lemma~\ref{lem:multigroup}: the action of
$S^P$, $Y$, and $X=S^P-Z_c-Y$ on the coordinates. For $G=2$ this
is~\cite[Table~2]{BCNR}.}
\label{tab:onerow}
\begin{tabular}{@{}>{\raggedright\arraybackslash}p{0.29\textwidth}
>{\raggedright\arraybackslash}p{0.34\textwidth}
>{\raggedright\arraybackslash}p{0.13\textwidth}
>{\raggedright\arraybackslash}p{0.16\textwidth}@{}}
\toprule
Coordinates $\phi_{r,i}$, $r=r_\sigma+j$&$S^P\phi_{r,i}$&$Y\phi_{r,i}$&Bound for
$\norm{X\phi_{r,i}}$\\
\midrule
(1) copy heads ($j=0$, $i<d$): $S^PJ_\sigma t^ie$
&$c_\sigma J_\sigma t^{i+1}e+u\phi_{r_\sigma+1,i}$ ($i<d-1$);
gap vector of norm $\le(1+\tau)u^2$ ($i=d-1\ge1$);
$(s_{\sigma+1}/s_\sigma)J_{\sigma+1}e$ or
$0$ ($d=1$)&$0$&$\norm{XJ_\sigma}\le\kappa(3+\kappa')u$\\
(2) gaps inside a group: $j<d-1$, $i\ge d-j$&$\phi_{r+1,i}$&$\phi_{r+1,i}$&$0$\\
(3) interior of a recursion head: $1\le j<d-1$, $i<d-j-1$&$\phi_{r+1,i}$&
$\phi_{r+1,i}$&$0$\\
(4) last coordinate of a recursion head: $1\le j<d-1$, $i=d-j-1$&
$\Gamma_\sigma^{-1}(h_{r+1,i}-c_\sigma h_{r,i+1})$, two gap vectors&$0$&
$(1+\tau)(1+\lambda)u$\\
(5) last recursion coordinate of a group: $j=d-1\ge1$, $i=0$&
$\Gamma_\sigma^{-1}(h_{r+1,0}-c_\sigma h_{r,1})$,
$h_{r+1,0}=s_{\sigma+1}J_{\sigma+1}e$ or $0$&$0$&
$[(1+\tau)\lambda+\kappa']u$\\
(6) gap of the last row of group $\sigma<G$
&$(s_{\sigma+1}/s_\sigma)\phi_{r+1,i}$ ($i\ge d$);
$(s_{\sigma+1}/\gamma_\sigma)\rho^{-i}J_{\sigma+1}t^ie$ ($1\le i<d$)
&same ($i\ge d$); $0$
($i<d$)&$0$ ($i\ge d$); $\kappa'u$ ($i<d$)\\
(7) gap of the last row of group $G$&$0$&$0$&$0$\\
\bottomrule
\end{tabular}
\end{table}

Define $Y$ by the third column. Its nonzero values are multiples, of
modulus at most $1$, of distinct coordinate vectors, so $\norm Y\le1$. The
operator $Z_c$ vanishes outside the copy heads. Hence $X=S^P-Z_c-Y$
vanishes on all coordinates with $i\ge d$; its restriction to each copy head
has norm at most $\kappa(3+\kappa')u$; and each of the $Gd(d-1)$
coordinates with $i<d$ outside the copy heads is mapped to a vector of norm
at most $[(1+\tau)(1+\lambda)+\kappa']u$. So
$\norm X\le G\kappa(3+\kappa')u+Gd^2[(1+\tau)(1+\lambda)+\kappa']u=
\frac G2C_2u\le1$, which proves (c).
\end{proof}

\subsection{The separation grid with a small third copy}\label{subsec:gadget}

\begin{definition}\label{def:gadget}
Let $(K,t,e)$ be a block of dimension $d\ge1$, and let $\lambda\ge2$,
$u\in(0,1)$, $\rho>1$, $P\ge d+2$, and $0<\eps\le1$. The grid $\cG_\eps$ is
the $3$-group
grid with parameters $(\lambda,u)$ in which the groups are labeled
$-,+,0$ (in this order) and
\[
 c_-=-\lambda,\ \ c_+=+\lambda,\ \ c_0=0;\qquad
 s_-=1,\ \ s_+=\eps u^3,\ \ s_0=\eps u^6 .
\]
Conditions \eqref{eq:mg-scales} hold: $s_+=\eps u\cdot\gamma_-\le u\gamma_-$
and $s_0=u\gamma_+$. The first rows of the groups are $r_-=0$, $r_+=d$, and
$r_0=2d$. We write $(E,S,J_-e)$ for the block, $D$ for the comparison operator,
and
\[
 Z=J_+tJ_+^*-J_-tJ_-^*,\qquad V=\tfrac1{\sqrt2}(J_-+J_+);
\]
thus $Z_c=\lambda Z$.
\end{definition}

For $\eps=1$ the first two groups have the scales of the grid
of~\cite[Proposition~3.1]{BCNR}. The parameter $\eps$ enters
\eqref{eq:mg-scales} only through the ratio $s_+/\gamma_-=\eps u$, where it
helps; this is why nothing in the next proposition depends on $\eps$, except
the reach constant $\mu$.

\begin{proposition}\label{prop:gadget}
Let $(K,t,e)$ be a block of dimension $d\ge1$, let $0<\tau,\eta\le1$ and
$\lambda\ge2$, and let $\rho$, $B$, $C_1$, $M_0$, $C_2$ be as in
Lemma~\textup{\ref{lem:multigroup}}. Fix $u\in(0,1)$ with
\begin{equation}\label{eq:u}
 (6d-1)C_1u\le\frac{\eta}{2(d+1)B^2}\qquad\text{and}\qquad2C_2u\le1,
\end{equation}
and an integer $P_0\ge d+2$ with $M_0\le u^6\rho^{P_0-1}$. For every integer
$P\ge P_0$ and every $\eps\in(0,1]$ the grid $\cG_\eps$ satisfies:
\begin{enumerate}[label=\textup{(\alph*)}]
\item \emph{Comparison.} $J_-K$, $J_+K$, and $J_0K$ reduce $D$, and
 $DJ_\sigma=J_\sigma t$ for each $\sigma$. In particular $DV=Vt$.
\item \emph{Low powers.} $\norm{S-D}\le\eta$, and
 \eqref{eq:lowdiff}--\eqref{eq:lowinter} hold for every polynomial of degree
 at most $d$ and each of the three copy heads.
\item \emph{A long power.} $\norm{S^P-\lambda Z}\le2$.
\item \emph{Splitting.} Put $\varpi=(3B+2)/\lambda+\eta B/2$. Let $\theta>0$,
 and let $p_\pm\in z^2\C[z]$ be polynomials of degree less than $d$ with
 $\one{p_\pm}\le\theta$ and $\norm{p_\pm(t)}\le1$. There is
 $g\in z^2\C[z]$ of degree less than $3dP$ with $\one g\le2\theta/\lambda$,
 $\norm{g(S)}\le1$, and
 \[
  \norm{g(S)-J_+p_+(t)J_+^*-J_-p_-(t)J_-^*}\le4\theta\bigl[(B+1)\varpi
  +\eta B\bigr].
 \]
\item \emph{Reach.} For every $\theta'>0$ there is $\mu>0$ with the
 following property. If $v,w\in E$ satisfy $\norm v,\norm w\le2$ and
 $\norm{\sqrt2J_-^*v},\norm{\sqrt2J_+^*w}\ge\frac12$, then there is
 $g\in z^2\C[z]$ of degree less than $3dP$ with $\one g\le\theta'$,
 $\norm{g(S)}\le1$, and $\re\ip{g(S)v}{w}\ge\mu$.
\item \emph{The third copy.} With $\pi(z)=s_+^{-1}z^{dP}$ one has
 $\pi(S)J_-=J_+$ and $\pi(S)J_+=\eps^{-1}J_0$.
\end{enumerate}
The zero polynomial is allowed wherever a degree bound occurs. The numbers
$u$ and $P_0$, and the bounds in \textup{(b)--(d)}, depend neither on $P$
nor on $\eps$; the number $\mu$ in \textup{(e)} depends on $\theta'$, on
$(K,t,e)$, on $P$, and on $\eps$.
\end{proposition}

Apart from the third copy in (a) and (b), and the degree bound $3dP$
instead of $2dP$ in (d) and (e), parts (a)--(e) are the conclusions
of~\cite[Proposition~3.1]{BCNR}, with two omissions: from (a) the description
of $D$ on the orthogonal complement of the copies, and from (b) the estimate
\eqref{eq:lowcomp}. Neither is needed here.

\begin{proof}
\emph{\textup{(a)--(c)} and \textup{(f)}.} Conditions \eqref{eq:u} and
$M_0\le u^6\rho^{P-1}$
are \eqref{eq:mg-u} for $G=3$ (as $\frac32C_2u\le2C_2u\le1$). So (a), (b),
and (c) are Lemma~\ref{lem:multigroup}(a)--(c), with $Z_c=\lambda Z$, and
$DV=Vt$ follows from $DJ_\pm=J_\pm t$. By Lemma~\ref{lem:multigroup}(d),
$S^{dP}J_-=s_+J_+$ and $S^{dP}J_+=(s_0/s_+)J_0$, so $\pi(S)J_-=J_+$ and
$\pi(S)J_+=s_0s_+^{-2}J_0=\eps^{-1}J_0$.

\emph{\textup{(d)}: splitting.} We follow Step~4 of the proof
of~\cite[Proposition~3.1]{BCNR}; the copy $J_0K$ plays no role in this step.
Put $D_\pm=J_\pm t^2J_\pm^*$. Since $J_-K$ and $J_+K$ are orthogonal, we
have $J_\pm^*J_\mp=0$, and so $Z^2=D_++D_-$; moreover $DZ=D_+-D_-$, because
$DJ_\pm=J_\pm t$ by (a). Next, $\norm Z=\norm t\le B$ (if $d=1$, then $t=0$
and $Z=0$). Hence $\norm{(S-D)Z}\le\eta B$ by (b), and
$\norm{\lambda^{-1}S^P-Z}\le2/\lambda$ by (c). Finally
$\norm S\le\max\{\norm t,1+\tau\}+\eta\le B+1$, by \eqref{eq:lownorm} for
the polynomial $z$. Write $L=\lambda^{-1}S^P$ for the moment. As
$\lambda\ge2$,
\begin{align*}
 \norm{L^2-(D_++D_-)}
 &=\norm{(L-Z)Z+Z(L-Z)+(L-Z)^2}\\
 &\le2\norm Z\norm{L-Z}+\norm{L-Z}^2\le(4B+2)/\lambda,\\
 \norm{SL-(D_+-D_-)}
 &=\norm{S(L-Z)+(S-D)Z}\\
 &\le\norm S\norm{L-Z}+\norm{(S-D)Z}\le(2B+2)/\lambda+\eta B .
\end{align*}
Now $\frac12(L^2\pm SL)=g_\pm(S)$, where
\[
 g_\pm(z)=\tfrac12\bigl(\lambda^{-2}z^{2P}\pm\lambda^{-1}z^{P+1}\bigr)
\]
is a polynomial divisible by $z^2$ with $\one{g_\pm}\le1/\lambda$, and
$D_\pm=\frac12[(D_++D_-)\pm(D_+-D_-)]$. So the two estimates give
\begin{equation}\label{eq:sigma}
 \norm{g_\pm(S)-D_\pm}\le(3B+2)/\lambda+\eta B/2=\varpi .
\end{equation}

If $d\le2$, then $p_\pm=0$, because $p_\pm$ is divisible by $z^2$ and has
degree less than $d$; in this case $g=0$ satisfies~(d). Let $d\ge3$, and
write $p_\pm=z^2\tilde p_\pm$, so that $\one{\tilde p_\pm}\le\theta$ and
$\deg\tilde p_\pm\le d-3$. Then $\norm{t^2}\le B$ and
$\norm{\tilde p_\pm(t)}\le B\theta$, and \eqref{eq:lownorm} gives
$\norm{\tilde p_\pm(S)}\le(B+1)\theta$. Since
$J_\pm p_\pm(t)J_\pm^*=J_\pm\tilde p_\pm(t)\,t^2J_\pm^*$ and
$\tilde p_\pm(S)D_\pm=\tilde p_\pm(S)J_\pm\,t^2J_\pm^*$, we get from
\eqref{eq:sigma} and from \eqref{eq:lowinter} for the copy heads $J_\pm K$
\begin{align*}
 \norm{\tilde p_\pm(S)g_\pm(S)-J_\pm p_\pm(t)J_\pm^*}
 &\le\norm{\tilde p_\pm(S)}\,\norm{g_\pm(S)-D_\pm}
 +\norm{(\tilde p_\pm(S)J_\pm-J_\pm\tilde p_\pm(t))\,t^2J_\pm^*}\\
 &\le(B+1)\theta\varpi+\eta\theta B
 =\theta\bigl[(B+1)\varpi+\eta B\bigr].
\end{align*}
Let $g_0=\tilde p_+g_++\tilde p_-g_-$ and
$A_0=J_+p_+(t)J_+^*+J_-p_-(t)J_-^*$. Then $g_0\in z^2\C[z]$,
$\one{g_0}\le2\theta/\lambda$, and
$\norm{g_0(S)-A_0}\le2\theta[(B+1)\varpi+\eta B]$. The operator $A_0$ is a
contraction, because $\norm{p_\pm(t)}\le1$ and $J_-K\perp J_+K$. Let $g$ be
the residue of $g_0$ modulo $z^{3dP}$, divided by
$\max\{1,\norm{g_0(S)}\}$. Then $g\in z^2\C[z]$ has degree less than $3dP$,
$\one g\le\one{g_0}\le2\theta/\lambda$, and, since $S^{3dP}=0$,
$g(S)=g_0(S)/\max\{1,\norm{g_0(S)}\}$. Hence $\norm{g(S)}\le1$ and
\[
 \norm{g(S)-g_0(S)}=\max\{\norm{g_0(S)}-1,0\}\le\norm{g_0(S)-A_0},
\]
since $\norm{A_0}\le1$. Therefore
$\norm{g(S)-A_0}\le2\norm{g_0(S)-A_0}\le4\theta[(B+1)\varpi+\eta B]$, which
is (d).

\emph{\textup{(e)}: reach.} We follow Step~5 of the proof
of~\cite[Proposition~3.1]{BCNR}. Number the chain basis by $h_k$, $k=rP+i$
($0\le k<3dP$), so that $\ran S^k=\spn\{h_j:j\ge k\}$, and put
$k_0=(d-1)P+1$. Every chain vector of index at least $k_0$ is orthogonal to
$J_-K$: in group $-$ a head vector $h_{j,i}$ has $i+j<d$, hence index at
most $(d-1)P$; the other chain vectors of group $-$ are multiples of gap
coordinates; and the chain vectors of groups $+$ and $0$ lie in the span of
their own coordinates, by Lemma~\ref{lem:multigroup}(d). Thus
$\ran S^{k_0}\perp J_-K$. On the other hand
$J_+K=\spn\{h_{d,i}:i<d\}$ and these vectors have indices at least
$dP\ge k_0+1$, so $J_+K\subseteq\ran S^{k_0+1}$.

Let $v,w$ be as in (e), and expand $v=\sum_jv_jh_j$ in the chain basis.
Since $J_-^*v\ne0$, the vector $v$ is not orthogonal to $J_-K$, so the
smallest index $k$ with $v_k\ne0$ satisfies $k<k_0$. For $i\ge0$ the vector
$S^iv=\sum_jv_jh_{j+i}$ is $v_kh_{k+i}$ plus a combination of chain vectors
of index greater than $k+i$; hence the vectors $S^iv$, $0\le i<3dP-k$, form
a basis of $\spn\{h_j:j\ge k\}=\ran S^k$. Consequently
\[
 \{g(S)v:g\in z^2\C[z]\}=S^2(\ran S^k)=\ran S^{k+2}\supseteq\ran S^{k_0+1}
 \supseteq J_+K .
\]
So there is a polynomial in $z^2\C[z]$ whose value at $S$ maps $v$ to
$J_+J_+^*w$. Its residue modulo $z^{3dP}$ has the same value at $S$;
multiplying this residue by a sufficiently small positive number we obtain
$g_{v,w}\in z^2\C[z]$ of degree less than $3dP$ with
$\one{g_{v,w}}\le\theta'$ and $\norm{g_{v,w}(S)}\le1$ such that
$g_{v,w}(S)v$ is a positive multiple of $J_+J_+^*w$. Then
$\mu_{v,w}:=\re\ip{g_{v,w}(S)v}{w}>0$, because
$\ip{J_+J_+^*w}{w}=\norm{J_+^*w}^2>0$. By continuity, there
is an open neighborhood $N_{v,w}$ of $(v,w)$ in $E\times E$ such that
$\re\ip{g_{v,w}(S)v'}{w'}\ge\mu_{v,w}/2$ for all $(v',w')\in N_{v,w}$. The
set
\[
 \mathcal K=\bigl\{(v,w)\in E\times E:\norm v,\norm w\le2,\
 \norm{\sqrt2J_-^*v}\ge\tfrac12,\ \norm{\sqrt2J_+^*w}\ge\tfrac12\bigr\}
\]
is compact, being closed and bounded in the finite-dimensional space
$E\times E$, and it is not empty: it contains $(J_-x,J_+x)$ for every unit
vector $x\in K$. It is covered by the open sets $N_{v,w}$,
$(v,w)\in\mathcal K$; choose a finite subcover
$N_{v_1,w_1},\dots,N_{v_s,w_s}$, where $s\ge1$, and put
$\mu=\frac12\min_{1\le i\le s}\mu_{v_i,w_i}>0$. Every pair
$(v,w)\in\mathcal K$ lies in some $N_{v_i,w_i}$, and then $g=g_{v_i,w_i}$
has the properties required in (e). The number $\mu$ is obtained by
compactness, and no estimate for it is available; it depends on $\theta'$
and on the whole block $(E,S,J_-e)$, hence on $(K,t,e)$, on $P$, and on
$\eps$.
\end{proof}

\begin{remark}\label{rem:thirdcopy}
In the grid of~\cite[Proposition~3.1]{BCNR} the chain ends after the second
group, so $S^{dP}J_+=0$. In $\cG_\eps$, by contrast,
$S^{dP}J_+=u^3J_0\ne0$, by Proposition~\ref{prop:gadget}(f).
The identity $S^{dP}J_+=0$ is what makes the operators of~\cite{BCNR}
weakly mixing: with it, a polynomial in $S$ exchanges $J_-a$ and $Va$, up to
the factors $\sqrt2$ and $1/\sqrt2$ and a small error
(Lemma~\ref{lem:bw-skew}), and products of such polynomials over many
levels give Corollary~\ref{cor:bw-HC}.
\end{remark}

\section{Row forms on the separation grid}\label{sec:BM}

Let $\beta_K$ be a bilinear form on a block $(K,t,e)$ of dimension $d$,
balanced for $t$, with symbol $\psi$ (Lemma~\ref{lem:hankel}). In this
section we solve problem~\eqref{eq:intro-P} of
Section~\ref{subsec:informal} for the separation step: we extend $\beta_K$
to the new block $(E,S,J_-e)$ of the grid $\cG_\eps$ of
Section~\ref{sec:gadget}. The extension is the row form of $\cG_\eps$, a
Hankel form whose symbol is given by a formula
(Section~\ref{subsec:gadgetform}); how one is led to this symbol is
explained in Section~\ref{subsec:informal} (see \eqref{eq:intro-want}). The
section has two results.
The row form is compatible with the embedding $V$ of the old block exactly
(Lemma~\ref{lem:gadgetcompat}), and its norm exceeds $\norm{\beta_K}$ by as
little as we wish if first the row length $P$ is chosen large and then
$\eps$ small (Proposition~\ref{prop:gadgetform}). These two choices are
made in steps (S3) and (S4) of Section~\ref{subsec:construction}.

\subsection{Row forms of a grid}\label{subsec:rowforms}
Consider a grid as in Section~\ref{subsec:grids}, with $r_*$ rows of length
$c$ and chain basis $(h_{r,i})$. We identify $h_{r,i}$ with the monomial
$X^rz^i$, and for $u=\sum u_{r,i}h_{r,i}\in E$ we write
$\tilde u=\sum u_{r,i}X^rz^i\in\C[X,z]$. Let $\Lambda$ be a linear functional
on $\C[X,z]$ with $\Lambda(X^rF)=0$ for $r\ge r_*$ and every $F\in\C[z]$.
The \emph{row form with functional $\Lambda$} is the Hankel form with symbol
\[
 \chi_{rc+b}=\Lambda(X^rz^b)\qquad(r\ge0,\ 0\le b<c);
\]
note that $\chi_m=0$ for $m\ge r_*c=\dim E$, so it is balanced for $S$.

\begin{lemma}\label{lem:carryfree}
Let $\beta$ be the row form with functional $\Lambda$, and let $u,v\in E$.
If the $z$-degrees $a$ of $\tilde u$ and $a'$ of $\tilde v$ satisfy
$a+a'<c$, then $\beta(u,v)=\Lambda(\tilde u\tilde v)$.
\end{lemma}

\begin{proof}
By bilinearity it suffices to take $u=h_{r,i}$ and $v=h_{r',i'}$ with
$i+i'<c$. Then $\beta(u,v)=\chi_{(r+r')c+(i+i')}=\Lambda(X^{r+r'}z^{i+i'})$,
since $0\le i+i'<c$.
\end{proof}

By the definition of the chain vectors in Section~\ref{subsec:grids}, in
particular \eqref{eq:rec}, the coordinates have the following polynomials
(we use
the orthonormal basis $J_rx_0,\dots,J_rx_{d-1}$ of a copy head, $(x_k)$ an
orthonormal basis of $K$, instead of the coordinates $\phi_{r,i}$, $i<d$; this
changes the matrix of a form by a unitary congruence only):
\begin{equation}\label{eq:expansions}
 \widetilde{J_rx}=s_r^{-1}X^r\hat x(z),\qquad
 \tilde\phi_{r,i}=\Gamma_r^{-1}X^{r-1}z^i\bigl(X-a_r(z)\bigr),\qquad
 \tilde\phi_{r,i}=(\gamma_r\rho^i)^{-1}X^rz^i
\end{equation}
for copy heads, recursion heads, and gaps respectively, where
$\hat x(z)=\sum_{i<d}\xi_i(x)z^i$. Their $z$-degrees are at most $d-1$, at
most $i+\ell$, and $i$; we write $\bar c(k)$ for the $z$-degree of the
polynomial of the coordinate $k$. The coefficients of these polynomials are
the expansion coefficients $w_{ka}$ of the coordinates in the chain basis,
and $\norm{w_k}_1\le\kappa s_r^{-1}$, $\norm{w_k}_1\le\Gamma_r^{-1}
(1+\one{a_r})$, and $\norm{w_k}_1=(\gamma_r\rho^i)^{-1}$ respectively
(for the first, $\sum_i\abs{\xi_i(x)}\le\kappa$ for a unit vector $x$).

For a single group of rows of length $P$ with coefficient $c$
(Section~\ref{subsec:onegroup}) we take
\begin{equation}\label{eq:Lambda-sep}
 \Lambda_c(F)=\psi\bigl(F(cz,z)\bigr),\qquad\text{so that}\qquad
 \chi_{rP+b}=c^r\psi_{r+b},
\end{equation}
where $\psi$ is applied to polynomials as in Lemma~\ref{lem:hankel}(c);
$\Lambda_c$ vanishes on $X^rF$ for $r\ge d$, since $\Lambda_c(X^rF)=
c^r\psi(z^rF)$ and $\psi$ vanishes on $z^d\C[z]$, and it vanishes on every
multiple of $X-cz$. The choice is suggested by the grids of
Section~\ref{sec:gadget}: there the row shift $S^P$ acts on the copy head of
a group with coefficient $c$ approximately as $c\,t$
(Table~\ref{tab:onerow}, row~(1)), and with $\Lambda_c$ the form sees the
monomial $X$, a step down by one row, as $cz$.

\subsection{One group}\label{subsec:onegroup}

\begin{lemma}\label{lem:onegroup}
Consider the grid with $d$ rows of length $P\ge\max\{2d,d+2\}$ and $\ell=1$,
in which row $0$ has a copy head with isometry $J$ and scale $1$, and the
row $j$, $1\le j<d$, has a recursion head of length $d-j$ with polynomial
$cz$ ($c\in\C$) and head scale $\Gamma$; all gap scales equal $\gamma$, where
$0<\gamma\le\Gamma\le1$. Let $\beta$ be the row form with functional
$\Lambda_c$, and put
\[
 \bar\chi=\max\{1,\abs c\}^{d-1}\max_m\abs{\psi_m},\qquad
 \bar w=\max\{\kappa,(1+\abs c)/\Gamma,1/\gamma\}.
\]
Then:
\begin{enumerate}[label=\textup{(\roman*)}]
\item $\beta(Ja,Jb)=\beta_K(a,b)$ for all $a,b\in K$.
\item If $\phi_k$ is a coordinate outside the copy head and $h_{r,b}$ is a
 chain vector with $\bar c(k)+b<P$, then $\beta(\phi_k,h_{r,b})=0$.
\item The matrix of $\beta$ is $B=(\Psi\oplus0)+E$, where $\Psi$ is the
 matrix of $\beta_K$ in the basis $(x_k)$, placed on the copy head; the
 entries $E_{kl}$ vanish unless $k,l$ are not both in the copy head and
 $\bar c(k)+\bar c(l)\ge P$; $\abs{E_{kl}}\le\bar
 w\bar\chi/(\gamma\rho^{P-d+1})$; and each row and each column of $E$ has at
 most $2d^2$ nonzero entries. Consequently
 \[
  \norm\beta\le\norm{\beta_K}+\frac{2d^2\bar w\bar\chi}{\gamma\rho^{P-d+1}} .
 \]
\end{enumerate}
\end{lemma}

\begin{proof}
(i) $\widetilde{Ja}=\hat a$ has $z$-degree at most $d-1$, and $2d-2<P$, so
by Lemma~\ref{lem:carryfree} $\beta(Ja,Jb)=\Lambda_c(\hat a\hat b)=
\psi(\hat a\hat b)=\beta_K(a,b)$, by Lemma~\ref{lem:hankel}(c).

(ii) For a recursion coordinate,
$\tilde\phi_k\,X^rz^b=\Gamma^{-1}X^{j-1+r}z^{i+b}(X-cz)$ has $z$-degree
$\bar c(k)+b<P$, and $\Lambda_c$ vanishes on multiples of $X-cz$. For a gap
coordinate $\phi_{j,i}$, with $i+j\ge d$, $\Lambda_c(X^{j+r}z^{i+b})=
c^{j+r}\psi_{j+r+i+b}=0$.

(iii) If $k,l$ are both in the copy head, $B_{kl}=\beta_K(x_k,x_l)$ by (i).
If $k$ is not in the copy head and $\bar c(k)+\bar c(l)<P$, then
$B_{kl}=\sum_bw_{lb}\beta(\phi_k,h_b)=0$ by (ii); the same holds with $k,l$
interchanged, as $\beta$ is symmetric. Moreover $\abs{\chi_m}\le\bar\chi$
for all $m$, and the bounds for $\norm{w_k}_1$ after \eqref{eq:expansions}
apply. Non-gap coordinates have $\bar c\le d-1$. So if
$\bar c(k)+\bar c(l)\ge P$, either one of them is a gap coordinate in a
column $\ge P-d+1$ and the other is not, and then $\norm{w_k}_1\norm{w_l}_1
\le\max\{\kappa,(1+\abs c)/\Gamma\}/(\gamma\rho^{P-d+1})$; or both are gap
coordinates with columns summing to at least $P$, and then
$\norm{w_k}_1\norm{w_l}_1\le\gamma^{-2}\rho^{-P}\le\gamma^{-1}/(\gamma
\rho^{P-d+1})$. Lemma~\ref{lem:matrix}(c) gives the entry bound.

\emph{Count.} For chain vectors $h_{r,a},h_{r',b}$ with $a+b\ge P$,
$\beta(h_{r,a},h_{r',b})=\chi_{(r+r'+1)P+(a+b-P)}$ with
$0\le a+b-P<P$; this vanishes unless $r+r'+1+(a+b-P)\le d-1$, so only
$a+b\le P+d-2$ occurs. Hence a gap coordinate in column $a$ has nonzero
entries of $E$ only with coordinates having a chain vector in a column of
$[P-a,P-a+d-2]$: at most $d(d-1)$ gap coordinates and at most
$d+d(d-1)/2$ non-gap coordinates, $2d^2$ in all. A non-gap coordinate has
chain vectors in columns $\le d-1$ only, so its partners are gap
coordinates in columns $\ge P-d+1$: at most $d(d-1)$ of them. The norm
bound follows from Lemma~\ref{lem:matrix}(a) and (b), since
$\norm{\Psi}=\norm{\beta_K}$.
\end{proof}

The inequality $P\ge2d-1$, which follows from the hypothesis $P\ge2d$, is
needed in (i): for smaller $P$ the products
$\hat a\hat b$ can have degree $P$ or more, Lemma~\ref{lem:carryfree} does
not apply to them, and the identity fails in general. In the construction,
$P\ge2d$ holds by steps (S2) and (S3) of Section~\ref{subsec:construction}.

\subsection{Three groups}\label{subsec:gadgetform}
Let $\cG_\eps$ be as in Definition~\ref{def:gadget}, with $P\ge2d$. For
$\sigma\in\{-,+,0\}$ let $\mathcal N_\sigma$ be the single group of
Lemma~\ref{lem:onegroup} with $(c,\Gamma,\gamma)=(c_\sigma,u,u^2)$, built on the
coordinates of group $\sigma$ (that is, $\phi_{j,i}$ of $\mathcal N_\sigma$ is
$\phi_{r_\sigma+j,i}$, where $r_\sigma\in\{0,d,2d\}$ is the first row of
group $\sigma$) with copy isometry $J_\sigma$, and let $(\hat
h^\sigma_b)_{b<dP}$ be its chain basis. Let $\chi^\pm$ be the symbols of the
row forms of $\mathcal N_\pm$, that is,
$\chi^\pm_{rP+b}=(\pm\lambda)^r\psi_{r+b}$, and define
\begin{equation}\label{eq:omega}
 \chi_m=\begin{cases}\chi^-_m,&0\le m<dP,\\ 0,&dP\le m<2dP,\\
 s_+^2\,\chi^+_{m-2dP},&2dP\le m<3dP.\end{cases}
\end{equation}
The \emph{row form of $\cG_\eps$} is the Hankel form $\beta$ with symbol
$\chi$ on $(E,S,J_-e)$; it is balanced for $S$.

\begin{lemma}[block structure]\label{lem:gadgetblocks}
In the orthonormal coordinates of $\cG_\eps$, ordered by groups, the matrix
of $\beta$ is
\[
 B=\begin{pmatrix}B^-&s_+M_1&\eps M_2\\ s_+M_1^\top&B^+&0\\
 \eps M_2^\top&0&0\end{pmatrix},
\]
where $B^\pm$ is the matrix of the row form of $\mathcal N_\pm$, and $M_1$,
$M_2$ are matrices which do not depend on $\eps$:
$(M_1)_{kl}=\sum_{a+b\ge dP}\hat w^-_{ka}\hat w^+_{lb}\chi^+_{a+b-dP}$ and
$(M_2)_{kl}=\sum_{a+b<dP}\hat w^-_{ka}\hat w^0_{lb}\chi^+_{a+b}$, with
$(\hat w^\sigma_{kb})$ the expansion of the coordinate $k$ in the chain basis of
$\mathcal N_\sigma$. Here $s_+^2/s_0=\eps$.
\end{lemma}

\begin{proof}
Comparing \eqref{eq:gadget} with the recursion of $\mathcal N_\sigma$, whose
scales are $1,u,u^2$, induction along the rows gives
$h_{r_\sigma+j,i}=s_\sigma\hat h^\sigma_{j,i}$; in the linear numbering,
$h_{r_\sigma P+b}=s_\sigma\hat h^\sigma_b$ ($0\le b<dP$). The $dP$ chain vectors
$\hat h^\sigma_b$ form a basis of the span of the coordinates of group $\sigma$
(Section~\ref{subsec:grids}, applied to the grid $\mathcal N_\sigma$), so
$\phi_k=\sum_b\hat w^\sigma_{kb}\hat h^\sigma_b=s_\sigma^{-1}\sum_b\hat
w^\sigma_{kb} h_{r_\sigma P+b}$ for every coordinate $\phi_k$ of group
$\sigma$. Hence, for $k$ in group $\sigma$ and $l$ in group $\sigma'$,
\[
 B_{kl}=\frac1{s_\sigma s_{\sigma'}}\sum_{a,b<dP}\hat w^\sigma_{ka}
 \hat w^{\sigma'}_{lb}\,
 \chi_{(r_\sigma+r_{\sigma'})P+a+b}.
\]
We use that $\chi^\pm_m=0$ for $m\ge dP$. The block $(-,-)$ involves
$\chi_{a+b}=\chi^-_{a+b}$; the block $(+,+)$ involves
$s_+^{-2}\chi_{2dP+a+b}=\chi^+_{a+b}$; in the block $(-,+)$,
$s_+^{-1}\chi_{dP+a+b}$ vanishes for $a+b<dP$ and equals
$s_+\chi^+_{a+b-dP}$ otherwise; in the block $(-,0)$,
$s_0^{-1}\chi_{2dP+a+b}$ equals $s_0^{-1}s_+^2\chi^+_{a+b}=\eps\chi^+_{a+b}$
for $a+b<dP$ and vanishes otherwise; and the blocks $(+,0)$, $(0,0)$ involve
indices at least $3dP$.
\end{proof}

\begin{lemma}[exact compatibility]\label{lem:gadgetcompat}
For all $a,b\in K$,
\[
 \beta(J_\pm a,J_\pm b)=\beta_K(a,b),\quad\beta(J_-a,J_+b)=0,\quad
 \beta(Va,Vb)=\beta_K(a,b),
\]
\[
 \beta(J_-a,J_0b)=\eps\,\beta_K(a,b),\quad\beta(J_+a,J_0b)=
 \beta(J_0a,J_0b)=0 .
\]
\end{lemma}

\begin{proof}
$J_\sigma t^ie=s_\sigma^{-1}h_{r_\sigma P+i}$ for $i<d$, where $r_\sigma
P\in\{0,dP,2dP\}$, and $i+j\le2d-2<P$. Hence
$\beta(J_-t^ie,J_-t^je)=\chi_{i+j}=\psi_{i+j}$,
$\beta(J_+t^ie,J_+t^je)=s_+^{-2}\chi_{2dP+i+j}=\psi_{i+j}$,
$\beta(J_-t^ie,J_+t^je)=s_+^{-1}\chi_{dP+i+j}=0$,
$\beta(J_-t^ie,J_0t^je)=s_0^{-1}s_+^2\psi_{i+j}=\eps\psi_{i+j}$, and the
pairings $(J_+,J_0)$, $(J_0,J_0)$ involve indices at least $3dP$. The
identity for $V$ follows by bilinearity.
\end{proof}

\begin{proposition}\label{prop:gadgetform}
With $\bar\chi=\lambda^{d-1}\max_m\abs{\psi_m}$ and
$\bar w=\max\{\kappa,(1+\lambda)/u,u^{-2}\}$, the row form of $\cG_\eps$
satisfies
\[
 \norm\beta\le\norm{\beta_K}+\frac{2d^2\bar w\bar\chi}{u^2\rho^{P-d+1}}
 +\eps(u^3+1)\,dP\bar w^2\bar\chi .
\]
\end{proposition}

\begin{proof}
By Lemma~\ref{lem:onegroup}(iii) for $\mathcal N_\pm$ (where
$\max\{1,\abs{c_\pm}\}^{d-1}=\lambda^{d-1}$ and $\gamma=u^2\le\Gamma=u$),
$\norm{B^\pm}\le\norm{\beta_K}+2d^2\bar w\bar\chi/(u^2\rho^{P-d+1})$. The
expansion coefficients in all three groups satisfy
$\norm{\hat w^\sigma_k}_1\le\bar w$ (for $\sigma=0$ a recursion coordinate is
$u^{-1}\hat h^0_{j,i}$), and $\abs{\chi^+_m}\le\bar\chi$; so the entries of
$M_1$ and $M_2$ are at most $\bar w^2\bar\chi$ in modulus, and since these
are $dP\times dP$ matrices, Lemma~\ref{lem:matrix}(b) gives
$\norm{M_i}\le dP\bar w^2\bar\chi$. Finally
$\norm B\le\max\{\norm{B^-},\norm{B^+}\}+s_+\norm{M_1}+\eps\norm{M_2}$, since
the off-diagonal part of $B$ splits into two pieces of the form
$\bigl(\begin{smallmatrix}0&A\\A^\top&0\end{smallmatrix}\bigr)$, of norm
$\norm A$; and $s_+=\eps u^3$.
\end{proof}

The counts used in the Schur tests here and in Lemma~\ref{lem:onegroup}
(all $dP$ entries of a row of $M_i$; at most $2d^2$ entries per row) are
crude. They are good enough because the factor $dP$ is fixed before $\eps$
is chosen, and the factor $2d^2$ before the row length.

\begin{remark}[the price of the third copy]\label{rem:price}
The coupling $\beta(J_-a,J_0b)=\eps\,\beta_K(a,b)$ in
Lemma~\ref{lem:gadgetcompat} is not a feature of the row form; it is forced
by balance, in every grid with three groups. Consider a $3$-group grid in
the sense of Definition~\ref{def:multigroup}, with block $(E,S,J_1e)$, and
put
\[
 \pi(z)=s_2^{-1}z^{dP},\qquad\omega=\frac{s_2^2}{s_3} .
\]
Since $s_1=1$, Lemma~\ref{lem:multigroup}(d) (whose proof does not use
\eqref{eq:mg-u}) gives $J_2=\pi(S)J_1$ and $J_3=\omega\,\pi(S)J_2$. Moreover
$\pi(S)J_3=\omega\,\pi(S)^3J_1=0$, because $\dim E=3dP$ and therefore
$S^{3dP}=0$. Let $\beta$ be any bilinear form on $E$ which is balanced for
$S$. Then, for $a,b\in K$,
\[
 \beta(J_1a,J_3b)=\omega\,\beta(J_1a,\pi(S)J_2b)
 =\omega\,\beta(\pi(S)J_1a,J_2b)=\omega\,\beta(J_2a,J_2b),
\]
and in the same way
$\beta(J_3a,J_3b)=\omega\,\beta(\pi(S)J_2a,J_3b)
=\omega\,\beta(J_2a,\pi(S)J_3b)=0$.
Suppose now that $\beta$ restricts to the same form $\beta_K\ne0$ on $J_1K$
and on $J_2K$, that is, $\beta(J_\sigma a,J_\sigma b)=\beta_K(a,b)$ for
$\sigma=1,2$, and let $\Psi$ be the matrix of $\beta_K$ in an orthonormal
basis $(x_k)$ of $K$. The form $\beta$ is symmetric
(Lemma~\ref{lem:hankel}(a)), and so is $\beta_K$. So, in the orthonormal
basis of $J_1K\oplus J_3K$ which consists of the vectors $J_1x_k$ and
$J_3x_k$, the restriction of $\beta$ to this subspace has the matrix
\[
 \begin{pmatrix}\Psi&\omega\Psi\\ \omega\Psi&0\end{pmatrix}.
\]
This is the Kronecker product of the symmetric matrix
$\bigl(\begin{smallmatrix}1&\omega\\ \omega&0\end{smallmatrix}\bigr)$, whose
eigenvalues are $\frac12\bigl(1\pm\sqrt{1+4\omega^2}\bigr)$, and of $\Psi$;
so its norm is $\frac12\bigl(1+\sqrt{1+4\omega^2}\bigr)\norm\Psi$. By
Lemma~\ref{lem:matrix}(a),
\[
 \norm\beta\ge\tfrac12\bigl(1+\sqrt{1+4\omega^2}\bigr)\norm{\beta_K}
 >\norm{\beta_K} .
\]
Thus the norm of such a form necessarily increases at a separation step,
and the factor is close to $1$ only if $\omega$ is small. By
\eqref{eq:mg-scales}, $s_3\le u^3s_2$, so that $\omega\ge s_2/u^3$. For the
scale $s_2=u^3$ of~\cite{BCNR} this gives $\omega\ge1$, and the norm of the
form would increase by a factor of at least $\frac12(1+\sqrt5)$ at every
separation step. In $\cG_\eps$ the scales are $s_2=s_+=\eps u^3$ and
$s_3=s_0=\eps u^6$, so that $\omega=\eps$. This is the role of the
parameter $\eps$.
\end{remark}

\section{The conversion step}\label{sec:conversion}

In this section we prove that conversion steps exist, and that a balanced
bilinear form passes through a conversion step with an error as small as we
wish; this is Theorem~\ref{thm:conversion-form}. Throughout the section
$(K,t,e)$ is a block of dimension $d$ (Section~\ref{sec:forms}; recall that
$\norm e=1$), $\rho>1$, and inner products are linear in the first
variable.

Recall from Definition~\ref{def:convstep} that a conversion step for
$(K,t,e)$ with target $q$ and parameters $(\rho,\eta)$ consists of a block
$(E,S,v)$, an isometry $J\colon K\to E$, and an integer $c\ge1$, such that
for every polynomial $p$ of degree at most $d$:
\begin{itemize}[leftmargin=3.2em]
\item[(L1)]
 $\max\{\norm{p(S)J-Jp(t)},\norm{p(S)^*J-Jp(t)^*}\}\le\eta\one p$;
\item[(L2)]
 $\norm{p(S)}\le\max\{\norm{p(t)},\rho^d\one p\}+\eta\one p$ and
 $\norm{p(S)-Jp(t)J^*}\le(\rho^d+\eta)\one p$;
\item[(L3)]
 $\max\{\norm{f(S)^cJ-Jq(t)},\norm{(f(S)^c)^*J-Jq(t)^*}\}\le\eta$;
\item[(L4)]
 $\norm{f(S)^c}\le\max\{\norm{q(t)},\rho^{\deg q}\one q\}+\eta$.
\end{itemize}
These four conditions make sense for every operator $S$ on a Hilbert space
$E$, nilpotent or not, every isometry $J\colon K\to E$, and every integer
$c\ge1$. If they are satisfied for every polynomial $p$ of degree at most
$d$, we say that \emph{\textup{(L1)--(L4)} hold for $(S,J,c)$ with $\eta$}.

In~\cite[Propositions~4.1 and~4.2]{BCNR} the conversion step is given by a
grid, and the power which is converted is the row shift $S^c$. The row
shift is of no direct use for \textup{(L3)} and \textup{(L4)}, because
$f(S)^c$ is a combination of all the powers $S^0,\dots,S^c$. We use instead
that
$f(S_0)^c=q(S_0)$ holds exactly for a diagonalizable operator $S_0$ whose
eigenvalues $\zeta$ all satisfy $f(\zeta)^c=q(\zeta)$ (see
Section~\ref{subsec:informal}).

The construction has three parts.
Sections~\ref{subsec:cv-model}--\ref{subsec:cv-nodes} provide a \emph{model}:
an operator $S_0$ on a finite-dimensional space $E_0$ with
$f(S_0)^c=q(S_0)$, an isometry of $K$ into $E_0$ for which
\textup{(L1)--(L4)} hold, and a form balanced for $S_0$ which almost extends
a given balanced form on $K$. The space $E_0$ is spanned by eigenvectors of
the adjoint of an operator on $K\oplus\ell^2$ which couples $t$ with a
weighted shift, and the eigenvalues of $S_0$ are solutions
of the equation $f(\zeta)^c=q(\zeta)$ close to $1$; so $S_0$ is
diagonalizable, not nilpotent. In Section~\ref{subsec:cv-nilpotent} the model
is replaced by a nilpotent operator: for each eigenvalue $\zeta$ of $S_0$ we
add a nilpotent operator $N_\zeta$ which has an approximate eigenvector with
eigenvalue $\zeta$, and a similarity turns the orthogonal sum of these
operators into a nilpotent operator close to an extension of $S_0$. In
Section~\ref{subsec:cv-proof} the new block is cut out as a cyclic subspace.

\subsection*{Notation for this section}
Since $e,te,\dots,t^{d-1}e$ is a basis of $K$ and $t^d=0$, the kernel of $t$
is spanned by $t^{d-1}e$. We fix a unit vector $e_*$ with $\ker t=\C e_*$. Then
$\ip{t^{*(d-1)}e_*}e=\ip{e_*}{t^{d-1}e}\ne\nobreak0$, so
$t^{*(d-1)}e_*\ne0$, while
$t^{*d}=0$; hence
\begin{equation}\label{eq:cv-dualbasis}
 e_*,\ t^*e_*,\ \dots,\ t^{*(d-1)}e_*\quad\text{is a basis of }K
\end{equation}
(apply $t^{*(d-1-i)}$ to a linear relation whose first nonzero coefficient
has index $i$). Besides $\kappa=\sum_{j<d}\norm{\xi_j}$
(Section~\ref{sec:forms}) we use, for a polynomial $q$, the numbers
\begin{equation}\label{eq:cv-constants}
 M=\max\{\norm t,\rho\},\qquad B_t=\max_{0\le j<d}\norm{t^j},\qquad
 C_q=\max\{\norm{q(t)},\rho^{\deg q}\one q\} .
\end{equation}
Note that $\kappa\ge\norm{\xi_0}\ge1$, because $\xi_0(e)=1$ and $\norm e=1$;
that $B_t\ge1$; and that $\norm{p(t)}\le B_t\one p$ for every polynomial $p$,
because $t^d=0$.

\emph{Sequences and power series.} We write
$\N_0=\{0,1,2,\dots\}$ and $\ell^2=\ell^2(\N_0)$ for the
space of square-summable sequences $F=([F]_j)_{j\ge0}$, with the norm
$\norm F=(\sum_j\abs{[F]_j}^2)^{1/2}$, and $U$ for the unilateral shift on
$\ell^2$: $[UF]_0=0$ and $[UF]_j=[F]_{j-1}$ for $j\ge1$. With
$F\in\ell^2$ we associate the power series $F(z)=\sum_j[F]_jz^j$, which
converges absolutely for $\abs z<1$; thus $UF=zF$, and the sequence
$\mathbf 1=(1,0,0,\dots)$ is the constant function $1$. We also write
$[F]_j$ for the $j$th Taylor coefficient at $0$ of a function $F$ analytic
in a neighborhood of $0$. For $F,G\in\ell^2$ let $FG$ be the product of the
two power series. It need not belong to $\ell^2$, but by the
Cauchy--Schwarz inequality
\begin{equation}\label{eq:cv-coeff}
 [FG]_j=\sum_{i\le j}[F]_i[G]_{j-i},\qquad\text{so}\qquad
 \abs{[FG]_j}\le\norm F\norm G\qquad(F,G\in\ell^2,\ j\ge0).
\end{equation}

\emph{Blaschke factors of an operator.} For $a$ in the open unit disc $\D$
and an operator $V$ on
a Hilbert space with $\norm V\le1$ put
\[
 \Theta_a(V)=(V-a)(I-\bar aV)^{-1} .
\]
For every vector $x$,
\begin{equation}\label{eq:cv-blaschke}
 \norm{(V-a)x}^2-\norm{(I-\bar aV)x}^2
 =(1-\abs a^2)\bigl(\norm{Vx}^2-\norm x^2\bigr),
\end{equation}
as one sees by expanding the two squares. Hence $\Theta_a(V)$ is a
contraction, and it is an isometry if $V$ is an isometry. Now let
$z_1,\dots,z_L\in\D$ be distinct, and let
\[
 \Theta(z)=\prod_{k=1}^L\frac{z-z_k}{1-\bar z_kz},\qquad
 \Theta(V)=\prod_{k=1}^L\Theta_{z_k}(V)
\]
(the factors commute). The function $\Theta$ is analytic in a neighborhood
of the closed unit disc, so $\sum_n\abs{[\Theta]_n}<\infty$, and
$\Theta(V)=\sum_n[\Theta]_nV^n$: for one factor this is the Neumann series
$(I-\bar aV)^{-1}=\sum_n\bar a^nV^n$, and absolutely convergent power series
in $V$ are multiplied term by term. In particular $\Theta(U)F=\Theta F$ for
$F\in\ell^2$, the product of the power series; the same holds for each
factor $\Theta_{z_k}$. We claim that
\begin{equation}\label{eq:cv-division}
 \begin{gathered}
 \norm{\Theta F}=\norm F\quad\text{for }F\in\ell^2,\quad\text{and every }
 F\in\ell^2\text{ with }F(z_1)=\dots=F(z_L)=0\\
 \text{is of the form }F=\Theta G\text{ with }G\in\ell^2\text{ and }
 \norm G=\norm F .
 \end{gathered}
\end{equation}
The first assertion holds because $U$ is an isometry. For the second let
first $L=1$ and $a=z_1$, and put
$G=(I-\bar aU)U^*(I-aU^*)^{-1}F$. We have
$(U-a)U^*=(I-aU^*)-\ip{\,\cdot\,}{\mathbf 1}\mathbf 1$ and
$\ip{(I-aU^*)^{-1}F}{\mathbf 1}=\sum_ja^j[F]_j=F(a)=0$. Therefore
$\Theta_a(U)G=(U-a)U^*(I-aU^*)^{-1}F=F$, and
$\norm G=\norm{\Theta_a(U)G}=\norm F$. In general write
$F=\Theta_{z_1}G_1$ in this way. Then $F(z)=\Theta_{z_1}(z)\,G_1(z)$ for
$\abs z<1$, so $G_1$ vanishes at $z_2,\dots,z_L$, and induction on $L$
gives \eqref{eq:cv-division}.

\emph{A pairing.} For $F,G\in\ell^2$ and an integer $i\ge0$ put
\begin{equation}\label{eq:cv-pairing}
 \ip{FG}{z^i\Theta}=\sum_{m\ge i}[FG]_m\,\overline{[\Theta]_{m-i}} .
\end{equation}
The series converges absolutely, by \eqref{eq:cv-coeff} and
$\sum_n\abs{[\Theta]_n}<\infty$; if $FG\in\ell^2$, it is the inner product
of $FG$ and $z^i\Theta$ in $\ell^2$. For all $F,G\in\ell^2$ and $i\ge0$,
\begin{equation}\label{eq:cv-pairingbound}
 \abs{\ip{FG}{z^i\Theta}}\le\norm F\norm G\qquad\text{and}\qquad
 \ip{(\Theta F)G}{z^i\Theta}=[FG]_i .
\end{equation}
To see this, let $W$ be the bilateral shift on $\ell^2(\mathbb Z)$,
$(Wx)_m=x_{m-1}$. It is an isometry, so $\Theta(W)$ is an isometry by
\eqref{eq:cv-blaschke}; it commutes with $W$, and
$\Theta(W)=\sum_n[\Theta]_nW^n$. Given $F,G\in\ell^2$, define
$x,y\in\ell^2(\mathbb Z)$ by $x_m=[F]_m$ for $m\ge0$ and $x_m=0$ for $m<0$,
and by $y_m=\overline{[G]_{-m}}$ for $m\le0$ and $y_m=0$ for $m>0$. Then
$\norm x=\norm F$, $\norm y=\norm G$, and
$\ip x{W^ky}=\sum_{0\le m\le k}[F]_m[G]_{k-m}=[FG]_k$ for $k\ge0$. Therefore
\[
 \ip x{W^i\Theta(W)y}=\sum_{n\ge0}\overline{[\Theta]_n}\,\ip x{W^{n+i}y}
 =\ip{FG}{z^i\Theta},
\]
which gives the inequality. Since $W$ acts as $U$ on the sequences which
vanish at the negative integers, the vector which belongs to $\Theta F$ as
$x$ belongs to $F$ is $\Theta(W)x$. An isometry preserves inner products, so
$\ip{(\Theta F)G}{z^i\Theta}=\ip{\Theta(W)x}{\Theta(W)W^iy}=\ip x{W^iy}
=[FG]_i$.

\subsection{The model}\label{subsec:cv-model}

Let $0<w\le\rho$. On $\cW=K\oplus\ell^2$, where we write the elements
of $\ell^2$ as sequences $x=(x_j)_{j\ge0}$, we define the operator
$\cS$ by
\[
 \cS(a\oplus x)=ta\oplus\bigl(w\ip a{e_*},\ \rho x_0,\ \rho x_1,\ \dots\bigr)
 \qquad(a\in K,\ x\in\ell^2).
\]
Thus $\cS(0\oplus x)=0\oplus\rho Ux$, and
\begin{equation}\label{eq:cv-Sstar}
 \norm\cS\le M,\qquad
 \cS^*(a\oplus x)=(t^*a+wx_0e_*)\oplus\rho U^*x .
\end{equation}
Indeed, $\norm{\cS(a\oplus x)}^2=\norm{ta}^2+w^2\abs{\ip
a{e_*}}^2+\rho^2\norm x^2$, and $\norm{ta}^2\le\norm t^2(\norm a^2-\abs{\ip
a{e_*}}^2)$ because $te_*=0$; since $w\le\rho\le M$, the sum is at most
$M^2\norm{a\oplus x}^2$. The formula for $\cS^*$ follows from
$\ip{\cS(a\oplus x)}{a'\oplus x'}=\ip a{t^*a'} +\ip a{wx'_0e_*}+\rho\ip
x{U^*x'}$. For $0<\abs\zeta<\rho$ put
\begin{equation}\label{eq:cv-h}
 h_\zeta=w\sum_{i<d}\bar\zeta^{\,-i-1}t^{*i}e_*\ \oplus\
 \bigl((\bar\zeta/\rho)^j\bigr)_{j\ge0}\in\cW;\qquad\text{then}\qquad
 \cS^*h_\zeta=\bar\zeta\,h_\zeta ,
\end{equation}
by \eqref{eq:cv-Sstar} and $t^{*d}=0$.

Now fix distinct complex numbers $\zeta_1,\dots,\zeta_L$, the \emph{nodes},
with $0<\abs{\zeta_k}\le\rho_1$ for all $k$, where $\rho_1<\rho$, and put
\[
 E_0=\spn\{h_{\zeta_1},\dots,h_{\zeta_L}\},\qquad S_0=P_{E_0}\cS|_{E_0},
\]
where $P_{E_0}$ denotes the orthogonal projection of $\cW$ onto $E_0$; we
write the orthogonal projection onto any other closed subspace in the same
way. We call
$(E_0,S_0)$ the \emph{model} with nodes $\zeta_1,\dots,\zeta_L$ and weight
$w$. Let $z_k=\zeta_k/\rho$. These are distinct points of $\D$, and from
now on
\[
 \Theta(z)=\prod_{k=1}^L\frac{z-z_k}{1-\bar z_kz}
\]
is the function of the notation paragraph for these points. Let
\begin{equation}\label{eq:cv-vartheta}
 \vartheta=\sum_{i<d}\abs{[\Theta]_i};\qquad\text{then}\qquad
 0<\vartheta\le d\,2^d\Bigl(\frac{\rho+2\rho_1}{2\rho+\rho_1}\Bigr)^{L}.
\end{equation}
Indeed, $[\Theta]_0=\Theta(0)\ne0$. For $\abs z=\frac12$ each factor of
$\Theta$ satisfies $\abs{(z-z_k)/(1-\bar z_kz)}\le(\frac12+\abs{z_k})/
(1+\frac12\abs{z_k})$, because $1-\abs{(z-z_k)/(1-\bar z_kz)}^2
=(1-\abs z^2)(1-\abs{z_k}^2)/\abs{1-\bar z_kz}^2$ and
$\abs{1-\bar z_kz}\le1+\abs{z_k}\abs z$; the bound increases with
$\abs{z_k}$, and $\abs{z_k}\le\rho_1/\rho$. So $\abs\Theta\le
((\rho+2\rho_1)/(2\rho+\rho_1))^L$ on the circle $\abs z=\frac12$, and
Cauchy's estimates $\abs{[\Theta]_i}\le2^i\max_{\abs z=1/2}\abs\Theta$ give
\eqref{eq:cv-vartheta}.

Let $\jmath\colon K\to\cW$ be the inclusion, $\jmath a=a\oplus0$, and let
\[
 A_0=P_{E_0}\jmath\colon K\to E_0 .
\]
With each vector $u=a\oplus x$ of $\cW$ we associate the function
\begin{equation}\label{eq:cv-Phi}
 \Phi_u(z)=\Upsilon a(z)+w^{-1}\rho^dz^d\sum_{j\ge0}x_jz^j,\qquad\text{where}
 \qquad\Upsilon a(z)=\sum_{i<d}\ip{t^ia}{e_*}(\rho z)^{d-1-i} .
\end{equation}
The definition is suggested by the powers of $\cS$: since $t^d=0$, the formula
\eqref{eq:cv-Spowers} below and $\cS(0\oplus x)=0\oplus\rho Ux$ give
$\cS^du=0\oplus w\Phi_u$ for every $u\in\cW$.
The map $\Upsilon$ is linear from $K$ into the space of polynomials of degree
less than $d$. It is injective, because $\Upsilon a=0$ means that $a$ is
orthogonal to the basis \eqref{eq:cv-dualbasis}; so it is a bijection. We
give the space of polynomials of degree less than $d$ the norm of $\ell^2$
(a polynomial is identified with the sequence of its coefficients),
write $\norm\Upsilon$ and $\norm{\Upsilon^{-1}}$ for the corresponding
operator norms, and put
\begin{equation}\label{eq:cv-Delta}
 C_\Upsilon=2\sqrt d\,\norm{\Upsilon^{-1}}\rho\max\{\rho^{d-1},\norm\Upsilon\},
 \qquad\Delta=\frac{C_\Upsilon\,\vartheta}w,\qquad
 \varsigma_p=\sum_{j\ge1}\abs{p_j}\sqrt j\,M^{j-1}
\end{equation}
for a polynomial $p=\sum_jp_jz^j$. The number $C_\Upsilon$ depends only on
$(K,t)$ and $\rho$.

\begin{lemma}\label{lem:cv-Phi}
The functions $\Phi_u$ have the following properties.
\begin{enumerate}[label=\textup{(\alph*)}]
\item The map $u\mapsto\Phi_u$ is a linear bijection of $\cW$ onto $\ell^2$,
 and for $u=a\oplus x$
 \[
 \norm{\Phi_u}^2=\norm{\Upsilon a}^2+w^{-2}\rho^{2d}\norm x^2
 \le\max\{\norm\Upsilon^2,\rho^{2d}/w^2\}\norm u^2 .
 \]
\item $\Phi_{\cS u}(z)=\rho z\,\Phi_u(z)$ for every $u\in\cW$.
\item $\ip u{h_\zeta}=w\,\zeta^{-d}\,\Phi_u(\zeta/\rho)$ for $u\in\cW$ and
 $0<\abs\zeta<\rho$.
\item $E_0^\perp=\{u\in\cW:\Phi_u=\Theta G\text{ for some }G\in\ell^2\}$, and
 $E_0^\perp$ is invariant under $\cS$.
\end{enumerate}
\end{lemma}

\begin{proof}
(a) The map $a\oplus x\mapsto\Phi_{a\oplus x}$ is linear. Every $F\in\ell^2$
is in a unique way the sum of a polynomial of degree less than $d$ and of a
sequence $z^dG$ with $G\in\ell^2$; the two summands are orthogonal, and
$\norm{z^dG}=\norm G$. Since $\Upsilon$ is a bijection of $K$ onto the
polynomials of degree less than $d$, this proves (a).

(b) Let $u=a\oplus x$. Since $t^d=0$,
\begin{equation}\label{eq:cv-Upsilont}
 \Upsilon(ta)(z)=\sum_{i=1}^{d-1}\ip{t^ia}{e_*}(\rho z)^{d-i}
 =\rho z\,\Upsilon a(z)-\ip a{e_*}\rho^dz^d .
\end{equation}
The second component $y$ of $\cS u$ satisfies
$\sum_jy_jz^j=w\ip a{e_*}+\rho z\sum_jx_jz^j$. Hence
\[
 \Phi_{\cS u}(z)=\rho z\,\Upsilon a(z)-\ip a{e_*}\rho^dz^d
 +w^{-1}\rho^dz^d\Bigl(w\ip a{e_*}+\rho z\sum_{j\ge0}x_jz^j\Bigr)
 =\rho z\,\Phi_u(z).
\]

(c) By \eqref{eq:cv-h}, for $u=a\oplus x$,
\[
 \ip u{h_\zeta}=w\sum_{i<d}\zeta^{-i-1}\ip{t^ia}{e_*}
 +\sum_{j\ge0}x_j(\zeta/\rho)^j
 =w\,\zeta^{-d}\Bigl[\Upsilon a(\zeta/\rho)
 +w^{-1}\zeta^d\sum_{j\ge0}x_j(\zeta/\rho)^j\Bigr],
\]
and the bracket is $\Phi_u(\zeta/\rho)$.

(d) By (c), $u\in E_0^\perp$ if and only if $\Phi_u(z_k)=0$ for
$k=1,\dots,L$. By \eqref{eq:cv-division} this holds if and only if
$\Phi_u=\Theta G$ for some $G\in\ell^2$; note that
$(\Theta G)(z_k)=\Theta(z_k)G(z_k)=0$. By \eqref{eq:cv-h}, $E_0$ is invariant
under $\cS^*$; so $E_0^\perp$ is invariant under $\cS$.
\end{proof}

In the language of Hardy spaces~\cite{Duren1970}, Lemma~\ref{lem:cv-Phi}
shows that $S_0$ is similar to $\rho$ times the compression of the shift to
$H^2\ominus\Theta H^2$, where $\Theta$ is the finite Blaschke product with
zeros $\zeta_k/\rho$. We do not use this description; we argue with
sequences and their power series instead, which requires no boundary values.

\begin{proposition}\label{prop:cv-model}
The model $(E_0,S_0)$ has the following properties.
\begin{enumerate}[label=\textup{(\alph*)}]
\item $\dim E_0=L$; the operator $S_0$ is diagonalizable with the $L$
 distinct eigenvalues $\zeta_1,\dots,\zeta_L$; $\norm{S_0}\le M$; and
 $p(S_0)=P_{E_0}p(\cS)|_{E_0}$ for every polynomial $p$.
\item $\norm{P_{E_0^\perp}\jmath a}\le\Delta\norm a$ for every $a\in K$.
\item For every polynomial $p$,
 \[
 \norm{p(S_0)A_0-A_0p(t)}\le w\,\varsigma_p\qquad\text{and}\qquad
 \norm{p(S_0)^*A_0-A_0p(t)^*}\le2\Delta\one pM^{\deg p}.
 \]
\item For every polynomial $p$,
 $\norm{p(S_0)}\le\norm{p(\cS)}\le\max\{\norm{p(t)},\rho^{\deg p}\one p\}
 +w\,\varsigma_p$. Moreover, if $J\colon K\to E_0$ is an isometry with
 $\norm{J-\jmath}\le2\Delta$, then
 \[
 \norm{p(S_0)u}\le\bigl(\rho^{\deg p}\one p+2\Delta\norm{p(\cS)}\bigr)\norm u
 \qquad\text{for all }u\in E_0\ominus JK .
 \]
\end{enumerate}
\end{proposition}

\begin{proof}
(a) By \eqref{eq:cv-h} the vectors $h_{\zeta_k}$ are eigenvectors of $\cS^*$
for the distinct eigenvalues $\bar\zeta_k$. So they are linearly
independent, $\dim E_0=L$, the space $E_0$ is invariant under $\cS^*$, and
$S_0^*=P_{E_0}\cS^*|_{E_0}=\cS^*|_{E_0}$ is diagonalizable with eigenvalues
$\bar\zeta_k$. Hence $S_0$ is diagonalizable with eigenvalues $\zeta_k$. For
a polynomial $p=\sum_jp_jz^j$ we get $p(S_0)^*=\sum_j\bar p_j
(\cS^*|_{E_0})^j=p(\cS)^*|_{E_0}$, which means that
$p(S_0)=P_{E_0}p(\cS)|_{E_0}$. In particular $\norm{S_0}\le\norm\cS\le M$.

(b) We may assume that $\Delta\le1$, because
$\norm{P_{E_0^\perp}\jmath a}\le\norm a$. Let $u=a'\oplus x'\in E_0^\perp$.
By Lemma~\ref{lem:cv-Phi}(d) and \eqref{eq:cv-division}, $\Phi_u=\Theta G$ with
$G\in\ell^2$ and
$\norm G=\norm{\Phi_u}$. By \eqref{eq:cv-Phi} the coefficients of $\Phi_u$
with index $j<d$ are those of $\Upsilon a'$, and
$[\Theta G]_j=\sum_{i\le j}[\Theta]_{j-i}[G]_i$ has modulus at most
$\vartheta\norm G$. Hence
$\norm{\Upsilon a'}\le\sqrt d\,\vartheta\,\norm{\Phi_u}$, and
Lemma~\ref{lem:cv-Phi}(a) gives
\[
 \norm{a'}\le\norm{\Upsilon^{-1}}\sqrt d\,\vartheta
 \bigl(\norm\Upsilon\norm{a'}+w^{-1}\rho^d\norm{x'}\bigr).
\]
Since $w\le\rho$ and $\Delta\le1$, we have
$\norm{\Upsilon^{-1}}\norm\Upsilon\sqrt d\,\vartheta\le\Delta/2\le\frac12$.
Therefore $\norm{a'}\le2\norm{\Upsilon^{-1}}\sqrt d\,\vartheta\,w^{-1}\rho^d
\norm{x'}\le\Delta\norm u$. Now let $a\in K$. Then $\norm{P_{E_0^\perp}\jmath
a}$ is the supremum of $\abs{\ip{\jmath a}u}$ over the unit vectors
$u=a'\oplus x'$ of $E_0^\perp$, and $\abs{\ip{\jmath a}u}=\abs{\ip a{a'}}
\le\Delta\norm a$.

(c) Since $E_0^\perp$ is invariant under $\cS$
(Lemma~\ref{lem:cv-Phi}(d)), part~(a) gives
$p(S_0)A_0=P_{E_0}p(\cS)P_{E_0}\jmath=P_{E_0}p(\cS)\jmath$, so that
$p(S_0)A_0-A_0p(t)=P_{E_0}\bigl(p(\cS)\jmath-\jmath\,p(t)\bigr)$. By
induction on $j\ge0$,
\begin{equation}\label{eq:cv-Spowers}
 \cS^j\jmath a=t^ja\oplus w\bigl(\ip{t^{j-1}a}{e_*},\ \rho\ip{t^{j-2}a}{e_*},\
 \dots,\ \rho^{j-1}\ip a{e_*},\ 0,\ 0,\ \dots\bigr),
\end{equation}
and the second component has norm at most $w\sqrt j\,M^{j-1}\norm a$. Hence
$\norm{p(\cS)\jmath-\jmath\,p(t)}\le w\,\varsigma_p$, which gives the first
estimate. For the second one, \eqref{eq:cv-Sstar} shows that
$\cS^*\jmath=\jmath\,t^*$, so $\cS^{*j}\jmath=\jmath\,t^{*j}$. As $E_0$ is
invariant under $\cS^*$ and $P_{E_0}=I-P_{E_0^\perp}$,
\[
 S_0^{*j}A_0a-A_0t^{*j}a=\cS^{*j}P_{E_0}\jmath a-P_{E_0}\jmath\,t^{*j}a
 =P_{E_0^\perp}\jmath\,t^{*j}a-\cS^{*j}P_{E_0^\perp}\jmath a ,
\]
which by (b) has norm at most $\Delta(\norm t^j+M^j)\norm a\le2\Delta M^j
\norm a$. Since $p(S_0)^*=\sum_j\bar p_jS_0^{*j}$ and $M>1$, the second
estimate follows.

(d) By (a), $\norm{p(S_0)}\le\norm{p(\cS)}$. By \eqref{eq:cv-Spowers} and
$\cS(0\oplus x)=0\oplus\rho Ux$,
\[
 p(\cS)(a\oplus x)=\bigl(p(t)a\oplus p(\rho U)x\bigr)+(0\oplus y_a),
 \qquad\norm{y_a}\le w\,\varsigma_p\norm a ,
\]
and $\norm{p(\rho U)}\le\sum_j\abs{p_j}\rho^j\le\rho^{\deg p}\one p$. This
gives the bound for $\norm{p(\cS)}$. Now let $J$ be as in the statement and
$u=a'\oplus x'\in E_0\ominus JK$. For $a\in K$ we have $\ip u{Ja}=0$, hence
$\ip{a'}a=\ip u{\jmath a}=\ip u{(\jmath-J)a}$, and therefore
$\norm{a'}\le2\Delta\norm u$. Since $p(S_0)u=P_{E_0}p(\cS)u$ and
$p(\cS)u=p(\cS)\jmath a'+0\oplus p(\rho U)x'$, we obtain
$\norm{p(S_0)u}\le\norm{p(\cS)}\,2\Delta\norm u+\rho^{\deg p}\one p\norm u$.
\end{proof}

\subsection{A form on the model}\label{subsec:cv-form}

Let $\beta_K$ be a bilinear form on $K$ which is balanced for $t$
(Definition~\ref{def:balanced}). The
symbol of $\beta_K$ in the sense of Section~\ref{sec:forms} refers to the
basis $(t^je)$ and will not be used in this section; the numbers $\psi'_j$ of
the next theorem play its role for the model.

\begin{theorem}\label{thm:cv-modelform}
For the model $(E_0,S_0)$ and the form $\beta_K$ the following hold.
\begin{enumerate}[label=\textup{(\alph*)}]
\item There are unique numbers $\psi'_0,\dots,\psi'_{d-1}$ such that
 \[
 \beta_K(a,b)=\sum_{j<d}\psi'_j\,\bigl[\Upsilon a\cdot\Upsilon b\bigr]_j
 \qquad(a,b\in K),
 \]
 and $\norm{\psi'}_\infty:=\max_{j<d}\abs{\psi'_j}\le
 \norm{\Upsilon^{-1}}^2\norm{\beta_K}$.
\item For $F,G\in\ell^2$ let
 \[
 \cL(F,G)=\sum_{j<d}\psi'_j\Bigl([FG]_j-\sum_{i\le j}[\Theta]_{j-i}\,
 \ip{FG}{z^i\Theta}\Bigr),
 \]
 with the numbers $\ip{FG}{z^i\Theta}$ of \eqref{eq:cv-pairing}. Then $\cL$
 is a bounded symmetric bilinear form on $\ell^2$, and
 $\cL(zF,G)=\cL(F,zG)$ and $\cL(\Theta F,G)=0$ for all $F,G\in\ell^2$. The
 bilinear form
 \[
 \beta_\cW(u,u')=\cL(\Phi_u,\Phi_{u'})\qquad(u,u'\in\cW)
 \]
 is bounded and balanced for $\cS$, and $\beta_\cW(u,u')=0$ whenever
 $u\in E_0^\perp$ or $u'\in E_0^\perp$. Consequently the restriction
 $\hat\beta$ of $\beta_\cW$ to $E_0\times E_0$ is balanced for $S_0$, and
 $\norm{\hat\beta}=\norm{\beta_\cW}$.
\item For $u=a\oplus x$ and $u'=a'\oplus x'$ in $\cW$,
 \[
 \abs{\beta_\cW(u,u')-\beta_K(a,a')}\le d\,\norm{\psi'}_\infty\,\vartheta\,
 \norm{\Phi_u}\norm{\Phi_{u'}} .
 \]
 Hence
 \[
 \norm{\hat\beta}\le\norm{\beta_K}+d\,\norm{\psi'}_\infty\,\vartheta
 \max\{\norm\Upsilon^2,\rho^{2d}/w^2\}
 \]
 and, for all $a,b\in K$,
 \[
 \abs{\hat\beta(A_0a,A_0b)-\beta_K(a,b)}\le d\,\norm{\psi'}_\infty
 \norm\Upsilon^2\,\vartheta\,\norm a\norm b .
 \]
\item If $\Delta\le\frac12$, then $\hat J=A_0(A_0^*A_0)^{-1/2}$ is an
 isometry of $K$ into $E_0$ with $\norm{\hat J-A_0}\le\Delta^2$ and
 $\norm{\hat J-\jmath}\le2\Delta$, and for all $a,b\in K$
 \[
 \abs{\hat\beta(\hat Ja,\hat Jb)-\beta_K(a,b)}\le\bigl(d\,\norm{\psi'}_\infty
 \norm\Upsilon^2\,\vartheta+2\Delta^2\norm{\hat\beta}\bigr)\norm a\norm b .
 \]
\end{enumerate}
\end{theorem}

\begin{proof}
(a) Let $\mathcal P_d$ be the algebra $\C[z]/(z^d)$; its elements are
represented by the polynomials of degree less than $d$, and the numbers
$[F]_j$, $j<d$, are the coordinates of an element $F$. By
\eqref{eq:cv-Upsilont}, $\Upsilon(ta)=\rho z\,\Upsilon a$ in $\mathcal P_d$.
So the bilinear form $\tilde\beta$ on $\mathcal P_d$ defined by
$\tilde\beta(\Upsilon a,\Upsilon b)=\beta_K(a,b)$ satisfies
$\tilde\beta(zF,G)=\rho^{-1}\beta_K(ta,b)=\rho^{-1}\beta_K(a,tb)
=\tilde\beta(F,zG)$ for $F=\Upsilon a$ and $G=\Upsilon b$. Hence
$\tilde\beta(z^i,z^j)=\tilde\beta(1,z^{i+j})$ for all $i,j\ge0$, and by
bilinearity $\tilde\beta(F,G)=\tilde\beta(1,FG)$ for all
$F,G\in\mathcal P_d$. With $\psi'_j=\tilde\beta(1,z^j)$ this is the
asserted formula, because the coefficients of index less than $d$ of the
polynomial $\Upsilon a\cdot\Upsilon b$ are the coordinates of the product in
$\mathcal P_d$. Conversely, if the formula holds, then
$\psi'_j=\beta_K(a_0,b_j)$, where $\Upsilon a_0=1$ and $\Upsilon b_j=z^j$;
this shows uniqueness, and $\abs{\psi'_j}\le\norm{\beta_K}\norm{a_0}
\norm{b_j}\le\norm{\beta_K}\norm{\Upsilon^{-1}}^2$.

(b) By \eqref{eq:cv-coeff} and \eqref{eq:cv-pairingbound},
\[
 \abs{\cL(F,G)}\le\sum_{j<d}\abs{\psi'_j}\Bigl(1+\sum_{i\le j}
 \abs{[\Theta]_{j-i}}\Bigr)\norm F\norm G\le d\,\norm{\psi'}_\infty
 (1+\vartheta)\norm F\norm G ,
\]
so $\cL$ is a bounded bilinear form on $\ell^2$. It is symmetric because
$FG=GF$, and $\cL(zF,G)=\cL(F,zG)$ because $(zF)G=F(zG)$. Next,
$(\Theta F)G$ is the product of the power series $\Theta$ and $FG$, so
$[(\Theta F)G]_j=\sum_{i\le j}[\Theta]_{j-i}[FG]_i$, and
$\ip{(\Theta F)G}{z^i\Theta}=[FG]_i$ by \eqref{eq:cv-pairingbound}; hence
$\cL(\Theta F,G)=0$. By Lemma~\ref{lem:cv-Phi}(a), $\beta_\cW$ is a bounded
bilinear form on $\cW$. By Lemma~\ref{lem:cv-Phi}(b),
\[
 \beta_\cW(\cS u,u')=\rho\,\cL\bigl(z\Phi_u,\Phi_{u'}\bigr)
 =\rho\,\cL\bigl(\Phi_u,z\Phi_{u'}\bigr)=\beta_\cW(u,\cS u').
\]
If $u\in E_0^\perp$, then $\Phi_u=\Theta G$ with $G\in\ell^2$
(Lemma~\ref{lem:cv-Phi}(d)), so
$\beta_\cW(u,u')=\cL(\Theta G,\Phi_{u'})=0$; the form $\beta_\cW$ is
symmetric, so the same holds if $u'\in E_0^\perp$. It follows that
$\beta_\cW(u,u')=\hat\beta(P_{E_0}u,P_{E_0}u')$, and therefore
$\norm{\beta_\cW}=\norm{\hat\beta}$. Finally, for $u,u'\in E_0$ the vectors
$\cS u-S_0u$ and $\cS u'-S_0u'$ lie in $E_0^\perp$, so
\[
 \hat\beta(S_0u,u')=\beta_\cW(\cS u,u')=\beta_\cW(u,\cS u')=\hat\beta(u,S_0u').
\]

(c) For $j<d$ the coefficient $[\Phi_u\Phi_{u'}]_j$ involves only the
coefficients of index less than $d$ of $\Phi_u$ and $\Phi_{u'}$, which are
those of $\Upsilon a$ and $\Upsilon a'$. So by (a) the terms
$\psi'_j[\Phi_u\Phi_{u'}]_j$ of $\cL(\Phi_u,\Phi_{u'})$ add up to
$\beta_K(a,a')$. By \eqref{eq:cv-pairingbound} the remaining terms are at
most
\[
 \norm{\psi'}_\infty\sum_{j<d}\sum_{i\le j}\abs{[\Theta]_{j-i}}\,
 \norm{\Phi_u}\norm{\Phi_{u'}}\le d\,\norm{\psi'}_\infty\,\vartheta\,
 \norm{\Phi_u}\norm{\Phi_{u'}}
\]
in modulus. This is the first inequality. With Lemma~\ref{lem:cv-Phi}(a)
and $\abs{\beta_K(a,a')}\le\norm{\beta_K}\norm u\norm{u'}$ it gives the bound
for $\norm{\beta_\cW}=\norm{\hat\beta}$. For $a,b\in K$ the vectors
$\jmath a-A_0a$ and $\jmath b-A_0b$ lie in $E_0^\perp$, so by (b)
$\hat\beta(A_0a,A_0b)=\beta_\cW(\jmath a,\jmath b)$; and
$\norm{\Phi_{\jmath a}}=\norm{\Upsilon a}\le\norm\Upsilon\norm a$.

(d) By Proposition~\ref{prop:cv-model}(b),
$\ip{\jmath^*P_{E_0^\perp}\jmath a}a=\norm{P_{E_0^\perp}\jmath a}^2\le
\Delta^2\norm a^2$, so
\[
 (1-\Delta^2)I\le A_0^*A_0=I-\jmath^*P_{E_0^\perp}\jmath\le I .
\]
Hence $\hat J$ is well defined, $\hat J^*\hat J=I$, and
$\norm{(A_0^*A_0)^{-1/2}-I}\le(1-\Delta^2)^{-1/2}-1\le\Delta^2$, because
$\Delta^2\le\frac14$. As $\norm{A_0}\le1$, we get
$\norm{\hat J-A_0}\le\Delta^2$; and $\norm{A_0-\jmath}=\norm{P_{E_0^\perp}
\jmath}\le\Delta$, so $\norm{\hat J-\jmath}\le\Delta^2+\Delta\le2\Delta$.
Finally
\[
 \hat\beta(\hat Ja,\hat Jb)-\hat\beta(A_0a,A_0b)
 =\hat\beta\bigl((\hat J-A_0)a,\hat Jb\bigr)
 +\hat\beta\bigl(A_0a,(\hat J-A_0)b\bigr)
\]
has modulus at most $2\Delta^2\norm{\hat\beta}\norm a\norm b$, and (c)
applies to $\hat\beta(A_0a,A_0b)$.
\end{proof}

\subsection{The choice of the nodes}\label{subsec:cv-nodes}

The nodes of the model will be solutions of the equation
$f(\zeta)^c=q(\zeta)$, so that $f(S_0)^c=q(S_0)$, and they have to be of
modulus less than $\rho$. We take them close to $1$, for the following
reason. If $c$ is large, a solution $\zeta$ at which $q$ is not small
satisfies $\abs{f(\zeta)}=\abs{q(\zeta)}^{1/c}\approx1$, and the circle
$\{\zeta:\abs{f(\zeta)}=1\}$, whose center is $-(1-\alpha)/\alpha$ and whose
radius is $1/\alpha$, encloses the unit disc and touches the unit circle at
the point $1$ only. The next lemma shows that there are many solutions
close to $1$; it is the reason for the condition $q(1)\ne0$ on the targets.

\begin{lemma}\label{lem:cv-roots}
Let $q$ be a polynomial with $q(1)\ne0$, and let $s>0$. There are $b>0$ and
an integer $c_1\ge1$ such that for every integer $c\ge c_1$ the equation
$f(\zeta)^c=q(\zeta)$ has at least $bc$ distinct solutions in the disc
$\{\zeta:\abs{\zeta-1}<s\}$.
\end{lemma}

\begin{proof}
Fix an analytic branch $\log q$ of the logarithm of $q$ near $1$, and let
$\operatorname{Log}$ be the principal branch of the logarithm. The
function $\Psi(\zeta,x)=\operatorname{Log}f(\zeta)-x\log q(\zeta)$ is
analytic near $(1,0)\in\C^2$, with $\Psi(1,0)=0$ and
$\partial_\zeta\Psi(1,0)=f'(1)/f(1)=\alpha\ne0$. By the implicit function
theorem there is $r>0$ such that for all $x,y\in\C$ with $\abs x<r$ and
$\abs y<r$ the equation $\Psi(\zeta,x)=y$ has a solution $\zeta$ with
$\abs{\zeta-1}<s$. Let $c>1/r$ be an integer, and for every integer $j$ with
$0\le j<rc/(2\pi)$ let $\zeta^{(j)}$ be such a solution for $x=1/c$ and
$y=2\pi ij/c$. Then
$c\operatorname{Log}f(\zeta^{(j)})=\log q(\zeta^{(j)})+2\pi ij$, and
therefore $f(\zeta^{(j)})^c=q(\zeta^{(j)})$. The points $\zeta^{(j)}$ are
distinct, because $\Psi(\zeta^{(j)},1/c)=2\pi ij/c$ determines $j$, and
there are at least $rc/(2\pi)$ of them. So the lemma holds with
$b=r/(2\pi)$ and any integer $c_1>1/r$.
\end{proof}

\begin{corollary}\label{cor:cv-model}
Let $\beta_K$ be a bilinear form on $K$ which is balanced for $t$, $q$ a
polynomial with $q(1)\ne0$, $c_0\ge0$ an integer, and $\eta,\delta,\eps>0$. Then
there are a weight $w\in(0,\rho]$, an integer $c\ge\max\{c_0,1\}$, and
distinct solutions $\zeta_1,\dots,\zeta_L$ of the equation
$f(\zeta)^c=q(\zeta)$ with
\begin{equation}\label{eq:cv-disc}
 \abs{\zeta_k-1}<\min\Bigl\{\frac{\rho-1}2,\frac12\Bigr\}\qquad(k=1,\dots,L),
\end{equation}
such that $\Delta\le\frac12$ and such that the model $(E_0,S_0)$ with these
nodes and this weight, the isometry $\hat J$ of
Theorem~\textup{\ref{thm:cv-modelform}(d)}, and the form $\hat\beta$ of
Theorem~\textup{\ref{thm:cv-modelform}(b)} have the following properties.
\begin{enumerate}[label=\textup{(\roman*)}]
\item $S_0$ is diagonalizable, its eigenvalues are the $L=\dim E_0$ distinct
 numbers $\zeta_k$, $\norm{S_0}\le M$, and $f(S_0)^c=q(S_0)$.
\item \textup{(L1)--(L4)} hold for $(S_0,\hat J,c)$ with $\eta$.
\item $\hat\beta$ is balanced for $S_0$,
 $\norm{\hat\beta}\le(1+\delta)\norm{\beta_K}$, and
 $\abs{\hat\beta(\hat Ja,\hat Jb)-\beta_K(a,b)}\le\eps\norm a\norm b$ for all
 $a,b\in K$.
\end{enumerate}
\end{corollary}

\begin{proof}
Let $d_*=\max\{d,\deg q\}$. The weight is chosen first:
\begin{equation}\label{eq:cv-weight}
 w=\min\Bigl\{\rho,\ \frac{\rho^d}{\norm\Upsilon},\
 \frac{\eta}{2\sqrt{d_*}\,M^{d_*-1}\max\{1,\one q\}}\Bigr\}.
\end{equation}
It depends only on the block, on $\rho$, $q$, and $\eta$; recall that
$\Upsilon$, $C_\Upsilon$, and $M$ depend neither on the weight nor on the
nodes.

By Lemma~\ref{lem:cv-roots} with $s=\min\{\frac{\rho-1}2,\frac12\}$, for all
sufficiently large $c$ the equation $f^c=q$ has distinct solutions
$\zeta_1,\dots,\zeta_L$ with \eqref{eq:cv-disc}, where $L$ is at least a fixed
positive multiple of $c$. They satisfy $\frac12<\abs{\zeta_k}<\rho_1$ with
$\rho_1=\frac{\rho+1}2<\rho$, so they are admissible as nodes, and by
\eqref{eq:cv-vartheta} $\vartheta\to0$ as $c\to\infty$. Since $w$ is fixed,
also $\Delta=C_\Upsilon\vartheta/w\to0$ and $\vartheta/w^2\to0$. We take $c$
so large that $c\ge\max\{c_0,1\}$ and $\Delta\le\frac12$, and that the
conditions stated at the end of (ii) and of (iii) below hold.

(i) This is Proposition~\ref{prop:cv-model}(a), together with the fact that
$f^c-q$ vanishes at the eigenvalues of the diagonalizable operator $S_0$.

(ii) Let $p$ be a polynomial of degree at most $d_*$. Then
$\varsigma_p\le\sqrt{d_*}\,M^{d_*-1}\one p$, and
$\norm{p(S_0)}$, $\norm{p(\cS)}$, and $\norm{p(t)}$ are at most
$M^{d_*}\one p$. By Proposition~\ref{prop:cv-model}(c) and
$\norm{\hat J-A_0}\le\Delta^2\le\Delta$,
\begin{align*}
 \norm{p(S_0)\hat J-\hat Jp(t)}&\le\bigl(w\sqrt{d_*}\,M^{d_*-1}
 +2\Delta M^{d_*}\bigr)\one p,\\
 \norm{p(S_0)^*\hat J-\hat Jp(t)^*}&\le4\Delta M^{d_*}\one p .
\end{align*}
By Proposition~\ref{prop:cv-model}(d),
$\norm{p(S_0)}\le\max\{\norm{p(t)},\rho^{\deg p}\one p\}
+w\sqrt{d_*}\,M^{d_*-1}\one p$. Every vector of $E_0$ is of the form
$\hat Ja+u$ with $a\in K$ and $u\in E_0\ominus\hat JK$, and
$(p(S_0)-\hat Jp(t)\hat J^*)(\hat Ja+u)=(p(S_0)\hat J-\hat Jp(t))a
+p(S_0)u$. Since $\norm{\hat J-\jmath}\le2\Delta$, the second part of
Proposition~\ref{prop:cv-model}(d) applies to $u$, and with
$\norm a,\norm u\le\norm{\hat Ja+u}$ we get
\[
 \norm{p(S_0)-\hat Jp(t)\hat J^*}\le\bigl(\rho^{\deg p}
 +w\sqrt{d_*}\,M^{d_*-1}+4\Delta M^{d_*}\bigr)\one p .
\]
For $\deg p\le d$ these four estimates give (L1) and
(L2); for $p=q$ the first three of them give (L3) and
(L4), because $f(S_0)^c=q(S_0)$; in each case with $\eta$,
provided that
\[
 \bigl(w\sqrt{d_*}\,M^{d_*-1}+4\Delta M^{d_*}\bigr)\max\{1,\one q\}\le\eta .
\]
By \eqref{eq:cv-weight} the term with $w$ contributes at most $\eta/2$ to
the left-hand side, and the term with $\Delta$ is at most $\eta/2$ for all
large $c$.

(iii) The form $\hat\beta$ is balanced for $S_0$ by
Theorem~\ref{thm:cv-modelform}(b). Since $w\le\rho^d/\norm\Upsilon$ and
$\norm{\psi'}_\infty\le\norm{\Upsilon^{-1}}^2\norm{\beta_K}$,
Theorem~\ref{thm:cv-modelform}(c) and (d) give
\begin{align*}
 \norm{\hat\beta}&\le\bigl(1+d\,\norm{\Upsilon^{-1}}^2\rho^{2d}\,
 \vartheta/w^2\bigr)\norm{\beta_K},\\
 \abs{\hat\beta(\hat Ja,\hat Jb)-\beta_K(a,b)}&\le\bigl(d\,
 \norm{\Upsilon^{-1}}^2\norm\Upsilon^2\,\vartheta\,\norm{\beta_K}
 +2\Delta^2\norm{\hat\beta}\bigr)\norm a\norm b .
\end{align*}
Both corrections tend to $0$ as $c\to\infty$; so for all large $c$ the
first bound is at most $(1+\delta)\norm{\beta_K}$ and the second is at most
$\eps\norm a\norm b$.
\end{proof}

\subsection{Replacing the model by a nilpotent operator}
\label{subsec:cv-nilpotent}

For an integer $N\ge1$ let $u_0,\dots,u_{N-1}$ be the standard basis of
$\C^N$, let $U_N$ be the truncated shift of weight $1$ on $\C^N$, that is,
$U_Nu_j=u_{j+1}$ for $j<N-1$ and $U_Nu_{N-1}=0$, and let $\cC$ be the
antilinear flip
\[
 \cC\Bigl(\sum_{j<N}x_ju_j\Bigr)=\sum_{j<N}\overline{x_j}\,u_{N-1-j} .
\]
Thus $\cC^2=I$ and $\ip{\cC x}{\cC x'}=\ip{x'}x$. Since $\norm{U_N}\le1$,
the operator $\Theta_a(U_N)=(U_N-a)(I-\bar aU_N)^{-1}$ is a
contraction for every $a\in\D$, by \eqref{eq:cv-blaschke}.

Now let $\zeta\in\C$ with $\abs{\zeta-1}<\frac12$. Then
$f(\zeta)=1+\alpha(\zeta-1)\ne0$. We put
\begin{equation}\label{eq:cv-phi}
 b=\frac{(1-\alpha)(\zeta-1)}{\abs{f(\zeta)}},\qquad
 N_\zeta=\abs{f(\zeta)}\,(1-\abs b^2)\,U_N(I-\bar bU_N)^{-1} .
\end{equation}
The number $b$ depends on $\zeta$ only; the operator $N_\zeta$ acts on
$\C^N$.

\begin{lemma}\label{lem:cv-Nzeta}
Let $N\ge1$ be an integer and $\abs{\zeta-1}<\frac12$. Then
$\abs b\le\frac{1-\alpha}{2-\alpha}<\frac12$,
\begin{equation}\label{eq:cv-phiseries}
 N_\zeta=(1-\alpha)(\zeta-1)\,I+\abs{f(\zeta)}\,\Theta_b(U_N),\qquad
 f(N_\zeta)=(1-\alpha)f(\zeta)\,I+\alpha\abs{f(\zeta)}\,\Theta_b(U_N),
\end{equation}
and the following hold.
\begin{enumerate}[label=\textup{(\alph*)}]
\item $N_\zeta^N=0$ and
 $N_\zeta^{N-1}=\bigl(\abs{f(\zeta)}(1-\abs b^2)\bigr)^{N-1}U_N^{N-1}$.
 Moreover $\cC\,p(U_N)\,\cC=p(U_N)^*$ for every polynomial $p$; hence
 $(x,x')\mapsto\ip x{\cC x'}$ is a bilinear form on $\C^N$ of norm $1$ which
 is balanced for $N_\zeta$.
\item $\norm{N_\zeta}\le(1-\alpha)\abs{\zeta-1}+\abs{f(\zeta)}
 \le1+\abs{\zeta-1}$, and $\norm{f(N_\zeta)}\le\abs{f(\zeta)}$.
\item There is a unit vector $y\in\C^N$ with $\cC y=y$,
 $\abs{\ip y{u_0}}=N^{-1/2}$, and
 $\norm{N_\zeta y-\zeta y}=\norm{N_\zeta^*y-\bar\zeta y}<\frac{15}4N^{-1/2}$.
\end{enumerate}
\end{lemma}

\begin{proof}
Since $\abs{f(\zeta)}\ge1-\alpha\abs{\zeta-1}$, we have
$\abs b\le(1-\alpha)\abs{\zeta-1}/(1-\alpha\abs{\zeta-1})$, which increases with
$\abs{\zeta-1}$ and equals $\frac{1-\alpha}{2-\alpha}$ for
$\abs{\zeta-1}=\frac12$. For every operator $V$ with $\norm V\le1$ we have
$V-b=-b(I-\bar bV)+(1-\abs b^2)V$, hence
\begin{equation}\label{eq:cv-thetab}
 \Theta_b(V)=-b\,I+(1-\abs b^2)\,V(I-\bar bV)^{-1} .
\end{equation}
For $V=U_N$ this is the first identity in \eqref{eq:cv-phiseries}, because
$\abs{f(\zeta)}\,b=(1-\alpha)(\zeta-1)$. The second identity follows from
the first, because $f(N_\zeta)=(1-\alpha)I+\alpha N_\zeta$ and
$(1-\alpha)+\alpha(1-\alpha)(\zeta-1)=(1-\alpha)f(\zeta)$.

(a) Since $U_N^N=0$, we have
$(I-\bar bU_N)^{-1}=\sum_{j<N}\bar b^{\,j}U_N^j$. So
$N_\zeta=p_\zeta(U_N)$ for the polynomial
$p_\zeta=\abs{f(\zeta)}(1-\abs b^2)\sum_{1\le j<N}\bar b^{\,j-1}z^j$, which has
no constant term. Hence $N_\zeta^N=0$, and
$N_\zeta^{N-1}=\bigl(\abs{f(\zeta)}(1-\abs b^2)\bigr)^{N-1}U_N^{N-1}$,
because every other term of the product $p_\zeta(U_N)^{N-1}$ contains a
power $U_N^i$ with $i\ge N$. For $j\ge1$ we have
$\cC U_N\cC u_j=\cC U_Nu_{N-1-j}=\cC u_{N-j}=u_{j-1}$, and
$\cC U_N\cC u_0=\cC U_Nu_{N-1}=0$. So the linear operator
$\cC U_N\cC$ equals $U_N^*$, and since $\cC$ is antilinear with
$\cC^2=I$, $\cC\,p(U_N)\,\cC=\sum_j\bar p_jU_N^{*j}=p(U_N)^*$
for $p=\sum_jp_jz^j$. The form $\ip x{\cC x'}=\sum_{j<N}x_jx'_{N-1-j}$ is
bilinear and has norm $1$. Moreover
$\ip{p(U_N)x}{\cC x'}=\ip x{p(U_N)^*\cC x'}=\ip x{\cC\,p(U_N)x'}$; with
$p=p_\zeta$ this shows that the form is balanced for $N_\zeta$.

(b) The operator $\Theta_b(U_N)$ is a contraction. So
\eqref{eq:cv-phiseries} gives
$\norm{N_\zeta}\le(1-\alpha)\abs{\zeta-1}+\abs{f(\zeta)}$ and
$\norm{f(N_\zeta)}\le(1-\alpha)\abs{f(\zeta)}+\alpha\abs{f(\zeta)}
=\abs{f(\zeta)}$; and $\abs{f(\zeta)}\le1+\alpha\abs{\zeta-1}$.

(c) Let $\omega=f(\zeta)/\abs{f(\zeta)}$ and
$z_0=(\omega+b)/(1+\bar b\omega)$. Then $\abs{z_0}=1$ and
$(z_0-b)/(1-\bar bz_0)=\omega$, so that
\begin{equation}\label{eq:cv-z0}
 (1-\alpha)(\zeta-1)+\abs{f(\zeta)}\,\frac{z_0-b}{1-\bar bz_0}
 =(1-\alpha)(\zeta-1)+f(\zeta)=\zeta .
\end{equation}
By \eqref{eq:cv-phiseries}, \eqref{eq:cv-z0}, and by \eqref{eq:cv-thetab}
for the operator $U_N$ and for the number $z_0$,
\begin{equation}\label{eq:cv-resolvent}
\begin{aligned}
 N_\zeta-\zeta I&=\abs{f(\zeta)}\,(1-\abs b^2)\Bigl(U_N(I-\bar bU_N)^{-1}
 -\frac{z_0}{1-\bar bz_0}\,I\Bigr)\\
 &=\abs{f(\zeta)}\,\frac{1-\abs b^2}{1-\bar bz_0}\,
 (I-\bar bU_N)^{-1}(U_N-z_0I) .
\end{aligned}
\end{equation}
Fix a square root $z_0^{1/2}$ of $z_0$ and put
\[
 y=N^{-1/2}\sum_{k=0}^{N-1}\bigl(z_0^{1/2}\bigr)^{N-1-2k}\,u_k .
\]
Then $\norm y=1$ and $\abs{\ip y{u_0}}=N^{-1/2}$, and
$\cC y=N^{-1/2}\sum_k(z_0^{1/2})^{-(N-1-2k)}u_{N-1-k}=y$, as one sees by
substituting $k\mapsto N-1-k$. The coefficient of $u_k$ in $z_0y$ is
$N^{-1/2}(z_0^{1/2})^{N+1-2k}$ for every $k$, and this is also the
coefficient of $u_k$ in $U_Ny$ for $k\ge1$, while the coefficient of $u_0$
in $U_Ny$ is $0$. Hence $U_Ny-z_0y=-z_0\ip y{u_0}u_0$, and
$\norm{U_Ny-z_0y}=N^{-1/2}$. Since
$\norm{(I-\bar bU_N)^{-1}}\le(1-\abs b)^{-1}$ and
$\abs{1-\bar bz_0}\ge1-\abs b$, \eqref{eq:cv-resolvent} gives
\[
 \norm{N_\zeta y-\zeta y}\le\abs{f(\zeta)}\,\frac{1+\abs b}{1-\abs b}\,
 N^{-1/2}<\frac54\cdot3\cdot N^{-1/2},
\]
because $\abs{f(\zeta)}<1+\frac\alpha2<\frac54$ and $\abs b<\frac12$. Finally
$N_\zeta^*y-\bar\zeta y=\cC N_\zeta\cC y-\bar\zeta\,\cC y
=\cC(N_\zeta y-\zeta y)$ by (a) and $\cC y=y$, and $\cC$ preserves norms.
\end{proof}

If $\beta'$ and $\beta''$ are bilinear forms on Hilbert spaces $E'$ and
$E''$, we write $\beta'\oplus\beta''$ for the form
$(x_1\oplus x_2,x'_1\oplus x'_2)\mapsto\beta'(x_1,x'_1)+\beta''(x_2,x'_2)$ on
$E'\oplus E''$. Then
\begin{equation}\label{eq:cv-sumform}
 \norm{\beta'\oplus\beta''}=\max\{\norm{\beta'},\norm{\beta''}\},
\end{equation}
because $\norm{x_1}\norm{x'_1}+\norm{x_2}\norm{x'_2}\le\norm{x_1\oplus x_2}
\norm{x'_1\oplus x'_2}$; the same holds for finitely many summands.

\begin{proposition}\label{prop:cv-nilpotent}
Let $S_0$ be an operator on a finite-dimensional Hilbert space $E_0$ which
is diagonalizable with $L=\dim E_0$ distinct eigenvalues
$\zeta_1,\dots,\zeta_L$, all in the disc $\{\zeta:\abs{\zeta-1}<\frac12\}$,
and let $v_1,\dots,v_L$ be unit vectors with $S_0v_k=\zeta_kv_k$. Let
$\hat\beta$ be a bilinear form on $E_0$ which is balanced for $S_0$, let
$c\ge1$ be an integer and $\gamma>0$. Let $X\colon\C^L\to E_0$ be the linear
map which sends the $k$th standard basis vector to $v_k$; it is invertible,
because $v_1,\dots,v_L$ is a basis of $E_0$. Let
$\cond(X)=\norm X\norm{X^{-1}}$, and let
\begin{equation}\label{eq:cv-gamma0}
 \gamma_0=\frac{\gamma}{3\max\{\cond(X),\,c(3/2)^{c-1}\}},\qquad
 N\ge2\ \text{an integer with}\ \tfrac{15}4N^{-1/2}\le\gamma_0 .
\end{equation}
Then there are a Hilbert space $G^\circ$ of dimension $L(N-1)$, an operator
$Y$ and a bilinear form $\beta^\circ$ on $G^\circ$, and a nilpotent operator
$Q$ on $E_0\oplus G^\circ$, such that:
\begin{enumerate}[label=\textup{(\roman*)}]
\item $\norm{Q-S_0\oplus Y}\le\gamma$.
\item $\norm Y\le1+\max_k\abs{\zeta_k-1}$ and
 $\norm{f(Y)^c}\le\max_k\abs{f(\zeta_k)}^c+\gamma$.
\item $\hat\beta\oplus\beta^\circ$ is balanced for $Q$, and
 $\norm{\hat\beta\oplus\beta^\circ}=\norm{\hat\beta}$.
\item $Q^N=0$, and $Q^{N-1}x\ne0$ for every nonzero vector $x\in E_0$.
\end{enumerate}
\end{proposition}

\begin{proof}
Since the $\zeta_k$ are distinct and $\zeta_k\hat\beta(v_k,v_l)
=\hat\beta(S_0v_k,v_l)=\hat\beta(v_k,S_0v_l)=\zeta_l\hat\beta(v_k,v_l)$, we have
\begin{equation}\label{eq:cv-diag}
 \hat\beta(v_k,v_l)=0\quad(k\ne l),\qquad
 \abs{\hat\beta(v_k,v_k)}\le\norm{\hat\beta}.
\end{equation}
For each $k$ let $G_k=\C^N$, with the operator $N_{\zeta_k}$ and the flip
$\cC$, and let $y_k\in G_k$ be the vector of
Lemma~\ref{lem:cv-Nzeta}(c) for $\zeta=\zeta_k$. By \eqref{eq:cv-gamma0},
\begin{equation}\label{eq:cv-approx}
 \norm{N_{\zeta_k}y_k-\zeta_ky_k}=\norm{N_{\zeta_k}^*y_k-\bar\zeta_ky_k}
 \le\gamma_0 .
\end{equation}
Write $G_k=\C y_k\oplus G_k^\circ$ with $G_k^\circ=y_k^\perp$, and let $Y_k$
be the compression of $N_{\zeta_k}$ to $G_k^\circ$. The flip $\cC$ fixes
$y_k$ and satisfies $\ip{\cC x}{\cC x'}=\ip{x'}x$, so it maps $G_k^\circ$
onto itself. With respect to the decomposition $G_k=\C y_k\oplus G_k^\circ$,
the operator $N_{\zeta_k}-(\zeta_k\oplus Y_k)$ has the entries
\[
 \ip{N_{\zeta_k}y_k-\zeta_ky_k}{y_k},\qquad
 P_{G_k^\circ}(N_{\zeta_k}y_k-\zeta_ky_k),\qquad
 x\mapsto\ip x{N_{\zeta_k}^*y_k-\bar\zeta_ky_k}\ \ (x\in G_k^\circ),
\]
and a zero entry in the corner belonging to $G_k^\circ$. By
\eqref{eq:cv-approx} each entry has norm at most $\gamma_0$, so
\begin{equation}\label{eq:cv-3gamma0}
 \norm{N_{\zeta_k}-(\zeta_k\oplus Y_k)}\le3\gamma_0 .
\end{equation}

Let $G=\bigoplus_kG_k$ and $G^\circ=\bigoplus_kG_k^\circ$, and let
\[
 \widetilde N=\bigoplus_kN_{\zeta_k}\ \text{on }G,\qquad
 Y=\bigoplus_kY_k\ \text{on }G^\circ .
\]
The vectors $y_1,\dots,y_L$ are orthonormal in $G$. We identify their span
with $\C^L$, the vector $y_k$ being the $k$th standard basis vector. Thus
$G=\C^L\oplus G^\circ$, $\dim G^\circ=L(N-1)$, $Xy_k=v_k$, and
$X^{-1}S_0Xy_k=\zeta_ky_k$. Let $\widetilde X=X\oplus I\colon\C^L\oplus
G^\circ\to E_0\oplus G^\circ$ and
\[
 Q=\widetilde X\,\widetilde N\,\widetilde X^{-1} .
\]
The operator $Q$ is nilpotent, because $\widetilde N$ is.

(i) The operator $\widetilde N-(X^{-1}S_0X\oplus Y)$ is the orthogonal sum
of the operators $N_{\zeta_k}-(\zeta_k\oplus Y_k)$, so its norm is at most
$3\gamma_0$ by \eqref{eq:cv-3gamma0}; and
$\widetilde X(X^{-1}S_0X\oplus Y)\widetilde X^{-1}=S_0\oplus Y$. Since the
$v_k$ and the $y_k$ are unit vectors, $\norm X\ge1$ and
$\norm{X^{-1}}\ge1$, so $\norm{\widetilde X}\,\norm{\widetilde X^{-1}}
=\cond(X)$. Hence $\norm{Q-S_0\oplus Y}\le3\gamma_0\cond(X)\le\gamma$.

(ii) As $Y_k$ is a compression of $N_{\zeta_k}$,
Lemma~\ref{lem:cv-Nzeta}(b) gives $\norm{Y_k}\le\norm{N_{\zeta_k}}\le
1+\abs{\zeta_k-1}<\frac32$; this is the bound for $\norm Y=\max_k
\norm{Y_k}$. Compressions are not multiplicative, so we compare
$N_{\zeta_k}$ with $\zeta_k\oplus Y_k$. Both have norm less than $\frac32$,
so $\norm{N_{\zeta_k}^j-(\zeta_k\oplus Y_k)^j}\le3\gamma_0\,j
(\frac32)^{j-1}$ by \eqref{eq:cv-3gamma0}. The polynomial $f^c$ has degree
$c$ and $\one{f^c}=1$, so
\[
 \norm{f(N_{\zeta_k})^c-f(\zeta_k\oplus Y_k)^c}\le3\gamma_0\,c(3/2)^{c-1}
 \le\gamma .
\]
Since $f(\zeta_k\oplus Y_k)^c=f(\zeta_k)^c\oplus f(Y_k)^c$, we get
$\norm{f(Y_k)^c}\le\norm{f(N_{\zeta_k})^c}+\gamma\le\abs{f(\zeta_k)}^c+\gamma$
by Lemma~\ref{lem:cv-Nzeta}(b), and $\norm{f(Y)^c}=\max_k\norm{f(Y_k)^c}$.

(iii) By Lemma~\ref{lem:cv-Nzeta}(a) the form
\[
 \beta_{\widetilde N}\bigl((x_k)_k,(x'_k)_k\bigr)
 =\sum_k\hat\beta(v_k,v_k)\,\ip{x_k}{\cC x'_k}
\]
on $G$ is balanced for $\widetilde N$. Hence $\beta_Q(x,x')
=\beta_{\widetilde N}(\widetilde X^{-1}x,\widetilde X^{-1}x')$ is balanced
for $Q$. Let $\beta^\circ$ be the restriction of $\beta_{\widetilde N}$ to
$G^\circ\times G^\circ$. We claim that $\beta_Q=\hat\beta\oplus\beta^\circ$. On
$G^\circ\times G^\circ$ this holds because $\widetilde X$ is the identity on
$G^\circ$. Next, $\beta_Q(v_k,v_l)=\beta_{\widetilde N}(y_k,y_l)$, which is
$0$ for $k\ne l$ and equals $\hat\beta(v_k,v_k)\ip{y_k}{\cC y_k}
=\hat\beta(v_k,v_k)$ for $k=l$; by \eqref{eq:cv-diag} this is
$\hat\beta(v_k,v_l)$ in both cases, so $\beta_Q=\hat\beta$ on $E_0\times E_0$.
Finally, if $x^\circ=(x^\circ_l)_l\in G^\circ$, then
\[
 \beta_Q(v_k,x^\circ)=\hat\beta(v_k,v_k)\ip{y_k}{\cC x^\circ_k}=0\qquad
 \text{and}\qquad
 \beta_Q(x^\circ,v_k)=\hat\beta(v_k,v_k)\ip{x^\circ_k}{\cC y_k}=0,
\]
because $\cC y_k=y_k$ and $\cC x^\circ_k\in G_k^\circ=y_k^\perp$. Since the
$v_k$ span $E_0$, this proves the claim. By \eqref{eq:cv-sumform},
\eqref{eq:cv-diag}, and
Lemma~\ref{lem:cv-Nzeta}(a), $\norm{\beta^\circ}\le\norm{\beta_{\widetilde
N}}\le\max_k\abs{\hat\beta(v_k,v_k)}\le\norm{\hat\beta}$, and therefore
$\norm{\hat\beta\oplus\beta^\circ}=\norm{\hat\beta}$.

(iv) We have $Q^N=\widetilde X\,\widetilde N^N\,\widetilde X^{-1}=0$ by
Lemma~\ref{lem:cv-Nzeta}(a). Let $x=\sum_ka_kv_k$ be a nonzero vector of
$E_0$. Then $\widetilde X^{-1}x=\sum_ka_ky_k$, where $y_k\in G_k$, and the
component of $\widetilde N^{N-1}\widetilde X^{-1}x$ in $G_k$ is
$a_kN_{\zeta_k}^{N-1}y_k$. By Lemma~\ref{lem:cv-Nzeta}(a) and
$U_N^{N-1}y_k=\ip{y_k}{u_0}u_{N-1}$, this is a nonzero multiple of
$a_k\ip{y_k}{u_0}\,u_{N-1}$. Now $\ip{y_k}{u_0}\ne0$ by
Lemma~\ref{lem:cv-Nzeta}(c), and $a_k\ne0$ for some $k$. So
$\widetilde N^{N-1}\widetilde X^{-1}x\ne\nobreak0$, and therefore
$Q^{N-1}x=\widetilde X\,\widetilde N^{N-1}\widetilde X^{-1}x\ne0$.
\end{proof}

\subsection{The conversion step with a form}\label{subsec:cv-proof}

\begin{theorem}\label{thm:conversion-form}
Let $(K,t,e)$ be a block of dimension $d$ and $\beta_K$ a bilinear form on
$K$ which is balanced for $t$. Let $q$ be a polynomial with $q(1)\ne0$, and
let $\rho>1$, $\eta\in(0,1]$, $\delta,\eps>0$, and let $c_0\ge0$ be an
integer. Then there are an integer $c\ge c_0$, a block $(E,S,v)$, an
isometry $J\colon K\to E$, and a
bilinear form $\beta$ on $E$ such that:
\begin{enumerate}[label=\textup{(\alph*)}]
\item $(E,S,v)$, $J$, and $c$ form a conversion step for $(K,t,e)$ with
 target $q$ and parameters $(\rho,\eta)$, and $\dim E\ge\max\{d,c\}$;
\item $\beta$ is balanced for $S$, and
 $\norm\beta\le(1+\delta)\norm{\beta_K}$;
\item $\abs{\beta(Ja,Jb)-\beta_K(a,b)}\le\bigl(\eps+\tfrac\eta5(1+\delta)
 \norm{\beta_K}\bigr)\norm a\norm b$ for all $a,b\in K$.
\end{enumerate}
\end{theorem}

\begin{proof}
We use the constants \eqref{eq:cv-constants}.

\emph{Step 0: the tolerance.} Fix $\eps_1\in(0,1]$ with
\begin{equation}\label{eq:cv-eps1}
 \eps_1\Bigl(2+36\,\kappa\bigl[(M+2)^d+B_t+C_q+1\bigr]\Bigr)\le\eta,
 \qquad\text{and put}\qquad\eps_2=2\kappa\eps_1 .
\end{equation}
The bracket is greater than $5$, because $M>1$ and $B_t\ge1$. So
$18\eps_2=36\kappa\eps_1\le\eta/5$, and in particular
$\eps_2\le\frac1{18}$.

\emph{Step 1: the model.} Corollary~\ref{cor:cv-model}, applied with
$\eps_1$ in place of $\eta$ and with $\delta$, $\eps$, and $c_0$, gives a
weight $w$, an integer $c\ge\max\{c_0,1\}$, the model $(E_0,S_0)$ with nodes
$\zeta_1,\dots,\zeta_L$, the isometry $\hat J\colon K\to E_0$, and the form
$\hat\beta$ on $E_0$, with the properties (i)--(iii) stated there; in
particular (L1)--(L4) hold for $(S_0,\hat J,c)$ with $\eps_1$.

\emph{Step 2: the nilpotent operator.} Let
\begin{equation}\label{eq:cv-gamma}
 \bar c=\max\{d,c\},\qquad
 \gamma=\frac{\eps_1}{3\,\bar c\,(M+2)^{\bar c-1}};\quad\text{then}\quad
 3\gamma\,j(M+2)^{j-1}\le\eps_1\quad(1\le j\le\bar c),
\end{equation}
and $\gamma\le\frac13$. By \eqref{eq:cv-disc} the eigenvalues $\zeta_k$ of
$S_0$ lie in $\{\zeta:\abs{\zeta-1}<\frac12\}$. So
Proposition~\ref{prop:cv-nilpotent} applies to $S_0$, $\hat\beta$, $c$, and
$\gamma$, with unit eigenvectors $v_k$ of $S_0$ and with $\gamma_0$, $N$ as
in \eqref{eq:cv-gamma0}; it gives $G^\circ$, $Y$, $\beta^\circ$, and $Q$. By
\eqref{eq:cv-disc}, $\abs{\zeta_k-1}<\frac{\rho-1}2$ and $\abs{\zeta_k}<\rho$,
and therefore
$\abs{f(\zeta_k)}^c=\abs{q(\zeta_k)}\le\rho^{\deg q}\one q\le C_q$. Hence
Proposition~\ref{prop:cv-nilpotent}(ii) yields
\begin{equation}\label{eq:cv-Ynorm}
 \norm Y<\rho,\qquad\norm{f(Y)^c}\le C_q+\gamma .
\end{equation}
Moreover, by \eqref{eq:cv-gamma0} and $\gamma\le\frac13$,
\begin{equation}\label{eq:cv-Nc}
 N\ge\sqrt N\ge\frac{15}{4\gamma_0}\ge\frac{45\,c\,(3/2)^{c-1}}{4\gamma}
 \ge c .
\end{equation}

\emph{Step 3: an operator close to a nilpotent one.} Let
\[
 H=E_0\oplus G^\circ,\qquad S_1=S_0\oplus Y ,
\]
and write $\hat J$ also for the isometry $a\mapsto\hat Ja\oplus0$ of $K$
into $H$; its adjoint is $x\oplus x^\circ\mapsto\hat J^*x$. We claim that
(L1)--(L4) hold for $(S_1,\hat J,c)$ with $\eps_1$, and that
$\norm{S_1}\le M$. We write (M1)--(M4) for the statements (L1)--(L4)
about $S_1$; thus (M4) reads $\norm{f(S_1)^c}\le C_q+\eps_1$.
Indeed, $p(S_1)\hat J=p(S_0)\hat J$ and
$p(S_1)^*\hat J=p(S_0)^*\hat J$ for every polynomial $p$, so (M1) and (M3) are
(L1) and
(L3) for $(S_0,\hat J,c)$ with $\eps_1$. For (M2) note that
\[
 p(S_1)=p(S_0)\oplus p(Y),\qquad
 p(S_1)-\hat Jp(t)\hat J^*=\bigl(p(S_0)-\hat Jp(t)\hat J^*\bigr)\oplus
 p(Y) ,
\]
that $\norm{p(Y)}\le\rho^d\one p$ by \eqref{eq:cv-Ynorm}, and use
(L2) for $(S_0,\hat J,c)$ with $\eps_1$. For (M4),
$f(S_1)^c=q(S_0)\oplus f(Y)^c$, where
$\norm{q(S_0)}=\norm{f(S_0)^c}\le C_q+\eps_1$ by \textup{(L4)}, and
$\norm{f(Y)^c}\le C_q+\gamma\le C_q+\eps_1$ by \eqref{eq:cv-Ynorm}. Finally
$\norm{S_1}=\max\{\norm{S_0},\norm Y\}\le M$ by
Corollary~\ref{cor:cv-model}(i) and \eqref{eq:cv-Ynorm}.

\emph{Step 4: the block.} The operator $Q$ on $H$ is nilpotent,
$\norm{Q-S_1}\le\gamma$ by Proposition~\ref{prop:cv-nilpotent}(i), and
$\norm Q\le M+\gamma<M+2$. Since
$Q^i-S_1^i=\sum_{l<i}Q^{i-1-l}(Q-S_1)S_1^l$, we have
$\norm{Q^i-S_1^i}\le\gamma\,i(M+2)^{i-1}$ for $i\ge0$. So
\eqref{eq:cv-gamma} shows that
\begin{equation}\label{eq:cv-pert}
 \norm{p(Q)-p(S_1)}\le\gamma\,j(M+2)^{j-1}\one p\le\frac{\eps_1}3\one p
 \qquad\text{if }\deg p\le j\text{ and }1\le j\le\bar c .
\end{equation}
Recall that $f^c$ has degree $c\le\bar c$ and $\one{f^c}=1$.

\emph{\textup{(4a)} The cyclic subspace.} Let
\[
 v=\hat Je,\qquad E=\spn\{Q^jv:j\ge0\},\qquad S=Q|_E .
\]
The space $E$ is invariant under $Q$, the operator $S$ is nilpotent, and
$v$ is a unit vector which is cyclic for $S$; so $(E,S,v)$ is a block. As
$v$ is a nonzero vector of $E_0$,
Proposition~\ref{prop:cv-nilpotent}(iv) gives $S^{N-1}v\ne0$ and $S^Nv=0$.
The dimension of a block is the least $k$ with $S^kv=0$. Hence $\dim E=N$,
and $\dim E\ge c$ by \eqref{eq:cv-Nc}. For every polynomial $p$,
\begin{equation}\label{eq:cv-restr}
 p(S)=p(Q)|_E,\qquad p(S)^*=P_E\,p(Q)^*|_E .
\end{equation}

\emph{\textup{(4b)} The isometry.} Define a linear map $A\colon K\to E$ by
$A\,t^je=Q^jv$ for $j<d$; thus $Ae=v$. For $j<d$,
\[
 \norm{Q^jv-\hat Jt^je}\le\norm{(Q^j-S_1^j)\hat Je}
 +\norm{S_1^j\hat Je-\hat Jt^je}\le\frac{\eps_1}3+\eps_1\le2\eps_1,
\]
by \eqref{eq:cv-pert} and by (M1) for $p=z^j$. By the remark after the
definition of $\kappa$ in Section~\ref{sec:forms}, this gives
$\norm{A-\hat J}\le2\kappa\eps_1=\eps_2$. Hence
$\norm{A^*A-I}\le2\eps_2+\eps_2^2\le3\eps_2\le\frac16$, the operator
$J=A(A^*A)^{-1/2}$ is an isometry of $K$ into $E$, and, since
$\abs{s^{-1/2}-1}\le\abs{s-1}$ for real numbers $s\ge\frac12$,
$\norm{J-A}\le(1+\eps_2)\,3\eps_2\le4\eps_2$. So
\begin{equation}\label{eq:cv-J}
 J\colon K\to E\quad\text{is an isometry with}\quad
 \norm{J-\hat J}\le5\eps_2=10\kappa\eps_1 ,
\end{equation}
and $\dim E\ge d$ because $J$ is injective. In general $Je\ne v$.

\emph{\textup{(4c)} Verification of \textup{(L1)--(L4)} for $(S,J,c)$ with
$\eta$.} Let $p$ be a polynomial of degree at most $d$. Then
$\norm{p(S_1)}\le M^d\one p\le(M+1)^d\one p$ and
$\norm{p(t)}\le B_t\one p$. By
\eqref{eq:cv-restr}, \eqref{eq:cv-pert}, \eqref{eq:cv-J}, and (M1),
\begin{align*}
 \norm{p(S)J-Jp(t)}&=\norm{p(Q)J-Jp(t)}\\
 &\le\norm{p(Q)-p(S_1)}+\norm{p(S_1)}\norm{J-\hat J}
 +\norm{p(S_1)\hat J-\hat Jp(t)}+\norm{\hat J-J}\norm{p(t)}\\
 &\le\bigl(2\eps_1+5\eps_2\bigl[(M+1)^d+B_t\bigr]\bigr)\one p .
\end{align*}
For the adjoint, $Jp(t)^*a\in E$ for $a\in K$, so by \eqref{eq:cv-restr}
$\norm{p(S)^*J-Jp(t)^*}=\norm{P_E(p(Q)^*J-Jp(t)^*)}\le
\norm{p(Q)^*J-Jp(t)^*}$, which has the same bound by the adjoint part of
(M1). This is (L1), by \eqref{eq:cv-eps1}. Next, by
\eqref{eq:cv-restr}, \eqref{eq:cv-pert}, and (M2),
\[
 \norm{p(S)}\le\norm{p(Q)}\le\norm{p(S_1)}+\tfrac{\eps_1}3\one p
 \le\max\{\norm{p(t)},\rho^d\one p\}+2\eps_1\one p .
\]
The adjoint of $J\colon K\to E$ is the restriction to $E$ of the adjoint of
$J\colon K\to H$, so
\begin{align*}
 \norm{p(S)-Jp(t)J^*}&\le\norm{p(Q)-Jp(t)J^*}\\
 &\le\norm{p(S_1)-\hat Jp(t)\hat J^*}+\tfrac{\eps_1}3\one p
 +2\norm{J-\hat J}\norm{p(t)}\\
 &\le\bigl(\rho^d+2\eps_1+10\eps_2B_t\bigr)\one p .
\end{align*}
This is \textup{(L2)}. For \textup{(L3)} we use \eqref{eq:cv-pert} for
$f^c$, (M3), and (M4):
\begin{align*}
 \norm{f(S)^cJ-Jq(t)}&\le\norm{f(Q)^c-f(S_1)^c}
 +\norm{f(S_1)^c}\norm{J-\hat J}\\
 &\qquad+\norm{f(S_1)^c\hat J-\hat Jq(t)}+\norm{\hat J-J}\norm{q(t)}\\
 &\le\tfrac{\eps_1}3+(C_q+1)\,5\eps_2+\eps_1+5\eps_2\,C_q
 \le2\eps_1+5\eps_2(2C_q+1),
\end{align*}
and the adjoint estimate follows in the same way from \eqref{eq:cv-restr}
and the adjoint part of (M3), because $Jq(t)^*a\in E$. Finally
\[
 \norm{f(S)^c}\le\norm{f(Q)^c}\le\norm{f(S_1)^c}+\tfrac{\eps_1}3
 \le C_q+2\eps_1 ,
\]
which is (L4). Since $5\eps_2=10\kappa\eps_1$, each of the errors
is at most $\eta$ (times $\one p$ where appropriate) by \eqref{eq:cv-eps1}.
This proves (a).

\emph{Step 5: the form.} By Proposition~\ref{prop:cv-nilpotent}(iii) the
form $\beta_H=\hat\beta\oplus\beta^\circ$ on $H$ is balanced for $Q$, and
$\norm{\beta_H}=\norm{\hat\beta}$. Since $E$ is invariant under $Q$, the
restriction $\beta$ of $\beta_H$ to $E\times E$ is balanced for $S$, and
$\norm\beta\le\norm{\hat\beta}\le(1+\delta)\norm{\beta_K}$ by
Corollary~\ref{cor:cv-model}(iii). This is (b). For $a,b\in K$ we have
$\beta_H(\hat Ja,\hat Jb)=\hat\beta(\hat Ja,\hat Jb)$ and
\[
 \beta_H(Ja,Jb)-\beta_H(\hat Ja,\hat Jb)
 =\beta_H\bigl((J-\hat J)a,Jb\bigr)+\beta_H\bigl(\hat Ja,(J-\hat J)b\bigr),
\]
so \eqref{eq:cv-J} and Step~0 give
\[
 \abs{\beta(Ja,Jb)-\hat\beta(\hat Ja,\hat Jb)}\le10\eps_2\norm{\hat\beta}
 \norm a\norm b\le\tfrac\eta5(1+\delta)\norm{\beta_K}\norm a\norm b .
\]
With Corollary~\ref{cor:cv-model}(iii) this is (c).
\end{proof}

\begin{remark}[the order of the choices]\label{rem:cv-order}
In the proof of Theorem~\ref{thm:conversion-form} the block, $\beta_K$, $q$,
$\rho$,
$\eta$, $\delta$, $\eps$, and $c_0$ are given. Then $\eps_1$ is fixed by
\eqref{eq:cv-eps1}; then the weight $w$ by \eqref{eq:cv-weight}, with
$\eps_1$ in place of $\eta$; then $c$, together with the nodes; then
$\gamma$ by \eqref{eq:cv-gamma}; then $\gamma_0$ and $N$ by
\eqref{eq:cv-gamma0}. Every condition on $c$ holds for all sufficiently
large $c$, and $N$ is only bounded below. The spaces are finite-dimensional,
but the new block is very large:
$\dim E=N$, $\dim H=LN$, and
$\sqrt N\ge\frac{45}4\max\{\cond(X),c(3/2)^{c-1}\}/\gamma$.
\end{remark}

\section{The construction and the proof of the main theorem}
\label{sec:proof}

We now build a tower in the sense of Definition~\ref{def:tower}, together
with a balanced form on each of its blocks, and prove
Theorem~\ref{thm:main}. At the separation levels we use the grids
$\cG_\eps$ of Section~\ref{sec:gadget} with their row forms
(Section~\ref{sec:BM}), and at the conversion levels the conversion steps
of Theorem~\ref{thm:conversion-form}. The steps are available by now. What
remains to be done is to choose their parameters in an order in which no
choice is constrained by a later one (Table~\ref{tab:order} and
Lemma~\ref{lem:construction}), to check that the result is a tower
(Lemma~\ref{lem:tower}), and to apply Theorem~\ref{thm:towers} and
Lemma~\ref{lem:limitform}.

\subsection{The construction}\label{subsec:construction}
Recall that $0<\alpha<\frac12$ and $f(z)=(1-\alpha)+\alpha z$. Since
$(1-\alpha)/\alpha>1$, we can fix
\[
 \tau_0\in(0,1]\qquad\text{with}\qquad1+2\tau_0<(1-\alpha)/\alpha .
\]
Put $\tau_n=\tau_0/(n+1)$ and $\delta_n=2^{-n}$ for $n\ge0$. The set of all
polynomials $q\in\Qi[z]$ with $q(1)\ne0$ is countable. For
$n\equiv2\pmod3$ choose polynomials $q_n$ in this set such that every
element of the set equals $q_n$ for infinitely many $n$. Start with
\[
 (K_0,T_0,e_0)=(\C,0,1),\qquad\theta_0=1,\qquad\beta_0(a,b)=ab
 \quad(a,b\in\C).
\]
At level $n$ we are given the block $(K_n,T_n,e_n)$, of dimension $d_n$,
with its constants $\kappa_n$ and $\kappa_n'$ (Section~\ref{sec:forms}); a
bilinear form $\beta_n\ne0$ on $K_n$ which is balanced for $T_n$, with symbol
$\psi^{(n)}$ (Lemma~\ref{lem:hankel}(a)); the number $\theta_n\in(0,1]$; and
the smallest of the reach constants chosen so far,
\[
 \bar\mu_n=\min\bigl(\{1\}\cup\{\mu_{n_0+1}:0\le n_0<n,\
 n_0\equiv0\!\!\pmod3\}\bigr).
\]
Put
\[
 \rho_n=(1+\tau_n)^{1/d_n},\qquad
 B_n=\max\bigl\{1+\tau_n,\max_{0\le k<d_n}\norm{T_n^k}\bigr\}.
\]

\emph{Separation steps, $n\equiv0$ or $1\pmod3$.}
\begin{enumerate}[label=(S\arabic*),leftmargin=3.2em]
\item Choose $\lambda_n\ge2$ and then $\eta_{n+1}\in(0,\tau_0\,2^{-n-1}]$ such
 that the numbers
 \[
  \theta_{n+1}=\frac{2\theta_n}{\lambda_n},\qquad
  \varpi_n=\frac{3B_n+2}{\lambda_n}+\frac{\eta_{n+1}B_n}2,\qquad
  \nu_{n+1}=4\theta_n\bigl[(B_n+1)\varpi_n+\eta_{n+1}B_n\bigr]
 \]
 satisfy
 \begin{equation}\label{eq:budget}
  \nu_{n+1}\le2^{-n-3}\bar\mu_n,\qquad\text{and}\qquad
  6\theta_{n+1}\le2^{-n-4}\bar\mu_n\ \text{ if }n\equiv1\!\!\pmod3 .
 \end{equation}
 These are the conditions~\cite[(5.1)]{BCNR}.
\item Fix $u_n\in(0,1)$ and an integer $P_0^{(n)}\ge\max\{2d_n,d_n+2\}$ which
 satisfy the conditions imposed on $u$ and $P_0$ in
 Proposition~\ref{prop:gadget}, that
 is, \eqref{eq:u} and
 $M_0\le u_n^6\rho_n^{P_0^{(n)}-1}$, for the block $(K_n,T_n,e_n)$ and for
 $\tau=\tau_n$, $\eta=\eta_{n+1}$, $\lambda=\lambda_n$.
\item Choose an integer $P^{(n)}\ge P_0^{(n)}$, with $3d_nP^{(n)}>\deg
 q_{n+1}$ if $n\equiv1\pmod3$, so large that
 \begin{equation}\label{eq:S3}
  \frac{2d_n^2\bar w_n\bar\chi_n}{u_n^2\rho_n^{P^{(n)}-d_n+1}}\le
  \frac{\delta_n}2\norm{\beta_n},\quad\text{where }
  \bar\chi_n=\lambda_n^{d_n-1}\max_m\abs{\psi^{(n)}_m},\ \
  \bar w_n=\max\Bigl\{\kappa_n,\frac{1+\lambda_n}{u_n},u_n^{-2}\Bigr\}.
 \end{equation}
\item Choose $\eps_n\in(0,1]$ with
 \begin{equation}\label{eq:S4}
  \eps_n(u_n^3+1)\,d_nP^{(n)}\bar w_n^2\bar\chi_n\le\frac{\delta_n}2
  \norm{\beta_n}.
 \end{equation}
\item Let $(E,S,J_-e_n)$ be the block of the grid $\cG_{\eps_n}$ of
 Definition~\ref{def:gadget} built on $(K_n,T_n,e_n)$ with the parameters
 $\lambda_n$, $u_n$, $\rho_n$, $P^{(n)}$, and $\eps_n$. Put
 \[
  (K_{n+1},T_{n+1},e_{n+1})=(E,S,J_-e_n),\qquad
  V_n=\tfrac1{\sqrt2}(J_-+J_+),\qquad W_n^\pm=\sqrt2\,J_\pm^*,
 \]
 and let $\beta_{n+1}$ be the row form of $\cG_{\eps_n}$
 (Section~\ref{subsec:gadgetform}) built from $\beta_K=\beta_n$.
\item If $n\equiv0\pmod3$, let $\mu_{n+1}$ be a number $\mu$ as in
 Proposition~\ref{prop:gadget}(e) for $\theta'=\theta_{n+1}$.
\end{enumerate}

\emph{Conversion steps, $n\equiv2\pmod3$.}
\begin{enumerate}[label=(C\arabic*),leftmargin=3.2em]
\item Choose $\eta_{n+1}\in(0,\tau_0\,2^{-n-1}]$.
\item Apply Theorem~\ref{thm:conversion-form} to the block $(K_n,T_n,e_n)$
 with the form $\beta_K=\beta_n$, to the target $q=q_n$, and to
 \[
  \rho=\rho_n,\qquad\eta=\eta_{n+1},\qquad\delta=\delta_n,\qquad
  \eps=2^{-n-3},\qquad c_0=1 .
 \]
 It gives an integer $c\ge1$, a block $(E,S,v)$, an isometry
 $J\colon K_n\to E$, and a bilinear form $\beta$ on $E$. Put
 \begin{gather*}
  (K_{n+1},T_{n+1},e_{n+1})=(E,S,v),\qquad c_n=c,\qquad V_n=J,\qquad
  W_n^+=W_n^-=J^*,\\
  \theta_{n+1}=\theta_n,\qquad\nu_{n+1}=6\theta_n,\qquad\beta_{n+1}=\beta .
 \end{gather*}
\end{enumerate}

Table~\ref{tab:order} lists the choices of one cycle of three levels in
the order in which they are made, and shows on which earlier quantities
each of them depends. The separation steps follow the scheme
of~\cite[Section~5.b]{BCNR}, with the grid $\cG_{\eps_n}$ in place of the
grid of~\cite[Proposition~3.1]{BCNR}. Compared with~\cite[Table~3]{BCNR},
the bound $P_0^{(n)}\ge2d_n$ in (S2), the requirement \eqref{eq:S3} on
$P^{(n)}$, and the choice \eqref{eq:S4} of $\eps_n$ are new; they come from
the forms. The conversion
steps are not those of~\cite{BCNR}.

\begin{table}[htbp]\centering\small
\caption{The order of the choices in one cycle of three levels. The rows
of (C2) are the choices made inside the proof of
Theorem~\ref{thm:conversion-form}, in the order of
Remark~\ref{rem:cv-order}.}
\label{tab:order}
\begin{tabular}{@{}>{\raggedright\arraybackslash}p{0.05\textwidth}
>{\raggedright\arraybackslash}p{0.37\textwidth}
>{\raggedright\arraybackslash}p{0.19\textwidth}
>{\raggedright\arraybackslash}p{0.32\textwidth}@{}}
\toprule
&Quantity&Kind of condition&Depends on\\
\midrule
\multicolumn{4}{@{}l}{\emph{Before the construction:} $\alpha$, $\tau_0$,
$(\tau_n)$, $(\delta_n)$, the targets $(q_n)_{n\equiv2}$, $\beta_0$}\\
\midrule
\multicolumn{4}{@{}p{0.96\textwidth}}{\emph{Separation level, $n\equiv0$ or
$1$.} Given: $(K_n,T_n,e_n)$ with $d_n$, $\kappa_n$, $\kappa_n'$, $B_n$;
$\theta_n$; $\bar\mu_n$; $\beta_n$ with symbol $\psi^{(n)}$}\\
(S1)&$\lambda_n$&lower bound&$\theta_n$, $B_n$, $\bar\mu_n$\\
(S1)&$\eta_{n+1}$; then $\theta_{n+1}$, $\varpi_n$, $\nu_{n+1}$&upper
bound&$\lambda_n$, $\theta_n$, $B_n$, $\bar\mu_n$, $\tau_0$\\
(S2)&$u_n$&upper bound&$d_n$, $\tau_n$, $\lambda_n$, $\eta_{n+1}$, $B_n$,
$\kappa_n$, $\kappa_n'$\\
(S2)&$P_0^{(n)}$&lower bound&$u_n$, $d_n$, $\tau_n$, $\lambda_n$, $\kappa_n'$\\
(S3)&$P^{(n)}$&lower bounds&the above, $\psi^{(n)}$, $\norm{\beta_n}$,
$\delta_n$; $\deg q_{n+1}$ if $n\equiv1$\\
(S4)&$\eps_n$&upper bound&the above and $P^{(n)}$\\
(S5)&$(K_{n+1},T_{n+1},e_{n+1})$, $d_{n+1}=3d_nP^{(n)}$; $V_n$, $W_n^\pm$;
$\beta_{n+1}$&defined&all of the above\\
(S6)&$\mu_{n+1}$ (only if $n\equiv0$)&exists&the new block,
$\theta_{n+1}$\\
\midrule
\multicolumn{4}{@{}p{0.96\textwidth}}{\emph{Conversion level, $n\equiv2$.}
Given: $(K_n,T_n,e_n)$; $q_n$ with $\deg q_n<d_n$; $\theta_n$; $\beta_n$}\\
(C1)&$\eta_{n+1}$&upper bound&$\tau_0$\\
(C2)&$\eps_1$ of \eqref{eq:cv-eps1}&upper bound&$(K_n,T_n,e_n)$, $q_n$,
$\tau_n$, $\eta_{n+1}$\\
(C2)&the weight $w$&upper bound&the above\\
(C2)&$c_n$, with the nodes&lower bounds on $c_n$&the above, $\beta_n$,
$\delta_n$\\
(C2)&$\gamma$; then $\gamma_0$ and $N$&defined; lower bound on $N$&the
above\\
(C2)&$(K_{n+1},T_{n+1},e_{n+1})$; $V_n$, $W_n^\pm$; $\beta_{n+1}$;
$d_{n+1}=N\ge\max\{d_n,c_n\}$; $\theta_{n+1}$, $\nu_{n+1}$&defined&all of the
above\\
\bottomrule
\end{tabular}
\end{table}

\begin{lemma}\label{lem:construction}
The choices \textup{(S1)--(S6)} and \textup{(C1)}, \textup{(C2)} can be
made in the order listed, at every level. For every $n\ge0$:
\begin{enumerate}[label=\textup{(\alph*)}]
\item $\beta_n$ is balanced for $T_n$, and
 $\frac{23}{28}\le\norm{\beta_n}\le\prod_{j<n}(1+2^{-j})<5$.
\item If $n\equiv0$ or $1\pmod3$, then
 $\beta_{n+1}(V_na,V_nb)=\beta_n(a,b)$ for all $a,b\in K_n$. If
 $n\equiv2\pmod3$, then
 \[
  \abs{\beta_{n+1}(V_na,V_nb)-\beta_n(a,b)}\le
  \bigl(2^{-n-3}+\eta_{n+1}\bigr)\norm a\norm b\qquad(a,b\in K_n).
 \]
\end{enumerate}
Moreover,
\begin{equation}\label{eq:formsum}
 \sum_{n\equiv2\ (\mathrm{mod}\ 3)}\bigl(2^{-n-3}+\eta_{n+1}\bigr)
 \le\frac5{28}.
\end{equation}
\end{lemma}

\begin{proof}
\emph{Two numbers.} Whatever the choices are, $\eta_{n+1}\le2^{-n-1}$, so
the term with index $n$ in \eqref{eq:formsum} is at most
$\frac58\cdot2^{-n}$; and $\sum_{k\ge0}2^{-(3k+2)}=\frac27$. This gives
\eqref{eq:formsum}. Next, $\prod_{j\ge3}(1+2^{-j})\le
\exp\bigl(\sum_{j\ge3}2^{-j}\bigr)=\exp(\frac14)<\frac43$, since
$\exp(1)<3<\frac{256}{81}=(\frac43)^4$. Hence
\[
 \prod_{j\ge0}(1+2^{-j})\le2\cdot\frac32\cdot\frac54\cdot\exp(\tfrac14)<5 .
\]

\emph{Induction.} We show by induction on $n$ that the levels below $n$ can
be carried out, that (a) holds for $n$, and that (b) holds for every level
below $n$. For $n=0$ nothing has to be chosen; $\beta_0$ is balanced for
$T_0=0$, and $\norm{\beta_0}=1$. Suppose that the claim holds for some
$n\ge0$. Then $\beta_n\ne0$, and $\beta_n$ is the Hankel form with symbol
$\psi^{(n)}_m=\beta_n(e_n,T_n^me_n)$, by Lemma~\ref{lem:hankel}(a).

\emph{A separation level.} Let $n\equiv0$ or $1\pmod3$. In (S1), the
numbers $\nu_{n+1}$ and $6\theta_{n+1}$ become arbitrarily small if first
$\lambda_n$ is taken large and then $\eta_{n+1}$ small, and
$\bar\mu_n>0$; so \eqref{eq:budget} can be achieved. In (S2), the
conditions \eqref{eq:u} are upper bounds for $u_n>0$, and
$M_0\le u_n^6\rho_n^{P_0^{(n)}-1}$ holds for all large $P_0^{(n)}$, because
$\rho_n>1$. In (S3), the left-hand side of \eqref{eq:S3} tends to $0$ as
$P^{(n)}\to\infty$,
again because $\rho_n>1$, while the right-hand side is positive. Condition
\eqref{eq:S4} is an upper bound for $\eps_n>0$. Proposition~\ref{prop:gadget}
holds for every $P\ge P_0^{(n)}$ and every $\eps\in(0,1]$, so the grid
$\cG_{\eps_n}$ of (S5) has the properties (a)--(f) stated there; in
particular (S6) is possible. The triple $(K_{n+1},T_{n+1},e_{n+1})$ is a
block, with $\norm{J_-e_n}=\norm{e_n}=1$. The ranges of the isometries $J_-$
and $J_+$ are orthogonal, since they are spanned by disjoint sets of
coordinates; so
$\norm{V_na}^2=\frac12\bigl(\norm{J_-a}^2+\norm{J_+a}^2\bigr)=\norm a^2$ for
$a\in K_n$, that is, $V_n$ is an isometry.

Since $P^{(n)}\ge P_0^{(n)}\ge2d_n$, the results of
Section~\ref{subsec:gadgetform} apply
with $\beta_K=\beta_n$ and $\psi=\psi^{(n)}$. The row form $\beta_{n+1}$ is
a Hankel form on the block $(K_{n+1},T_{n+1},e_{n+1})$, so it is balanced
for $T_{n+1}$ (Lemma~\ref{lem:hankel}(b)). By
Lemma~\ref{lem:gadgetcompat}, $\beta_{n+1}(V_na,V_nb)=\beta_n(a,b)$ for all
$a,b\in K_n$, which is (b) for the level $n$. By
Proposition~\ref{prop:gadgetform}, \eqref{eq:S3}, and \eqref{eq:S4},
\[
 \norm{\beta_{n+1}}\le\norm{\beta_n}+\frac{\delta_n}2\norm{\beta_n}
 +\frac{\delta_n}2\norm{\beta_n}=(1+\delta_n)\norm{\beta_n}.
\]

\emph{A conversion level.} Let $n\equiv2\pmod3$. Nothing restricts the
choice in (C1). Theorem~\ref{thm:conversion-form} applies in (C2), because
$\beta_n$ is balanced for $T_n$, $q_n(1)\ne0$, $\rho_n>1$,
$\eta_{n+1}\in(0,1]$, and $\delta_n$ and $2^{-n-3}$ are positive. By
part~(b) of that
theorem, $\beta_{n+1}$ is balanced for $T_{n+1}$ and
$\norm{\beta_{n+1}}\le(1+\delta_n)\norm{\beta_n}$. By part~(c) and by (a)
for $n$,
\[
 \abs{\beta_{n+1}(V_na,V_nb)-\beta_n(a,b)}\le\Bigl(2^{-n-3}
 +\frac{\eta_{n+1}}5(1+\delta_n)\norm{\beta_n}\Bigr)\norm a\norm b
 \le\bigl(2^{-n-3}+\eta_{n+1}\bigr)\norm a\norm b ,
\]
since $(1+\delta_n)\norm{\beta_n}\le\prod_{j\le n}(1+2^{-j})<5$. This is
(b) for the level $n$.

\emph{The norm of $\beta_{n+1}$.} In both cases
$\norm{\beta_{n+1}}\le(1+\delta_n)\norm{\beta_n}\le
\prod_{j\le n}(1+2^{-j})<5$. For the lower bound let
$x_j=V_{j-1}\cdots V_0\,1\in K_j$ for $0\le j\le n+1$ (so $x_0=1$). These
are unit vectors, because the $V_j$ are isometries (at a conversion level
$V_j=J$ is an isometry by Theorem~\ref{thm:conversion-form}), and
$x_{j+1}=V_jx_j$.
By (b) for the levels $0,\dots,n$ and by \eqref{eq:formsum},
\[
 \abs{\beta_{n+1}(x_{n+1},x_{n+1})-1}
 \le\sum_{j=0}^n\abs{\beta_{j+1}(V_jx_j,V_jx_j)-\beta_j(x_j,x_j)}
 \le\frac5{28}.
\]
Hence $\norm{\beta_{n+1}}\ge\abs{\beta_{n+1}(x_{n+1},x_{n+1})}\ge
\frac{23}{28}$. This completes the induction.

\emph{The order of the choices.} Every condition imposed on a quantity is
in terms of the data of the current level and of quantities chosen before
it (Table~\ref{tab:order}). The conditions on $P^{(n)}$ and on $c_n$ are lower
bounds, and nothing chosen later bounds $P^{(n)}$ or $c_n$ from above or
$\eps_n$ from below: Proposition~\ref{prop:gadget} holds for every
$P\ge P_0^{(n)}$ and every $\eps\in(0,1]$, with $u_n$, $P_0^{(n)}$, and the
bounds in its parts (b)--(d) independent of $P$ and $\eps$, and every
condition on $c$ in the proof of Theorem~\ref{thm:conversion-form} holds for
all sufficiently large $c$ (Remark~\ref{rem:cv-order}). None of $P^{(n)}$,
$\eps_n$, and $c_n$ enters \eqref{eq:budget}. These numbers affect later
levels only through the block $(K_{n+1},T_{n+1},e_{n+1})$ and the form
$\beta_{n+1}$, which are given data at the level $n+1$. The reach constant
$\mu_{n+1}$, which depends on $P^{(n)}$ and $\eps_n$, is fixed after them,
and it enters only the conditions \eqref{eq:budget} at later separation
levels, through the numbers $\bar\mu_j$, $j>n$. So there is no circularity.
Some of the data are very large. For instance, after a separation step the
chain vector $h_{2d_nP^{(n)}}=s_0J_0e_n$ of the new block has norm
$\eps_nu_n^6$, so its coordinate functional has norm at least
$(\eps_nu_n^6)^{-1}$, and $\kappa_{n+1}\ge(\eps_nu_n^6)^{-1}$. But
$\kappa_{n+1}$, $\kappa_{n+1}'$, $B_{n+1}$, and $\psi^{(n+1)}$ are data of the
level $n+1$.
\end{proof}

\begin{lemma}\label{lem:tower}
The blocks $(K_n,T_n,e_n)$, the isometries $V_n$, the operators $W_n^\pm$,
the numbers $\tau_n$, $\eta_{n+1}$, $\theta_n$, $\nu_{n+1}$, and
$\mu_{n+1}$, the polynomials $q_n$, and the integers $c_n$ of
Section~\textup{\ref{subsec:construction}} form a tower in the sense of
Definition~\textup{\ref{def:tower}}.
\end{lemma}

\begin{proof}
\emph{The data.} The blocks start with $(\C,0,1)$. The sequence $(\tau_n)$
is nonincreasing and lies in $(0,1]$, and
$0<\eta_{n+1}\le\tau_0\,2^{-n-1}\le2^{-n-1}$. We have $\theta_0=1$ and
$0<\theta_{n+1}\le\theta_n$ for every $n$, because $\lambda_n\ge2$ at the
separation levels and $\theta_{n+1}=\theta_n$ at the conversion levels; so
$\theta_n\in(0,1]$. The numbers $\nu_{n+1}$ and $\mu_{n+1}$ are positive.
At a separation level, $V_n$ is an isometry and $W_n^\pm V_n=I$: the ranges
of the isometries $J_-$ and $J_+$ are orthogonal, so that
$J_\pm^*J_\pm=I$ and $J_\pm^*J_\mp=0$. At a separation level
$d_{n+1}=3d_nP^{(n)}$. At a conversion level $n$, the level $n-1$ is a
separation level with $n-1\equiv1\pmod3$, and (S3) at that level gives
$\deg q_n<3d_{n-1}P^{(n-1)}=d_n$; moreover $c_n\ge1$.

\emph{The conversion levels.} Let $n\equiv2\pmod3$. By
Theorem~\ref{thm:conversion-form}(a), the block $(K_{n+1},T_{n+1},e_{n+1})$,
the isometry $V_n$, and the integer $c_n$ form a conversion step for
$(K_n,T_n,e_n)$ with
target $q_n$ and parameters $\bigl((1+\tau_n)^{1/d_n},\eta_{n+1}\bigr)$,
and $c_n\le d_{n+1}$. Since $\deg q_n<d_n$ and
$\tau_n,\eta_{n+1},\theta_n\in(0,1]$, Lemma~\ref{lem:convlevel} shows that
$d_{n+1}\ge\max\{d_n,c_n\}$ and that (H1), (H3), the first sentence of
(H4), and (H6) hold at the level $n$. (H5) asks nothing at this level.

\emph{The separation levels.} Let $n\equiv0$ or $1\pmod3$, and write
$(K,t,e)=(K_n,T_n,e_n)$, $S=T_{n+1}$, $V=V_n$, and $D$ for the comparison
operator of the grid $\cG_{\eps_n}$. We use
Proposition~\ref{prop:gadget} with $\tau=\tau_n$, $\eta=\eta_{n+1}$,
$\lambda=\lambda_n$; then $\rho=\rho_n$ and $B=B_n$.

(H1) By Proposition~\ref{prop:gadget}(a), the subspaces $J_\pm K$ reduce
$D$ and $DJ_\pm=J_\pm t$. Hence $J_\pm^*D^*J_\pm=t^*$, and since
$D^*J_\pm K\subseteq J_\pm K$, also $D^*J_\pm=J_\pm t^*$. So $DV=Vt$ and
$D^*V=Vt^*$, and therefore $p(D)V=Vp(t)$ and $p(D)^*V=Vp(t)^*$ for every
polynomial $p$. For polynomials $p$ of degree at most $d_n$ we get, from
\eqref{eq:lowdiff} and \eqref{eq:lownorm}
(Proposition~\ref{prop:gadget}(b)),
\begin{align*}
 \norm{p(S)V-Vp(t)}&=\norm{(p(S)-p(D))V}\le\eta_{n+1}\one p,\\
 \norm{p(S)^*V-Vp(t)^*}&=\norm{(p(S)-p(D))^*V}\le\eta_{n+1}\one p,\\
 \norm{p(S)}&\le\max\{\norm{p(t)},(1+\tau_n)\one p\}+\eta_{n+1}\one p .
\end{align*}

(H3) $W_n^\pm V_n=I$ was shown above. For $v\in K_{n+1}$,
$\frac12\bigl(\norm{W_n^+v}^2+\norm{W_n^-v}^2\bigr)=\norm{J_+^*v}^2
+\norm{J_-^*v}^2\le\norm v^2$, because $J_+J_+^*$ and $J_-J_-^*$ are the
orthogonal projections onto two orthogonal subspaces.

(H4), first sentence. Let $p_+,p_-\in\cT_n$. Then
$\frac12\sum_\pm(W_n^\pm)^*p_\pm(t)W_n^\pm=\sum_\pm J_\pm p_\pm(t)J_\pm^*$.
Proposition~\ref{prop:gadget}(d) with $\theta=\theta_n$ gives
$g\in z^2\C[z]$ of degree less than $3d_nP^{(n)}=d_{n+1}$ with
$\one g\le2\theta_n/\lambda_n=\theta_{n+1}$ and $\norm{g(S)}\le1$, that is,
$g\in\cT_{n+1}$, such that
\[
 \Bigl\lVert g(S)-\sum_\pm J_\pm p_\pm(t)J_\pm^*\Bigr\rVert
 \le4\theta_n\bigl[(B_n+1)\varpi_n+\eta_{n+1}B_n\bigr]=\nu_{n+1}.
\]

(H5) Let $n\equiv0\pmod3$. Since $W_n^\pm=\sqrt2\,J_\pm^*$, this is
Proposition~\ref{prop:gadget}(e) with $\theta'=\theta_{n+1}$ and
$\mu=\mu_{n+1}$; the polynomial obtained there lies in $\cT_{n+1}$.

(H6) asks nothing at a separation level.

\emph{The remaining conditions.} (H2): $d_{n+1}=3d_nP^{(n)}\ge3d_n$ at the
separation levels and $d_{n+1}\ge d_n$ at the conversion levels; so the
sequence $(d_n)$ is nondecreasing and tends to infinity. (H4), second
sentence: at a separation level, $\nu_{n+1}\le2^{-n-3}\bar\mu_n$ by
\eqref{eq:budget}. At a conversion level $n$, the second condition in
\eqref{eq:budget} at the level $n-1$ gives
$\nu_{n+1}=6\theta_n\le2^{-n-3}\bar\mu_{n-1}$, and
$\bar\mu_n=\bar\mu_{n-1}$, because no reach constant is chosen at the level
$n-1\equiv1\pmod3$. Thus $\nu_j\le2^{-j-2}\bar\mu_{j-1}$ for all $j\ge1$.
If $n_0\equiv0\pmod3$ and $j\ge n_0+2$, then $\bar\mu_{j-1}\le\mu_{n_0+1}$.
Therefore
\[
 \sum_{j\ge n_0+2}\nu_j\le\mu_{n_0+1}\sum_{j\ge n_0+2}2^{-j-2}
 =2^{-n_0-3}\mu_{n_0+1}\le\frac{\mu_{n_0+1}}4 .\qedhere
\]
\end{proof}

\subsection{Proof of the main theorem}\label{subsec:proofmain}

\begin{proof}[Proof of Theorem~\textup{\ref{thm:main}}]
Let $T$ be the limit operator of the tower of
Section~\ref{subsec:construction} (Lemma~\ref{lem:tower},
Theorem~\ref{thm:towers}(a)), and let $R=f(T)=(1-\alpha)I+\alpha T$. By
Theorem~\ref{thm:towers}(a),
\[
 \norm T\le1+\tau_0+\tilde\eta_0\le1+\tau_0+\tau_0\sum_{j\ge1}2^{-j}
 =1+2\tau_0 .
\]
Hence $\norm T\le3$ and $\norm T<(1-\alpha)/\alpha$.

(i) $R=(1-\alpha)\bigl(I+\frac\alpha{1-\alpha}T\bigr)$ and
$\norm{\frac\alpha{1-\alpha}T}<1$, so $R$ is invertible.

(ii) Every $q\in\Qi[z]$ with $q(1)\ne0$ equals $q_n$ for infinitely many
$n$. By Theorem~\ref{thm:towers}(d), every nonzero vector of $\ell^2$ is
hypercyclic for $f(T)=R$ and for $f(T)^*=(1-\alpha)I+\alpha T^*=R^*$.

(iii) We apply Lemma~\ref{lem:limitform} with $H=\ell^2$, with the spaces
$K_n$, the operators $T_n$, and the isometries $V_n$ of the tower, with the
embeddings $\iota_n$ of Section~\ref{subsec:limit}, and with the forms
$\beta_n$. Its hypotheses hold: $\iota_{n+1}V_n=\iota_n$ and
$\bigcup_n\iota_nK_n$ is dense in $\ell^2$, by \eqref{eq:tw-iota} and the
lines after it; $\iota_nT_n\iota_n^*\to T$ strongly by
Theorem~\ref{thm:towers}(a); and by Lemma~\ref{lem:construction} the forms
$\beta_n$ are balanced for $T_n$,
$\sup_n\norm{\beta_n}\le5$, and \eqref{eq:almostcompat} holds with the
numbers $0$ at the separation levels and $2^{-n-3}+\eta_{n+1}$ at the
conversion levels in place of $\eps_n$; their sum is at most
$\frac5{28}$. So there is a bounded bilinear form $\beta$ on $\ell^2$,
balanced for $T$, with $\norm\beta\le5$ and, by \eqref{eq:limitform} for
$n=0$,
\[
 \abs{\beta(\iota_01,\iota_01)-1}\le\frac5{28}.
\]
In particular $\beta\ne0$. A form which is balanced for $T$ is balanced for
every polynomial in $T$ (Definition~\ref{def:balanced}), hence for $R$.

\emph{The consequences.} By Lemma~\ref{lem:balanced}(a) and (b),
$R\oplus R$ has no cyclic vector and $R$ is not weakly mixing. By
Lemma~\ref{lem:balanced}(c), $\beta$ is balanced for $R^{-1}$ as well, so
the same holds for $R^{-1}$. An operator $A$ which satisfies the
Hypercyclicity Criterion has the property that $A\oplus A$ is
hypercyclic~\cite[Theorem~2.3]{BesPeris1999}; so neither $R$ nor $R^{-1}$
satisfies it.
Finally, let $U\subseteq\ell^2$ be a nonempty open set and $x\ne0$. By
(ii) there is $n\ge0$ with $R^nx\in U$, that is, $x\in(R^{-1})^n(U)$. So
$R^{-1}$ is strongly hypercyclic.
\end{proof}

\begin{remark}\label{rem:inverse}
The operator $R$ of Theorem~\ref{thm:main} is not strongly hypercyclic.
Indeed, let $h_n\in K_n$ be a unit vector with $T_nh_n=0$. By
\eqref{eq:tw-transfer} for the polynomial $z$,
$\norm{T\iota_nh_n}\le\tilde\eta_n\le2^{-n}$. So $T$ is not bounded below,
and $R-(1-\alpha)I=\alpha T$ is not invertible. Hence $1-\alpha$ belongs to
the spectrum of $R$, and $(1-\alpha)^{-1}$ to that of $R^{-1}$. The spectral
radius of $R^{-1}$ is therefore larger than $1$, and so some nonzero vector
is not hypercyclic for
$R^{-1}$~\cite[Theorem~2.1]{JungKoPearcy2005}. By the
equivalence~\cite[Proposition~6]{AnsariKhaniRobatiHedayatian2018}, $R$ is
not strongly hypercyclic.
\end{remark}

\appendix
\section{The operators of \texorpdfstring{\cite{BCNR}}{[BCNR]} are weakly
mixing}\label{app:bcnr}

This appendix is not used in the proof of Theorem~\ref{thm:main}. It shows
that the hypercyclic limit operators of the towers of~\cite{BCNR} satisfy the
Hypercyclicity Criterion (Corollary~\ref{cor:bw-HC}); so these operators
do not answer~\cite[Question~11.1]{Grivaux2019}, whatever the parameters of
the construction. The reason is an identity in the separation grid with two
groups (Lemma~\ref{lem:bw-skew}), which rests on $S^{dP}J_+=0$ and fails in
the grid $\cG_\eps$ (Remark~\ref{rem:thirdcopy}).

\subsection{Setting and statement}\label{subsec:bw-setting}
In this appendix a \emph{tower} is given by the data of
Definition~\ref{def:tower}, without the polynomials $q_n$ and the integers
$c_n$, and is required to satisfy (H1)--(H5) only; the polynomial $f$ plays
no role. Parts (a) and (b) of Theorem~\ref{thm:towers} and their proofs use
only (H1)--(H5). So such a tower has a limit operator $T$ on $\ell^2$, the
isometries $\iota_n$ satisfy \eqref{eq:tw-iota}, the statements
\eqref{eq:tw-polylimit} and \eqref{eq:tw-norm} hold, and every nonzero
vector is cyclic for $T$. We consider towers with two further properties.
\begin{enumerate}[label=(B\arabic*),leftmargin=3.2em]
\item \emph{Separation levels.} For every $n\equiv0,1\pmod3$ there are
 $\lambda_n\ge2$, $u_n\in(0,1)$, and an integer $P^{(n)}\ge d_n+2$ such that
 $(K_{n+1},T_{n+1},e_{n+1})$ is the block of a $2$-group grid over
 $(K_n,T_n,e_n)$ with parameters $(\lambda_n,u_n)$
 (Definition~\ref{def:multigroup}), with the groups labeled $-,+$ (in this
 order), row length $P^{(n)}$, $\rho=(1+\tau_n)^{1/d_n}$, and
 \[
  c_-=-\lambda_n,\qquad c_+=+\lambda_n,\qquad s_+=u_n^3,
 \]
 for which \eqref{eq:mg-u} holds with $G=2$, $\tau=\tau_n$,
 $\eta=\eta_{n+1}$, and the constants of Lemma~\ref{lem:multigroup} for the
 block $(K_n,T_n,e_n)$; and $V_n=(J_-+J_+)/\sqrt2$.
\item \emph{Conversion levels.} For every $n\equiv2\pmod3$ we have
 $e_{n+1}=V_ne_n$ and $T_{n+1}^iV_ne_n=V_nT_n^ie_n$ for $0\le i<d_n$.
\end{enumerate}
The grid in (B1) is that of~\cite[Proposition~3.1, Step~1]{BCNR}, with the
choice of $u$ and $P$ made in Step~2 of that proof. Condition (B2) holds
whenever the step is given by a grid of Section~\ref{subsec:grids} and
$V_n$ is the isometry of the copy head of row~$0$, because then
$h_{0,i}=V_nT_n^ie_n$ for $i<d_n$.

\emph{Notation.} At a separation level $n$ we write
$J_-^{(n)}$ and $J_+^{(n)}$ for the isometries $J_-$ and $J_+$ of the two copy
heads, $\phi_{r,i}$ for the coordinates of the grid, $\rho_n$ for its
number $\rho$, and
\[
 N_n=d_nP^{(n)},\qquad\text{so that }d_{n+1}=2N_n;\qquad
 g_n(z)=-\lambda_n^{-1}z^{P^{(n)}-1}+u_n^{-3}z^{N_n}.
\]
For every level $n$ let $\kappa_n$ be the constant $\kappa$ of the block
$(K_n,T_n,e_n)$, $B_n=\max\{1+\tau_n,\max_{k<d_n}\norm{T_n^k}\}$, and
$e^{(n)}_i=T_n^ie_n$ ($i<d_n$) the cyclic basis of $K_n$, that is, the chain
of the block (Section~\ref{sec:forms}); and let
$U_n\colon K_n\to K_{n+1}$ be $J_-^{(n)}$ at a separation level and $V_n$ at
a conversion level. For a vector $a$ of a block $(K,t,e)$ we write
$\supp a\subseteq[0,s)$ if $\xi_i(a)=0$ for $i\ge s$, and
\[
 \abs a_\xi=\Bigl(\sum_{i\ge1}\abs{\xi_i(a)}^2\Bigr)^{1/2};
\]
note that $\ran t=\spn\{t^ie:i\ge1\}=\ker\xi_0$.

\begin{theorem}\label{thm:bw-witness}
Let $T$ be the limit operator of a tower with \textup{(B1)}
and~\textup{(B2)}. Let $n_0\equiv0\pmod3$ with $n_0\ge3$, let
$a_0\in\ran T_{n_0}$ be a unit vector, and $x_0=\iota_{n_0}a_0$. Let
$k\ge1$, let $n_1\equiv0\pmod3$ with $n_1\ge n_0+3$, and put
$n_j=n_1+3(j-1)$ for $1\le j\le k$ and $\Pi=g_{n_1}g_{n_2}\cdots g_{n_k}$.
Then there is a vector $w\in\ell^2$ with
\[
 \norm w=2^{-k/2},\qquad
 \norm{\Pi(T)x_0-w}\le5\,u_{n_1-3}^6\abs{a_0}_\xi,\qquad
 \norm{\Pi(T)w-x_0}\le3\,u_{n_1-3}^6\abs{a_0}_\xi .
\]
Moreover $u_n\to0$ as $n\to\infty$ along the separation levels. Hence for
every $\eps>0$ there are a polynomial $\Pi$ and a vector $w$ with
$\norm{\Pi(T)x_0}<\eps$, $\norm w<\eps$, and
$\norm{\Pi(T)w-x_0}<\eps$.
\end{theorem}

\begin{corollary}\label{cor:bw-HC}
Let $T$ be the limit operator of a tower with \textup{(B1)}
and~\textup{(B2)}, and suppose that $T$ is hypercyclic. Then $T$ satisfies
the Hypercyclicity Criterion; equivalently, $T\oplus T$ is hypercyclic. In
particular, every operator on $\ell^2$ obtained in the proof
of~\cite[Theorem~A]{BCNR} satisfies the Hypercyclicity Criterion.
\end{corollary}

\begin{proof}
For $n_0=3$ the vector $x_0$ of Theorem~\ref{thm:bw-witness} exists, since
$d_{n_0}\ge2$ (see the paragraph before Lemma~\ref{lem:bw-coord}), and it
is cyclic for $T$ by Theorem~\ref{thm:towers}(b).
Theorem~\ref{thm:bw-witness} gives polynomials $\Pi_i$ and vectors $w_i$
with $\Pi_i(T)x_0\to0$, $w_i\to0$, and $\Pi_i(T)w_i\to x_0$ as
$i\to\infty$.
By~\cite[Proposition~11.4]{Grivaux2019}, a hypercyclic operator with a cyclic
vector $x_0$ and such sequences satisfies the Hypercyclicity Criterion; the
equivalence is~\cite[Theorem~2.3]{BesPeris1999}.

\emph{The towers of~\cite{BCNR}.} Here we use~\cite{BCNR}. The towers
of~\cite[Section~5.b]{BCNR} satisfy (H1)--(H5),
by~\cite[(5.2), (5.3), and Lemma~5.2]{BCNR} (see the discussion after
Definition~\ref{def:tower}). At the levels $n\equiv0,1\pmod3$ they are
built with the grid of~\cite[Proposition~3.1, Step~1]{BCNR} and the
parameters of Step~2 of its proof; the constants $C_1$, $C_2$, and $M_0$ and
the conditions on $u$ and $P$ there are those of
Lemma~\ref{lem:multigroup} with $G=2$. This is (B1). At the levels
$n\equiv2\pmod3$ they are built with the grid
of~\cite[Propositions~4.1 and~4.2]{BCNR}, in which $V_n$ is the isometry of
the copy head of row~$0$; this gives (B2). Finally, for the towers in the
proof of~\cite[Theorem~A]{BCNR} every nonzero vector is hypercyclic for the
limit operator.
\end{proof}

We do not know whether $T^*\oplus T^*$ is hypercyclic for the operators
of~\cite{BCNR}.

\subsection{Consequences of \textup{(B1)} and \textup{(B2)}}
At a separation level $n$, condition \eqref{eq:mg-u} with $G=2$ reads
$(4d_n-1)C_1u_n\le\eta_{n+1}/(2(d_n+1)B_n^2)$, $C_2u_n\le1$, and
$M_0\le u_n^6\rho_n^{P^{(n)}-1}$, where $C_1\ge\kappa_n\ge1$ (note that
$\xi_0(e_n)=1$ and $\norm{e_n}=1$), $B_n\ge1$, $\eta_{n+1}\le1$, and
$M_0\ge1$. Hence
\begin{equation}\label{eq:bw-scales}
 \rho_n^{d_n}\le2,\qquad u_n\kappa_n\le\tfrac1{12},\qquad
 u_n\le\tfrac1{12},\qquad u_n\kappa_nB_n^2\le\tfrac1{42}\ \
 \text{if }d_n\ge2,\qquad P^{(n)}>21\,d_n .
\end{equation}
For the last inequality, $\rho_n^{P^{(n)}-1}\ge u_n^{-6}\ge12^6>2^{21}\ge
\rho_n^{21d_n}$. Since $d_1=2P^{(0)}\ge6$, (H2) gives $d_n\ge2$ for $n\ge1$.

\begin{lemma}\label{lem:bw-coord}
For every tower with \textup{(B1)} and \textup{(B2)} the following hold.
\begin{enumerate}[label=\textup{(\alph*)}]
\item At every level, $U_ne^{(n)}_i=e^{(n+1)}_i$ for $i<d_n$.
\item At a separation level,
 $J_+^{(n)}e^{(n)}_i=u_n^{-3}e^{(n+1)}_{N_n+i}$ for $i<d_n$.
\item At a separation level, for $d_n\le i<P^{(n)}$,
 $e^{(n+1)}_i=u_n^2\rho_n^i\phi_{0,i}$ and
 $e^{(n+1)}_{N_n+i}=u_n^5\rho_n^i\phi_{d_n,i}$.
\item $U_n$ and $V_n$ map $\ran T_n$ into $\ran T_{n+1}$. If
 $\supp a\subseteq[0,s)$, then $\supp U_na\subseteq[0,s)$ and, at a
 separation level, $\supp V_na\subseteq[0,N_n+s)$.
\item $\abs{U_na}_\xi=\abs a_\xi$ for $a\in K_n$, and at a separation level
 $\abs{V_na}_\xi\le u_n^{-3}\abs a_\xi$ for $a\in\ran T_n$.
\end{enumerate}
\end{lemma}

\begin{proof}
At a separation level the cyclic basis of $K_{n+1}$ is the chain basis of
the grid, $e^{(n+1)}_{rP^{(n)}+i}=h_{r,i}$. So (a), (b), and (c) are the first
and the third line of \eqref{eq:gadget} for the rows $0$ and $d_n$, with
$s_-=1$, $s_+=u_n^3$, $\gamma_-=u_n^2$, and $\gamma_+=u_n^5$. At a
conversion level (a) is (B2). By (a) and (b), at a separation level $V_n$
maps the vector with coefficients $(a_i)_{i<d_n}$ in the cyclic basis to the
vector with the coefficients $a_i/\sqrt2$ at the indices $i$ and
$u_n^{-3}a_i/\sqrt2$ at the indices $N_n+i$; this gives (d) and (e), since
$\frac12(1+u_n^{-6})\le u_n^{-6}$.
\end{proof}

\subsection{An identity in the separation grid with two groups}

\begin{lemma}\label{lem:bw-skew}
Let $(K,t,e)$ be a block of dimension $d\ge2$, and consider a $2$-group
grid with parameters $(\lambda,u)$, with the groups labeled $-,+$ (in this
order) and $c_-=-\lambda$, $c_+=+\lambda$, $s_+=u^3$. Write
$V=(J_-+J_+)/\sqrt2$ and $g(z)=-\lambda^{-1}z^{P-1}+u^{-3}z^{dP}$, and for
$a\in K$ put
\[
 \vartheta_-(a)=\sum_{k=1}^{d-1}\xi_k(a)\phi_{1,k-1},\qquad
 \vartheta_+(a)=\sum_{k=1}^{d-1}\xi_k(a)\phi_{d+1,k-1};
\]
these are orthogonal vectors of norm $\abs a_\xi$. Then, for every
$a\in\ran t$,
\begin{align*}
 g(S)J_-a&=\sqrt2\,Va-\tfrac u\lambda\,\vartheta_-(a),\qquad
 g(S)J_+a=-J_+a-\tfrac u\lambda\,\vartheta_+(a),\\
 g(S)Va&=\tfrac1{\sqrt2}\,J_-a-\tfrac{u}{\sqrt2\,\lambda}
 \bigl(\vartheta_-(a)+\vartheta_+(a)\bigr).
\end{align*}
Consequently
$\norm{g(S)J_-a-\sqrt2\,Va}=\norm{g(S)Va-\frac1{\sqrt2}J_-a}
=\frac u\lambda\abs a_\xi$.
\end{lemma}

Thus $g(S)$ exchanges $J_-a$ and $Va$ up to the factors $\sqrt2$ and
$1/\sqrt2$, with an error of order $u$.

\begin{proof}
Let $1\le k<d$. The second line of \eqref{eq:gadget}, with $j=1$ and
$i=k-1$, gives
$S^{P-1}h_{0,k}=h_{1,k-1}=-\lambda h_{0,k}+u\phi_{1,k-1}$ and
$S^{P-1}h_{d,k}=h_{d+1,k-1}=\lambda h_{d,k}+u^4\phi_{d+1,k-1}$. Moreover
$S^{dP}h_{0,k}=h_{d,k}$, and $S^{dP}h_{d,k}=0$ because the chain ends after
the row $2d-1$. So
\[
 g(S)h_{0,k}=h_{0,k}-\tfrac u\lambda\,\phi_{1,k-1}+u^{-3}h_{d,k},\qquad
 g(S)h_{d,k}=-h_{d,k}-\tfrac{u^4}\lambda\,\phi_{d+1,k-1}.
\]
Since $\xi_0(a)=0$, the first line of \eqref{eq:gadget} gives
$J_-a=\sum_{k=1}^{d-1}\xi_k(a)h_{0,k}$ and
$J_+a=u^{-3}\sum_{k=1}^{d-1}\xi_k(a)h_{d,k}$. Multiply the two identities by
$\xi_k(a)$ and by $u^{-3}\xi_k(a)$, respectively, and sum over $k$. This
gives the first two assertions, because $J_-a+J_+a=\sqrt2\,Va$. The third is
the sum of the first two, divided by $\sqrt2$. The norms follow from
$\vartheta_-(a)\perp\vartheta_+(a)$.
\end{proof}

\subsection{The scales decrease rapidly}

\begin{lemma}\label{lem:bw-hier}
Let $n$ be a separation level and $m>n$. Then
$\kappa_m\ge\frac12u_n^{-5}$. Consequently, if $m>n$ is a separation
level, then
\[
 u_m\le\tfrac16\,u_n^5\qquad\text{and}\qquad u_mB_m^2\le\tfrac1{21}\,u_n^5 .
\]
In particular $u_n\to0$ along the separation levels.
\end{lemma}

\begin{proof}
By Lemma~\ref{lem:bw-coord}(c) with $i=d_n<P^{(n)}$ and \eqref{eq:bw-scales},
$\norm{e^{(n+1)}_{N_n+d_n}}=u_n^5\rho_n^{d_n}\le2u_n^5$, and
$N_n+d_n<d_{n+1}$. By Lemma~\ref{lem:bw-coord}(a),
$e^{(m)}_i=U_{m-1}\cdots U_{n+1}e^{(n+1)}_i$ for $i<d_{n+1}$, and the $U_j$
are isometries. So $\norm{e^{(m)}_{N_n+d_n}}\le2u_n^5$, and the coordinate
functional of this basis vector has norm at least $\frac12u_n^{-5}$; hence
$\kappa_m\ge\frac12u_n^{-5}$. Now \eqref{eq:bw-scales} at the level $m$,
where $d_m\ge2$, gives $u_m\le(12\kappa_m)^{-1}\le\frac16u_n^5$ and
$u_mB_m^2\le(42\kappa_m)^{-1}\le\frac1{21}u_n^5$. In particular
$u_m\le\frac16u_n$, so $u_n\to0$ along the separation levels.
\end{proof}

\subsection{Exact transport}
The estimate \eqref{eq:tw-transfer} transfers a polynomial $p$ from a block
to the limit operator with an error $\tilde\eta_n\one p$. For
$p=g_n$ this is of no use, since $\one{g_n}\ge u_n^{-3}$ and the
later tolerances need not be small compared with $u_n^3$. On vectors
supported at the beginning of the cyclic basis the transfer is exact.

\begin{lemma}\label{lem:bw-transport}
Let $T$ be the limit operator of a tower with \textup{(B1)}
and~\textup{(B2)}.
\begin{enumerate}[label=\textup{(\alph*)}]
\item Let $a\in K_m$ with $\supp a\subseteq[0,s)$, and let $p$ be a
 polynomial with $\deg p+s\le d_m$. Then $p(T_{m+1})U_ma=U_mp(T_m)a$ and, at
 a separation level, $p(T_{m+1})V_ma=V_mp(T_m)a$.
\item Let $a\in K_{m_0}$ with $\supp a\subseteq[0,s)$, let $p$ be a
 polynomial with $\deg p+s\le d_{m_0}$, let $m\ge m_0$, and let
 $\Phi=\Phi_{m-1}\cdots\Phi_{m_0}\colon K_{m_0}\to K_m$ with
 $\Phi_j\in\{U_j,V_j\}$ for each $j$ \textup{(}$\Phi=I$ if
 $m=m_0$\textup{)}. Then $p(T)\,\iota_m\Phi a=\iota_m\Phi\,p(T_{m_0})a$.
\end{enumerate}
\end{lemma}

\begin{proof}
(a) Write $a=\sum_{i<s}a_ie^{(m)}_i$ and $p=\sum_kp_kz^k$. Then
$p(T_m)a=\sum_{i,k}p_ka_ie^{(m)}_{i+k}$, and all the indices $i+k$ are
smaller than $d_m$. By Lemma~\ref{lem:bw-coord}(a),
$U_mp(T_m)a=\sum p_ka_ie^{(m+1)}_{i+k}=p(T_{m+1})U_ma$; by
Lemma~\ref{lem:bw-coord}(b),
$J_+^{(m)}p(T_m)a=u_m^{-3}\sum p_ka_ie^{(m+1)}_{N_m+i+k}
=p(T_{m+1})J_+^{(m)}a$.

(b) Let $s_j$ be the bound for the support of
$\Phi_{j-1}\cdots\Phi_{m_0}a$ given by Lemma~\ref{lem:bw-coord}(d):
$s_{m_0}=s$, $s_{j+1}=N_j+s_j$ if $j$ is a separation level and
$\Phi_j=V_j$, and $s_{j+1}=s_j$ otherwise. If $s_j+\deg p\le d_j$, then
$s_{j+1}+\deg p\le N_j+d_j\le2N_j=d_{j+1}$ in the first case and
$s_{j+1}+\deg p\le d_j\le d_{j+1}$ in the second. So (a) applies at every
step, also when the composite is continued by $V_{M,m}$, and gives
$p(T_M)V_{M,m}\Phi a=V_{M,m}\Phi\,p(T_{m_0})a$ for all $M\ge m$. Since
$\iota_M^*\iota_m=V_{M,m}$ and $\iota_MV_{M,m}=\iota_m$, we get
$\iota_Mp(T_M)\iota_M^*\,\iota_m\Phi a=\iota_m\Phi\,p(T_{m_0})a$ for all
$M\ge m$, and the left-hand side tends to $p(T)\iota_m\Phi a$ by
\eqref{eq:tw-polylimit}.
\end{proof}

\begin{lemma}\label{lem:bw-omega}
Let $n\equiv0\pmod3$, $n\ge3$, and $a\in\ran T_n$. Let $M\ge n+1$ and let
$\Phi\colon K_{n+1}\to K_M$ be a composite as in
Lemma~\textup{\ref{lem:bw-transport}(b)}. Then
\begin{align*}
 g_n(T)\,\iota_M\Phi J_-^{(n)}a
  &=\iota_M\Phi\,g_n(T_{n+1})J_-^{(n)}a,\\
 \bigl\lVert g_n(T)\,\iota_M\Phi V_na
  -\iota_M\Phi\,g_n(T_{n+1})V_na\bigr\rVert
  &\le2\,u_n^{-6}u_{n+1}^2\abs a_\xi .
\end{align*}
\end{lemma}

\begin{proof}
Put $d=d_n$, $P=P^{(n)}$, $N=N_n$, so that $\deg g_n=N$ and $d_{n+1}=2N$;
and $d'=d_{n+1}$, $u'=u_{n+1}$, $\rho'=\rho_{n+1}$, $P'=P^{(n+1)}$,
$N'=N_{n+1}$. The level $n+1$ is a separation level; let $\phi'_{r,i}$ be
the coordinates of its grid.

\emph{The first copy.} $\supp J_-^{(n)}a\subseteq[0,d)$ and $d+N\le2N$, so
the first identity is Lemma~\ref{lem:bw-transport}(b).

\emph{The second copy.} By Lemma~\ref{lem:bw-coord}(b),
$J_+^{(n)}a=u_n^{-3}\sum_{k=1}^{d-1}\xi_k(a)e^{(n+1)}_{N+k}$, with support
in $[0,N+d)$. For the monomial $z^{P-1}$ we have $N+d+P-1\le2N$, because
$(d-1)(P-1)\ge0$; so
$T^{P-1}\iota_M\Phi J_+^{(n)}a=\iota_M\Phi T_{n+1}^{P-1}J_+^{(n)}a$ by
Lemma~\ref{lem:bw-transport}(b). For the monomial $z^N$ we have
$T_{n+1}^NJ_+^{(n)}a=0$, since $2N+k\ge d_{n+1}$. Write
$\iota_M\Phi=\iota_{M'}\Phi'\Phi_{n+1}$ with $M'=\max\{M,n+2\}$,
$\Phi_{n+1}\in\{U_{n+1},V_{n+1}\}$, and $\Phi'\colon K_{n+2}\to K_{M'}$ a
composite which starts at the level $n+2$ (if $\Phi=I$, use
$\iota_{n+1}=\iota_{n+2}V_{n+1}$). The
vector $\Phi_{n+1}J_+^{(n)}a\in K_{n+2}$ has support in $[0,N'+N+d)$, and
$N'+N+d+N\le2N'=d_{n+2}$ because $2N+d\le2d'\le N'$. So
Lemma~\ref{lem:bw-transport}(b), at the level $n+2$, gives
\[
 T^N\iota_M\Phi J_+^{(n)}a=\iota_{M'}\Phi'y,\qquad
 y=T_{n+2}^N\Phi_{n+1}J_+^{(n)}a .
\]
By Lemma~\ref{lem:bw-coord}(a) and (b) at the level $n+1$, the coefficients of
$\Phi_{n+1}J_+^{(n)}a$ in the cyclic basis of $K_{n+2}$ are
$\varsigma u_n^{-3}\xi_k(a)$ at the indices $N+k$ and, if
$\Phi_{n+1}=V_{n+1}$, also $\varsigma u_n^{-3}u'^{-3}\xi_k(a)$ at the indices
$N'+N+k$; here $\varsigma=1$ for $U_{n+1}$ and $\varsigma=1/\sqrt2$ for
$V_{n+1}$. The power $T_{n+2}^N$ moves them to the indices $d'+k$ and
$N'+d'+k$. Since $d'\le d'+k<d'+d<P'$ by \eqref{eq:bw-scales},
Lemma~\ref{lem:bw-coord}(c) at the level $n+1$ gives
\[
 y=\varsigma\,u_n^{-3}u'^2\sum_{k=1}^{d-1}\xi_k(a)\,\rho'^{\,d'+k}
 \bigl(\phi'_{0,d'+k}+\varsigma'\phi'_{d',d'+k}\bigr),
\]
with $\varsigma'=1$ for $V_{n+1}$ and $\varsigma'=0$ for $U_{n+1}$. In both
cases $\norm y\le u_n^{-3}u'^2\rho'^{\,d'+d}\abs a_\xi\le2^{3/2}u_n^{-3}u'^2
\abs a_\xi$, because $d\le\frac12d'$ and $\rho'^{\,d'}\le2$. The coefficient
of $z^N$ in $g_n$ is $u_n^{-3}$, so
\[
 \bigl\lVert g_n(T)\iota_M\Phi J_+^{(n)}a
 -\iota_M\Phi\,g_n(T_{n+1})J_+^{(n)}a\bigr\rVert
 =u_n^{-3}\norm y\le2^{3/2}u_n^{-6}u'^2\abs a_\xi .
\]
Since $V_na=(J_-^{(n)}a+J_+^{(n)}a)/\sqrt2$, the second assertion follows.
\end{proof}

The lemma needs the level $n+1$ to be a separation level: the part of
$g_n(T)\,\iota_{n+1}J_+^{(n)}a$ which leaves the block $K_{n+1}$ then falls
into a gap of the next grid, of scale $u_{n+1}^2\le\frac1{36}u_n^{10}$
(Lemma~\ref{lem:bw-hier}). This is why only the levels $n\equiv0\pmod3$
enter $\Pi$.

\subsection{Proof of Theorem~\ref{thm:bw-witness}}
\emph{Notation.} The levels $n_j$ and $n_j+1$ are separation levels, and
$n_j+2$ is a conversion level. Put $a_1=\tilde a_1=V_{n_1,n_0}a_0$ and, for
$1\le j<k$,
\[
 a_{j+1}=V_{n_{j+1},n_j}a_j,\qquad
 \tilde a_{j+1}=V_{n_{j+1},n_j+1}J_j\tilde a_j,\qquad J_j=J_-^{(n_j)} .
\]
These are unit vectors of $\ran T_{n_j}$ (Lemma~\ref{lem:bw-coord}(d)),
$\iota_{n_j}a_j=x_0$, and $\iota_{n_1}\tilde a_1=x_0$. Define isometries
$\Psi_j\colon K_{n_j}\to\ell^2$ and $\Psi'_j\colon K_{n_j+1}\to\ell^2$ by
\[
 \Psi'_k=\iota_{n_k+1},\qquad\Psi_j=\Psi'_jJ_j\quad(1\le j\le k),\qquad
 \Psi'_j=\Psi_{j+1}V_{n_{j+1},n_j+1}\quad(1\le j<k).
\]
Each $\Psi'_j$ is $\iota_{n_k+1}\Phi$ with $\Phi\colon K_{n_j+1}\to
K_{n_k+1}$ a composite as in Lemma~\ref{lem:bw-transport}(b), and, for
$j<k$,
\begin{equation}\label{eq:bw-links}
 \Psi'_jV_{n_j}a_j=\Psi_{j+1}a_{j+1},\qquad
 \Psi_j\tilde a_j=\Psi_{j+1}\tilde a_{j+1},\qquad
 \iota_{n_{j+1}}\tilde a_{j+1}=\iota_{n_j+1}J_j\tilde a_j ;
\end{equation}
moreover $\Psi'_kV_{n_k}a_k=x_0$. Let $w=2^{-k/2}\Psi_1a_1$, so
$\norm w=2^{-k/2}$. Write $v_j=u_{n_j}$, $\hat v_j=u_{n_j+1}$, $b_j=B_{n_j+1}$,
$g_j=g_{n_j}$, and $L_j=\norm{g_j(T)}$ (only in this proof).

\emph{Four inequalities.}
(i) $\deg g_j=\frac12d_{n_j+1}$ and $\norm{g_j(T_{n_j+1})}\le
(\lambda_{n_j}^{-1}+v_j^{-3})b_j$, so \eqref{eq:tw-norm} at the level
$n_j+1$ gives $L_j\le(\lambda_{n_j}^{-1}+v_j^{-3})(b_j+3)\le
8v_j^{-3}b_j$.

(ii) By Lemma~\ref{lem:bw-hier}, applied to the pairs of levels
$(n_j,n_j+1)$ and $(n_j+1,n_{j+1})$,
\[
 \hat v_j\le\tfrac16v_j^5,\qquad \hat v_jb_j^2\le\tfrac1{21}v_j^5,\qquad
 v_{j+1}\le\tfrac16\hat v_j^5;
\]
hence, since $b_j\ge1$, also
$\hat v_j^2b_j\le\hat v_j\cdot\hat v_jb_j^2\le\tfrac1{126}v_j^{10}$.

(iii) By Lemma~\ref{lem:bw-coord}(e), applied at the levels $n_j$, $n_j+1$,
and $n_j+2$, we have $\abs{a_{j+1}}_\xi\le v_j^{-3}\hat v_j^{-3}\abs{a_j}_\xi$
and $\abs{\tilde a_{j+1}}_\xi\le \hat v_j^{-3}\abs{\tilde a_j}_\xi$.

(iv) By Lemmas~\ref{lem:bw-omega} and~\ref{lem:bw-skew}, and since
$\lambda_{n_j}\ge2$ and $2v_j^{-6}\hat v_j^2\le\frac1{18}v_j^4$ by (ii),
\begin{align*}
 \delta_j&:=\bigl\lVert g_j(T)\Psi'_jV_{n_j}a_j-\tfrac1{\sqrt2}
 \Psi'_jJ_ja_j\bigr\rVert\le\Bigl(\frac{v_j}{\lambda_{n_j}}+2v_j^{-6}
 \hat v_j^2\Bigr)\abs{a_j}_\xi\le v_j\abs{a_j}_\xi ,\\
 \delta'_j&:=\bigl\lVert g_j(T)\iota_{n_j+1}J_j\tilde a_j-\sqrt2\,
 \iota_{n_j+1}V_{n_j}\tilde a_j\bigr\rVert=\frac{v_j}{\lambda_{n_j}}
 \abs{\tilde a_j}_\xi\le\frac{v_j}2\abs{\tilde a_j}_\xi .
\end{align*}

\emph{First recursion.} Let $X_{k+1}=x_0$ and $X_j=g_j(T)X_{j+1}$, so
that $X_1=\Pi(T)x_0$. We claim that
$\norm{X_j-2^{-(k-j+1)/2}\Psi_ja_j}\le\sigma_j$, where $\sigma_{k+1}=0$ and
$\sigma_j=2^{-(k-j)/2}\delta_j+L_j\sigma_{j+1}$. Indeed, by induction and
\eqref{eq:bw-links}, $X_{j+1}=2^{-(k-j)/2}\Psi'_jV_{n_j}a_j+x'$ with
$\norm{x'}\le\sigma_{j+1}$ (for $j=k$: $X_{k+1}=x_0$ and $x'=0$); apply
$g_j(T)$ and use the definition of $\delta_j$ and
$\Psi'_jJ_j=\Psi_j$. Unfolding,
\[
 \norm{\Pi(T)x_0-w}\le\sigma_1=\sum_{j=1}^k2^{-(k-j)/2}\,\delta_j
 \prod_{i<j}L_i .
\]

\emph{Second recursion.} By \eqref{eq:bw-links},
$\Psi_1a_1=\Psi_k\tilde a_k=\iota_{n_k+1}J_k\tilde a_k$. Let
$Y_{k+1}=\Psi_1a_1$ and $Y_j=g_j(T)Y_{j+1}$. We claim that
$\norm{Y_j-2^{(k-j+1)/2}\iota_{n_j}\tilde a_j}\le\sigma'_j$, where
$\sigma'_{k+1}=0$ and $\sigma'_j=2^{(k-j)/2}\delta'_j+L_j\sigma'_{j+1}$.
Indeed, by induction and \eqref{eq:bw-links},
$Y_{j+1}=2^{(k-j)/2}\iota_{n_j+1}J_j\tilde a_j+x''$ with
$\norm{x''}\le\sigma'_{j+1}$; apply $g_j(T)$ and use the definition of
$\delta'_j$ and $\iota_{n_j+1}V_{n_j}=\iota_{n_j}$. Since
$\iota_{n_1}\tilde a_1=x_0$,
\[
 \norm{\Pi(T)w-x_0}\le2^{-k/2}\sigma'_1=\sum_{j=1}^k2^{-j/2}\,\delta'_j
 \prod_{i<j}L_i .
\]

\emph{Summation.} By (iv),
\[
 \delta_j\prod_{i<j}L_i\le v_j\abs{a_j}_\xi\prod_{i<j}L_i,\qquad
 \delta'_j\prod_{i<j}L_i\le\tfrac12\,v_j\abs{\tilde a_j}_\xi\prod_{i<j}L_i .
\]
The numbers $v_j\abs{a_j}_\xi\prod_{i<j}L_i$ decrease in $j$, because by
(i)--(iii)
\[
 v_{j+1}\abs{a_{j+1}}_\xi L_j
 \le\tfrac16\hat v_j^5\cdot v_j^{-3}\hat v_j^{-3}\abs{a_j}_\xi\cdot
 8v_j^{-3}b_j
 =\tfrac43\,v_j^{-6}\,\hat v_j^2b_j\,\abs{a_j}_\xi
 \le v_j^4\abs{a_j}_\xi\le v_j\abs{a_j}_\xi .
\]
The same holds with $\tilde a_j$ in place of $a_j$, since
$\hat v_j^{-3}\le v_j^{-3}\hat v_j^{-3}$. So in both cases these numbers are
at most their value $v_1\abs{a_1}_\xi$ for $j=1$. Since
$\sum_{i\ge0}2^{-i/2}<\frac72$, we get
\begin{equation}\label{eq:bw-v1}
 \norm{\Pi(T)x_0-w}\le5\,v_1\abs{a_1}_\xi,\qquad
 \norm{\Pi(T)w-x_0}\le3\,v_1\abs{a_1}_\xi .
\end{equation}

\emph{The factor $v_1\abs{a_1}_\xi$.} For $m=n_0+3i$ with $i\ge0$ put
$z_m=u_m\abs{V_{m,n_0}a_0}_\xi$. As in (iii),
$\abs{V_{m+3,n_0}a_0}_\xi\le u_m^{-3}u_{m+1}^{-3}\abs{V_{m,n_0}a_0}_\xi$. By
Lemma~\ref{lem:bw-hier}, $u_{m+3}\le u_{m+1}^5$ and $u_{m+1}\le u_m^5$, so
\[
 z_{m+3}\le u_{m+1}^2u_m^{-3}\abs{V_{m,n_0}a_0}_\xi
 \le u_m^7\abs{V_{m,n_0}a_0}_\xi=u_m^6z_m .
\]
In particular $z_m\le z_{n_0}\le\abs{a_0}_\xi$ for all these $m$. With
$m=n_1-3$ we get
$v_1\abs{a_1}_\xi=z_{n_1}\le u_{n_1-3}^6\abs{a_0}_\xi$. With
\eqref{eq:bw-v1} this proves the three displayed statements of the theorem.
Finally $u_n\to0$ along the
separation levels (Lemma~\ref{lem:bw-hier}): given $\eps>0$, choose $k$
with $2^{-k/2}<\eps/2$ and then $n_1$ with
$5u_{n_1-3}^6\abs{a_0}_\xi<\eps/2$. \qed

\section*{AI disclosure}
The main new ideas in this paper came from Claude, a large language model
developed by Anthropic. The work was done with the models Fable~5.2,
Opus~5.5, and Opus~5.6. I chose the questions and the direction of the work,
and decided what the paper should contain and how it should be presented.
Over many
back-and-forth sessions with me, Claude found the changes made here to the
construction of~\cite{BCNR} and their proofs, and drafted most of the text,
which I revised. Theorem~\ref{thm:main} and Corollary~\ref{cor:bw-HC}, the
latter without its last sentence, which applies it to the operators
of~\cite{BCNR}, have been formalized in Lean~4 with Mathlib, again with the
help of Claude. The formalization uses no axioms beyond the three standard
ones of Lean and has been checked by two independent kernels. The code
(release~\texttt{v1.0}) is available at
\url{https://github.com/walmsl1/invariant-subset-not-weakly-mixing-lean}.
The proofs in
this paper are complete and do not rely on the formalization. I take full
responsibility for all arguments, statements, and conclusions in the paper.

\bibliographystyle{amsplain}
\bibliography{refs}

\end{document}